\documentclass[twoside,11pt]{article}

\usepackage{float}
\usepackage{algorithm}
\usepackage{algpseudocode}
\usepackage[preprint]{jmlr2e}

\usepackage{amsmath,mathtools}
\usepackage{booktabs,multirow,array}
\usepackage{enumitem}
\setlist[itemize]{label=$\bullet$}   
\usepackage{xcolor}

\newcommand{\R}{\mathbb{R}}

\newcommand{\norm}[1]{\|#1\|}
\newcommand{\Norm}[1]{\left\|#1\right\|}
\newcommand{\ip}[2]{\langle #1,#2\rangle}
\newcommand{\T}{\top}
\newcommand{\lin}[2]{\ell_{#1}(#2)}                 
\newcommand{\cL}{\mathcal{L}}                       
\newcommand{\cG}{\mathcal{G}}                       
\newcommand{\hG}{\widehat{\mathcal{G}}}             
\newcommand{\cO}{\mathcal{O}}
\newcommand{\cK}{\mathcal{K}}
\newcommand{\Tn}{T}                                 
\newcommand{\Tt}{\widehat{T}}                       
\newcommand{\psin}{\psi}
\newcommand{\psit}{\widehat{\psi}}
\newcommand{\dist}{\operatorname{dist}}
\newcommand{\range}{\operatorname{range}}
\newcommand{\spn}{\operatorname{span}}

\newcommand{\argmin}{\operatorname*{arg\,min}}
\newcommand{\eps}{\varepsilon}
\newcommand{\fstar}{f_{*}}
\newcommand{\Xstar}{X_{*}}
\newcommand{\E}{E}                                   
\newtheorem{assumption}{Assumption}

\newcommand{\proofend}{{\unskip\nobreak\hfil\penalty50\hskip1em\null\nobreak\hfil\BlackBox
  \parfillskip=0pt\finalhyphendemerits=0\par}\vspace{2mm}}
\renewenvironment{proof}{\par\noindent\postdisplaypenalty=9000{\bf Proof\ }}{\proofend}
\newenvironment{proofof}[1]{\par\noindent\postdisplaypenalty=9000{\bf Proof of #1.\ }}{\proofend}
\newcommand{\lnp}{\ln^{+}}
\newcommand{\AuditParagraph}{After the new manuscript was
written, the statements and proofs of Appendices~\ref{app:basic}--\ref{app:linalg} were re-read once against the
checklist of the theory role of the tool by the AI assistant that drafted them (see below); this
re-reading led to corrections of constants and of two statements.}

\newcommand{\SketchSetupSeconds}{0.06}
\newcommand{\DenseSvdSeconds}{0.15}
\newcommand{\CholOneSeconds}{0.025}
\newcommand{\CholMaxSeconds}{0.56}
\newcommand{\TridiagSeconds}{0.12}
\newcommand{\SvdSeconds}{0.36}
\newcommand{\BreakEvenTridiag}{13}
\newcommand{\BreakEvenSvd}{41}

\newcommand{\MaxResidualRatio}{1.00}

\ShortHeadings{Optimal Gauss--Newton Methods}{Yudin and Gasnikov}
\firstpageno{1}

\begin{document}

\title{Optimal Gauss--Newton Methods: Lower Complexity Bounds\\ and Matching Algorithms for Nonlinear Systems}

\author{\name Nikita Yudin \email nikita.yudin.math@gmail.com \\
       \addr MIRAI
       \AND
       \name Alexander Gasnikov \\
       \addr MIRAI\\
       Innopolis University}

\editor{}

\maketitle

\begin{abstract}%
We study the number of linearizations needed to solve a system of nonlinear equations $F(x)=0$ by
Gauss--Newton-type methods, that is, by methods which query the residual $F$ together with its
Jacobian and move inside the span of the Jacobian rows seen so far. The Jacobian is Lipschitz with
constant $L$ and progress is measured by the residual norm. We give upper and lower complexity bounds for five problem classes. The stationarity rate, the global phase for solvable systems and the accelerated convex rates are sharp up to absolute constants in the parameter ranges of the lower bounds. With smoothness alone, the number of
linearizations needed to make either regularized model step $\varepsilon$-short in the scaled stationarity measure is of order $L\Delta/\varepsilon^{2}$, where
$\Delta$ is the initial gap of the residual norm. For solvable systems under a Polyak--\L{}ojasiewicz
inequality with constant $\mu$, in particular under uniform nondegeneracy of the Jacobian, of order
$L\|F(x_0)\|/\mu$ linearizations bring the residual to the level $\mu/L$, from which convergence is
superlinear; the lower bound comes from a new chain construction whose Jacobian is nondegenerate on
the whole space. A positive residual floor adds a term proportional to the logarithm of the accuracy.
When the linearized model minorizes the merit function, as for systems of convex inequalities,
acceleration replaces these counts by their square roots, both in the general case and under
sharpness, where restarts are driven by the known optimal level. The upper bounds are attained by
Nesterov's method of three squares, by the norm-model Gauss--Newton method and by their accelerated
versions; for the method of three squares the analysis removes the logarithmic factor of the known
global estimate and gives local quadratic convergence under uniform nondegeneracy. For residual-norm models one factorization or one Krylov space serves all regularization parameters, the norm-model step reduces
to a scalar secular equation, and inexact steps keep the guarantees. Experiments on worst-case
instances, on Nesterov's test systems and on a regression problem with real data illustrate the theory.
\end{abstract}

\begin{keywords}
  Gauss--Newton method, nonlinear least squares, lower complexity bounds, method of three squares,
  Polyak--\L{}ojasiewicz condition, accelerated methods, numerical linear algebra
\end{keywords}

\section{Introduction}
\label{sec:intro}

We consider a system of $m$ nonlinear equations with $n$ unknowns,
\begin{equation}\label{eq:system}
 F(x)=0,\qquad F:\R^{n}\to\R^{m},
\end{equation}
and, when the system has no exact solution, the problem of minimizing its residual. Such problems are
the computational core of nonlinear regression and of the training of models with a squared loss, of
calibration and inverse problems, and of the feasibility subproblems of constrained optimization. An over-parameterized regression model has $m<n$ and may admit an exact fit. A positive residual floor can occur in either dimension regime and leads to minimization of $\norm{F(x)}$.

The classical tool is the Gauss--Newton method and its damped form due to
\citet{levenberg1944method} and \citet{marquardt1963algorithm}: at the current point $x_k$ one evaluates the residual
$F(x_k)$ and the Jacobian $F'(x_k)$, replaces $F$ by its linearization, and moves to a minimizer of a
regularized linearized residual. The convergence theory of these methods was for a long time local or
asymptotic \citep{more1978levenberg,dennis1996numerical,nocedal2006numerical}. A global, non-asymptotic theory
was started by \citet{nesterov2007modified}, who proposed to measure progress by the norm of the residual,
\begin{equation}\label{eq:merit}
 f(x)=\norm{F(x)},
\end{equation}
without squaring it, and to minimize at every step the upper model
$\norm{F(x_k)+F'(x_k)(y-x_k)}+\frac{L}{2}\norm{y-x_k}^{2}$, where $L$ is the Lipschitz constant of the Jacobian.
For systems whose Jacobian is uniformly nondegenerate, $F'(x)F'(x)^{\T}\succeq\mu I$, this method decreases
the residual by a constant of order $\frac{\mu}{L}$ at every step until $f(x_k)$ is of order $\frac{\mu}{L}$, and then
converges quadratically. In an unpublished preprint, \citet{nesterov2020flexible} replaced the nonsmooth model by a
quadratic one, the \emph{method of three squares},
\begin{equation}\label{eq:ts-intro}
 x_{k+1}=x_k-\bigl(F'(x_k)^{\T}F'(x_k)+L f(x_k) I\bigr)^{-1}F'(x_k)^{\T}F(x_k),
\end{equation}
which is a Levenberg--Marquardt step with the damping parameter $Lf(x_k)$, and proved for it a global
linear rate under the same nondegeneracy condition. The stochastic, adaptive and inexact versions of
this method were developed by \citet{yudin2021flexible,yudin2021modified,yudin2021adaptive,yudin2024regularization}.

These results are upper bounds. How far they are from the best possible performance has remained
open: in the discussion of his complexity estimates, \citet[Section~5.1]{nesterov2007modified} remarks that
nothing is known about lower complexity bounds for this problem class. The present paper studies this
question for the natural class of methods and answers it in five regimes, which differ in the
degeneracy of the Jacobian and in the convexity of the problem.

\subsection{Gauss--Newton-type methods}

All methods above access $F$ through the \emph{linearization oracle}
\[
 \cO(x)=\bigl(F(x),\,F'(x)\bigr),
\]
and all of them produce points that stay in the affine subspace spanned by the rows of the Jacobians seen
so far. We take these two properties as the definition of the class.

\begin{definition}[Gauss--Newton-type method]\label{def:gn}
A method for problem \eqref{eq:system} with a starting point $x_0$ is of \emph{Gauss--Newton type} if it calls
the oracle $\cO$ at points $x_0,x_1,x_2,\dots$ such that, for every $k\ge1$,
\begin{equation}\label{eq:span}
 x_k\in\mathcal{S}_k:=x_0+\spn\bigl\{F'(x_i)^{\T}u:\ u\in\R^{m},\ 0\le i\le k-1\bigr\}.
\end{equation}
The choice of $x_k$ inside $\mathcal{S}_k$ may depend on all previous oracle answers in an arbitrary way.
Between the $k$-th and the $(k+1)$-th oracle call the method may in addition evaluate the residual $F$,
without the Jacobian, at any points of $\mathcal{S}_k$; these evaluations are not counted. The
\emph{complexity} of the method on a given problem is the smallest $k$ for which a point of $\mathcal{S}_k$
that satisfies the accuracy criterion has been found, that is, the number of oracle calls made before
such a point is produced.
\end{definition}

The Gauss--Newton and Levenberg--Marquardt steps with any damping, the steps of the method of three
squares and of the norm-model method of \citet{nesterov2007modified}, their inexact versions computed by
Krylov solvers, the gradient methods for $f$ and for $f^{2}$, and affine combinations of previous iterates augmented by linear combinations of
such steps satisfy \eqref{eq:span} (Lemma~\ref{lem:range}); the trial points of a backtracking line search
are the uncounted residual evaluations. Condition \eqref{eq:span} is the counterpart of the
linear span assumption under which lower bounds for first-order methods are usually stated
\citep{nesterov2018lectures}; for $m=1$ the two span conditions coincide. The treatment of additional residual queries
matters when comparing oracle lower bounds (Remark~\ref{rem:deterministic}).

\subsection{Main results}

\begin{figure}[ht]
\centering
\includegraphics[width=\textwidth]{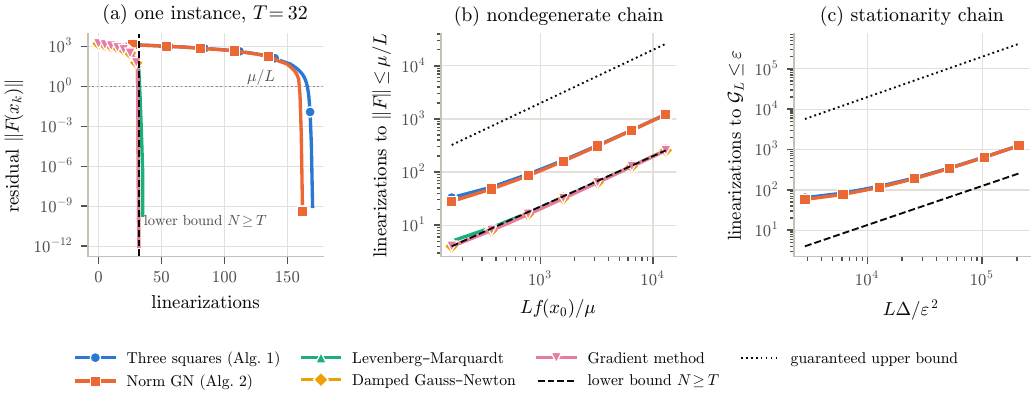}
\caption{The lower bounds on their worst-case instances. (a)~Residual on the chain instance of
Theorem~\ref{thm:nd-lower} with $T=32$: no method of Gauss--Newton type can pass the level $\frac{\mu}{L}$ before
the $T$-th linearization. The gradient and damped Gauss--Newton methods reach it in $32$ calls;
the norm model and three squares with fixed $L$ take $160$ and $166$ calls. (b)~Linearizations needed to reach $\norm{F}\le\frac{\mu}{L}$ as a
function of $\frac{Lf(x_0)}{\mu}$. (c)~Linearizations through the first verification of $\cG_L\le\eps$ on the
instances of Theorem~\ref{thm:stat-lower}. The dotted upper bound in (b) and (c) is for the norm model. The curves of Algorithms~\ref{alg:ts} and \ref{alg:norm} nearly coincide.}
\label{fig:hard}
\end{figure}

Throughout, the Jacobian is Lipschitz with constant $L$ in the operator norm (Assumption~\ref{ass:L}),
$\fstar=\inf f$, and $\Delta=f(x_0)-\fstar$. The results for nonlinear systems are collected in
Table~\ref{tab:nonconvex}, the results for the convex composite setting in Table~\ref{tab:convex}.
Figure~\ref{fig:hard} shows the lower bounds at work.

\paragraph{1. No regularity: stationarity.} Without further assumptions a method can be trapped at a point
where $F'(x)^{\T}F(x)=0$ and $F(x)\neq0$, so only stationarity can be guaranteed. The methods of
\citet{nesterov2007modified,nesterov2020flexible} make their step $\eps$-short, $L\norm{x_{k+1}-x_k}\le\eps$, after at most
$\max\{1,\lceil2L\Delta/\eps^2\rceil\}$ linearizations (Theorem~\ref{thm:stat-upper}). We show that no Gauss--Newton-type method
can guarantee fewer than $\lfloor L\Delta/(816\,\eps^{2})+1/2\rfloor$ linearizations in the worst case, whether the residual floor $\fstar$ is zero or
positive (Theorem~\ref{thm:stat-lower}). The lower bound follows from a reduction: a system with one equation
whose left-hand side is a positive smooth function is a member of the class, and its linearization
oracle is the first-order oracle of that function.

\paragraph{2. Solvable systems under a Polyak--\L{}ojasiewicz inequality.} Suppose that the system is
solvable and that $\norm{F'(x)^{\T}F(x)}\ge\sqrt{\mu}\,\norm{F(x)}$ on the level set of the starting point. This
inequality \citep{polyak1963gradient,lojasiewicz1963propriete} holds in particular under the uniform nondegeneracy
$F'(x)F'(x)^{\T}\succeq\mu I$ of \citet{nesterov2007modified}. Then the norm-model method and the method of
three squares reach $f\le\eps$ for $0<\eps\le\mu/(2L)$ within the ceiling of
\[
 C\,\frac{Lf(x_0)}{\mu}+\log_{2}\log_{2}\frac{\mu}{L\eps}+5
\]
linearizations, where $C\in\{2,4,8\}$ depends on the method and on the assumption
(Theorem~\ref{thm:pl-upper} and Corollary~\ref{cor:pl-complexity}; for the method of three squares under the
Polyak--\L{}ojasiewicz inequality alone the base of the outer logarithm is $\frac32$). For the norm-model method under uniform nondegeneracy this
count follows from the one-step estimates of \citet[Theorem~3]{nesterov2007modified}. For the method of three squares it removes the logarithmic
factor of the global estimate of \citet{nesterov2020flexible} and replaces its local linear rate by a
quadratic one.
Our main lower bound (Theorem~\ref{thm:nd-lower}) states that every Gauss--Newton-type method needs at least
\[
 \Bigl\lfloor\frac{Lf(x_0)}{51\,\mu}\Bigr\rfloor
\]
linearizations to bring the residual below $\frac{17\mu}{L}$ on some system with one equation whose gradient
satisfies $\norm{\nabla F(x)}^{2}\ge\mu$ \emph{at every point of the space}. A lower bound of this order was
recently obtained by \citet{shi2026lower} for the feasibility part of constrained optimization, under a
regularity condition that is imposed only at the points queried by the method; our instance belongs
to the class with uniform nondegeneracy, for which the upper bounds are proved, and has explicit
constants. This proves optimality of the global phase. The local lower bound of
\citet{shi2026lower} counts oracle queries in a different model. Under Definition~\ref{def:gn},
one linearization on their one-dimensional instance gives access to the whole real line for subsequent
residual evaluations (Remark~\ref{rem:dimension}).

\paragraph{3. Systems with a positive residual floor.} If $\fstar>0$ and the least-squares objective satisfies
the Polyak--\L{}ojasiewicz inequality $\norm{F'(x)^{\T}F(x)}^{2}\ge\mu\bigl(f(x)^{2}-\fstar^{2}\bigr)$, both methods
converge linearly: $f(x_k)-\fstar\le\eps$ after at most
$\frac{36L\Delta}{\mu}+\bigl(18+\frac{32L\fstar}{\mu}\bigr)\lnp\frac{\max\{\fstar,\mu/L\}}{\eps}$ linearizations
up to integer rounding (Theorem~\ref{thm:floor-upper}). For the accuracies of
Proposition~\ref{prop:floor-lower}(a), the chain construction gives the lower bound
$\bigl\lfloor\frac{L}{51\mu}\sqrt{f(x_0)^{2}-\fstar^{2}}\bigr\rfloor$, and by a reduction to the lower bound of \citet{yue2023lower}
for Polyak--\L{}ojasiewicz functions the complexity in their parameter range is at least of order
$\frac{L\fstar}{\mu}\log(\Delta/\eps)$
(Proposition~\ref{prop:floor-lower}). This quantifies the classical observation
that Gauss--Newton methods are fast on zero-residual problems and only linearly convergent otherwise
\citep{dennis1996numerical}.

\paragraph{4. Convex composite structure.} For a merit $f=h\circ F$ with a convex $1$-Lipschitz function
$h$, assume that the linearized model minorizes the merit, $h\bigl(F(x)+F'(x)(y-x)\bigr)\le f(y)$. This holds for
systems of convex inequalities and for minimax problems, and it says that the Gauss--Newton model is a
model of $f$ in the sense of \citet{gasnikov2019fast} and \citet{stonyakin2021inexact}. An accelerated
Gauss--Newton method then satisfies $f(x_N)-\fstar\le\frac{2LR^{2}}{(N+1)^{2}}$ with
$R=\dist(x_0,\Xstar)$ (Theorem~\ref{thm:agn}), which matches the classical lower bound for smooth convex
minimization.

\paragraph{5. Convex composite structure with sharpness.} Suppose in addition that the merit function is
sharp, $f(x)-\fstar\ge\gamma\,\dist(x,\Xstar)$, and that the optimal value is known (for a solvable system it is
zero). Then restarting the accelerated method
each time the gap has been halved gives $f\le\fstar+\eps$ for $0<\eps\le\gamma^2/(2L)$ after at most
\[
 7\sqrt{\frac{L(f(x_0)-\fstar)}{\gamma^{2}}}+\log_{2}\log_{2}\frac{\gamma^{2}}{L\eps}+1
\]
linearizations (Theorem~\ref{thm:restart}), against $\frac{2L(f(x_0)-\fstar)}{\gamma^{2}}$ in the leading term for the method
without acceleration. The restart rule uses the level of the merit
function and needs neither $\gamma$ nor a restart schedule. We prove that
$0.4\sqrt{\frac{L(f(x_0)-\fstar)}{\gamma^{2}}}$ linearizations are necessary (Theorem~\ref{thm:convex-lower}).
Convexity therefore replaces the ratio $\frac{Lf(x_0)}{\mu}$ of the nonconvex theory by its square root.

\begin{table}[ht]
\centering
\small
\renewcommand{\arraystretch}{1.32}
\begin{tabular}{@{}>{\raggedright\arraybackslash}p{4.9cm}>{\raggedright\arraybackslash}p{3.7cm}>{\raggedright\arraybackslash}p{5.75cm}@{}}
\toprule
Source & Method & Number of linearizations\\
\midrule
\multicolumn{3}{@{}l}{\emph{Lipschitz Jacobian only. Goal: $\cG_L(x)\le\eps$ or $\hG_L(x)\le\eps$ in \eqref{eq:gm}}}\\
\citet{nesterov2007modified}, Thm.~1 & norm model & $O\bigl(\frac{L\Delta}{\eps^{2}}\bigr)$\\
\citet{cartis2011evaluation} & composite regularization & $O\bigl(\frac{1}{\eps^{2}}\bigr)$\\
\textbf{This paper}, Theorem~\ref{thm:stat-upper} & Algorithms \ref{alg:ts} and \ref{alg:norm} & $\max\{1,\lceil2L\Delta/\eps^2\rceil\}$\\
\textbf{This paper}, Theorem~\ref{thm:stat-lower} & any GN-type method & $\ge\bigl\lfloor\frac{L\Delta}{816\,\eps^{2}}+\frac12\bigr\rfloor$\\
\midrule
\multicolumn{3}{@{}l}{\emph{Solvable system, $F'(x)F'(x)^{\T}\succeq\mu I$ on the level set. Goal: $f\le\eps$}}\\
\citet{nesterov2007modified}, Thm.~3$^{\ast}$ & norm model (Alg.~\ref{alg:norm}) & $\frac{2Lf(x_0)}{\mu}+\log_{2}\log_{2}\frac{\mu}{L\eps}+2$\\
\citet{nesterov2020flexible}, Thm.~1 & three squares (Alg.~\ref{alg:ts}) & $2\bigl(\frac{Lf(x_0)}{\mu}+1\bigr)\ln\frac{f(x_0)}{\eps}$\\
\citet{yudin2021flexible} & three squares & $\frac{16Lf(x_0)}{\mu}+O\bigl(\log\frac{\mu}{L\eps}\bigr)$\\
\citet{shi2026lower} & deterministic, all queries$^{\dagger}$ & $\ge c\bigl(\frac{Lf(x_0)}{\mu}+\log\log\frac{\mu}{L\eps}\bigr)$\\
\textbf{This paper}, Corollary~\ref{cor:pl-complexity} & three squares (Alg.~\ref{alg:ts}) & $\frac{4Lf(x_0)}{\mu}+\log_{2}\log_{2}\frac{\mu}{L\eps}+5$\\
\textbf{This paper}, Theorem~\ref{thm:nd-lower} & any GN-type method & $\ge\bigl\lfloor\frac{Lf(x_0)}{51\,\mu}\bigr\rfloor$\\
\midrule
\multicolumn{3}{@{}l}{\emph{Solvable system, $\norm{F'(x)^{\T}F(x)}^{2}\ge\mu f(x)^{2}$ on the level set. Goal: $f\le\eps$}}\\
\textbf{This paper}, Corollary~\ref{cor:pl-complexity} & norm model (Alg.~\ref{alg:norm}) & $\frac{4Lf(x_0)}{\mu}+\log_{2}\log_{2}\frac{\mu}{L\eps}+1$\\
\textbf{This paper}, Corollary~\ref{cor:pl-complexity} & three squares (Alg.~\ref{alg:ts}) & $\frac{8Lf(x_0)}{\mu}+\log_{3/2}\log_{2}\frac{\mu}{L\eps}+5$\\
\textbf{This paper}, Theorem~\ref{thm:nd-lower} & any GN-type method & $\ge\bigl\lfloor\frac{Lf(x_0)}{51\,\mu}\bigr\rfloor$\\
\midrule
\multicolumn{3}{@{}l}{\emph{Positive floor $\fstar>0$, $\norm{F'(x)^{\T}F(x)}^{2}\ge\mu\bigl(f(x)^{2}-\fstar^{2}\bigr)$. Goal: $f-\fstar\le\eps$}}\\
\textbf{This paper}, Theorem~\ref{thm:floor-upper} & Algorithms \ref{alg:ts} and \ref{alg:norm} & $\frac{36L\Delta}{\mu}+\bigl(18+\frac{32L\fstar}{\mu}\bigr)\lnp\frac{\max\{\fstar,\,\mu/L\}}{\eps}$\\
\textbf{This paper}, Proposition~\ref{prop:floor-lower}(a) & any GN-type method & $\ge\Bigl\lfloor\frac{L}{51\,\mu}\sqrt{f(x_0)^{2}-\fstar^{2}}\Bigr\rfloor$\\
\textbf{This paper}, Proposition~\ref{prop:floor-lower}(b)$^{\ddagger}$ & any GN-type method & $\Omega\bigl(\frac{L\fstar}{\mu}\log(\Delta/\eps)\bigr)$\\
\bottomrule
\end{tabular}
\caption{Nonlinear systems with an $L$-Lipschitz Jacobian and the merit function $f=\norm{F}$: number of calls
of the linearization oracle. Upper bounds hold for the named method, lower bounds for every method of
the named class on a worst-case instance; $\Delta=f(x_0)-\fstar$. $^{\ast}$The count follows from the one-step
estimates of that theorem as in Corollary~\ref{cor:pl-complexity}. Real-valued sufficient budgets are rounded up; accuracy ranges are those of the cited results.
$^{\dagger}$This row counts all oracle queries and requires regularity only at the query points. $^{\ddagger}$By reduction to the lower bound of \citet{yue2023lower}, in the
parameter range of that result.}
\label{tab:nonconvex}
\end{table}

\begin{table}[ht]
\centering
\small
\renewcommand{\arraystretch}{1.32}
\begin{tabular}{@{}>{\raggedright\arraybackslash}p{4.9cm}>{\raggedright\arraybackslash}p{4.35cm}>{\raggedright\arraybackslash}p{5.1cm}@{}}
\toprule
Source & Method & Number of linearizations\\
\midrule
\multicolumn{3}{@{}l}{\emph{Minorizing model (Assumption~\ref{ass:C}). Goal: $f-\fstar\le\eps$}}\\
\citet{nesterov2018lectures}, Section~2.3 & optimal method for minimax problems & $O\Bigl(\sqrt{\frac{LR^{2}}{\eps}}\Bigr)$\\
\citet{gasnikov2019fast} & fast gradient method with a model & $O\Bigl(\sqrt{\frac{LR^{2}}{\eps}}\Bigr)$\\
\textbf{This paper}, Theorem~\ref{thm:agn} & Algorithm \ref{alg:agn} & $\sqrt{\frac{2LR^{2}}{\eps}}$\\
\citet{nesterov2018lectures}, Thm.~2.1.7 & any GN-type method & $\ge\sqrt{\frac{3LR^{2}}{32\,\eps}}-1$\\
\midrule
\multicolumn{3}{@{}l}{\emph{Minorizing model, sharpness with constant $\gamma$, known $\fstar$. Goal: $f-\fstar\le\eps$}}\\
\textbf{This paper}, Theorem~\ref{thm:restart}(i) & prox-linear steps without acceleration & $\frac{2L\delta_0}{\gamma^{2}}+\log_{2}\log_{2}\frac{\gamma^{2}}{L\eps}+2$\\
\textbf{This paper}, Theorem~\ref{thm:restart}(ii) & Algorithm \ref{alg:restart} & $7\sqrt{\frac{L\delta_0}{\gamma^{2}}}+\log_{2}\log_{2}\frac{\gamma^{2}}{L\eps}+1$\\
\textbf{This paper}, Theorem~\ref{thm:convex-lower} & any GN-type method & $>\sqrt{\frac{L\delta_0}{6\gamma^{2}}}$ \ (to reach $\frac17\delta_0$)\\
\bottomrule
\end{tabular}
\caption{Convex composite problems $\min_x h(F(x))$ whose Gauss--Newton model minorizes the objective:
number of calls of the linearization oracle; $R=\dist(x_0,\Xstar)$ and $\delta_0=f(x_0)-\fstar$. The lower bound of
the first block is the classical bound for smooth convex minimization, which is the case $m=1$ of the
class.}
\label{tab:convex}
\end{table}

\subsection{Ideas behind the results}

\paragraph{One hard family for all nonconvex regimes.} The lower bounds are built on scalar chain
functions in the spirit of \citet{carmon2020lower}: the gradient at a point supported on the first $j$
coordinates is supported on the first $j+1$ coordinates, so a method of Gauss--Newton type discovers one
coordinate per oracle call. We use an explicit piecewise quadratic chain with a $17$-Lipschitz gradient.
With a saturating last link it gives the stationarity bound. For the nondegenerate bound the saturation
is the obstacle, because a function that is bounded below must have small gradients somewhere. We
replace the last link by an \emph{elbow}, a smooth minimum of two linear functions of the last two
coordinates, which keeps the gradient norm bounded below on the whole space and still hides the
direction of descent until all coordinates have been discovered (Section~\ref{sec:lower}, Figure~\ref{fig:chain}).

\paragraph{Distance to a lower level.} Under the Polyak--\L{}ojasiewicz inequality we bound the distance to a point on a prescribed lower residual level. Comparing the model minimizer with this point gives the one-step estimates for zero and positive residual floors without a bound on the norm of the Jacobian (Section~\ref{sec:nonconvex}).

\paragraph{Models and levels.} In the convex composite setting the Gauss--Newton model gives an upper bound
after adding a quadratic term and is itself a lower model of the merit function, which is the structure required by accelerated methods with
models. The Gauss--Newton step itself is a projection onto a level set of the linearized residual; with
a feasible level zero it is the minimum-norm undamped Gauss--Newton step and, for one equation with a nonzero gradient, the subgradient step of
\citet{polyak1969minimization} with the known optimal value. The restart rule of Algorithm~\ref{alg:restart}
uses the same known level, in the spirit of level methods
\citep{lemarechal1995new,lan2015bundle} (Section~\ref{sec:convex}).

\paragraph{Implementation.} A Gauss--Newton-type method is practical only if its subproblem is solved at
the cost of a few linear solves. Section~\ref{sec:implementation} shows that the norm-model step is the
solution of a scalar secular equation with a concave left-hand side, that one factorization or one
Golub--Kahan Krylov space serves all values of the regularization parameter met in the backtracking and
in the secular equation, that inexact steps certified by a computable test keep the global guarantees, and
that a subspace embedding bounds the condition numbers of all preconditioned shifted systems independently of the conditioning of the original Jacobian.

\subsection{Related work}
\label{sec:related}

\paragraph{Gauss--Newton and Levenberg--Marquardt methods.} Global complexity bounds of order $\eps^{-2}$ for
the stationarity of Levenberg--Marquardt and prox-linear methods were obtained by
\citet{ueda2010global}, \citet{cartis2011evaluation}, \citet{lewis2016proximal}, \citet{drusvyatskiy2019efficiency} and
\citet{bergou2020convergence}; \citet{marumo2023majorization} analyse a majorization-minimization variant. Local
quadratic convergence under error-bound conditions goes back to \citet{yamashita2001rate} and
\citet{fan2005quadratic}; linear convergence of proximal methods under error bounds and quadratic growth is
studied by \citet{drusvyatskiy2018error}. The model with the unsquared norm and the two-phase global
estimate are due to \citet{nesterov2007modified}; the convex composite Gauss--Newton method to
\citet{burke1995gauss}. The damping proportional to the residual norm in \eqref{eq:ts-intro} is the least-squares
counterpart of the regularization of Newton's method by a power of the gradient norm
\citep{polyak2009regularized,mishchenko2023regularized,doikov2024gradient}.

\paragraph{Lower bounds.} Lower bounds for smooth convex minimization and for Krylov methods are
classical \citep{nemirovski1983problem,nemirovski1992information,nesterov2018lectures}. For stationary points of smooth
nonconvex functions they were proved by \citet{carmon2020lower,carmon2021lower}, and for functions satisfying the
Polyak--\L{}ojasiewicz inequality by \citet{yue2023lower}. The closest work to ours is \citet{shi2026lower},
who prove a lower bound of order $\frac{L\Delta}{\sigma^{2}}+\log\log\frac{\sigma^{2}}{L\eps}$ for reaching
$\eps$-feasibility of a nonlinear equality constraint when the Jacobian is $\sigma$-regular at the points
queried by the method, and show that a damped Newton method attains it. Since their regularity
condition is imposed only at the queried points, it remains open in that work whether the bound holds
in the class of uniformly nondegenerate systems of \citet{nesterov2007modified};
Theorem~\ref{thm:nd-lower} shows that it does. The other regimes of Tables~\ref{tab:nonconvex} and
\ref{tab:convex}, the sharpened analysis of the method of three squares and the implementation results are
not considered there.

\paragraph{Acceleration, models and levels.} Accelerated methods for composite and minimax problems are
described in \citet{nesterov2013gradient,nesterov2018lectures}; the abstraction of a model of the objective and the
corresponding fast methods are due to \citet{devolder2014first}, \citet{gasnikov2019fast} and
\citet{stonyakin2021inexact}, with the method of similar triangles of \citet{gasnikov2018universal} as the basic
scheme. An accelerated prox-linear method is analysed by \citet{drusvyatskiy2019efficiency}. Level methods were
introduced by \citet{lemarechal1995new} and accelerated by \citet{lan2015bundle}; level-set reformulations are
studied by \citet{aravkin2019level}. Restart schemes under sharpness are analysed by
\citet{nemirovskii1985optimal}, \citet{roulet2020sharpness} and \citet{renegar2022simple}.

\paragraph{Relation to the conference version.} A preliminary version of this work considered lower bounds
for restricted families of damped updates on fixed instances. The present paper replaces them by
bounds for the whole class of Definition~\ref{def:gn}, adds the convex regimes and the implementation
section, and restates all upper bounds with new proofs. Appendix~\ref{app:tools} describes the automated tools
that were used in the preparation of the paper.

\subsection{Outline and notation}

Section~\ref{sec:setup} states the assumptions and the two local models. Section~\ref{sec:methods} presents the
algorithms. Sections~\ref{sec:nonconvex} and \ref{sec:lower} contain the upper and the lower bounds for nonlinear
systems, Section~\ref{sec:convex} the convex composite theory, Section~\ref{sec:implementation} the linear algebra,
Section~\ref{sec:experiments} the experiments. All proofs are in the appendix.

Norms of vectors are Euclidean and norms of matrices are operator norms. For a matrix $A$ we write
$A^{\T}$ for its transpose, $A^{+}$ for its pseudoinverse and $\range(A)$ for its range;
$A\succeq B$ means that $A-B$ is positive semidefinite. The coordinate vectors are $e_1,e_2,\dots$ and
$\E_j=\spn\{e_1,\dots,e_j\}$, $\E_0=\{0\}$. For a set $X$, $\dist(x,X)=\inf_{y\in X}\norm{x-y}$.

\section{Problem Classes and Local Models}
\label{sec:setup}

\subsection{Assumptions}

Let $F:\R^{n}\to\R^{m}$ be continuously differentiable with Jacobian $J(x)=F'(x)\in\R^{m\times n}$, let
$f(x)=\norm{F(x)}$, $\fstar=\inf_{x}f(x)$, and let $\cL_0=\{x:\ f(x)\le f(x_0)\}$ be the level set of the starting point.

\begin{assumption}[Lipschitz Jacobian]\label{ass:L}
For all $x,y\in\R^{n}$, $\norm{J(x)-J(y)}\le L\norm{x-y}$. We take a positive upper bound $L$ whenever it is used as a regularization parameter or in a denominator.
\end{assumption}

\begin{assumption}[Polyak--\L{}ojasiewicz inequality]\label{ass:PL}
There is $\mu>0$ such that for all $x\in\cL_0$
\begin{equation}\label{eq:PL}
 \norm{J(x)^{\T}F(x)}^{2}\ \ge\ \mu\bigl(f(x)^{2}-\fstar^{2}\bigr).
\end{equation}
\end{assumption}

\begin{assumption}[Uniform nondegeneracy]\label{ass:ND}
There is $\mu>0$ such that $J(x)J(x)^{\T}\succeq\mu I_m$ for all $x\in\cL_0$.
\end{assumption}

Assumption~\ref{ass:L} is the only smoothness requirement of the paper; no bound on $\norm{J(x)}$ is imposed
unless stated explicitly. Inequality \eqref{eq:PL} is the Polyak--\L{}ojasiewicz inequality
$\norm{\nabla f_2(x)}^{2}\ge2\mu\,(f_2(x)-\inf f_2)$ for the least-squares objective $f_2=\frac12\norm{F}^{2}$
\citep{polyak1963gradient,karimi2016linear}. We call the system \emph{solvable} when $\fstar=0$; then \eqref{eq:PL} reads
$\norm{J(x)^{\T}F(x)}\ge\sqrt{\mu}\,\norm{F(x)}$, and since $\nabla f(x)=\frac{J(x)^{\T}F(x)}{\norm{F(x)}}$ wherever
$F(x)\neq0$, it says that the gradient of the merit function has norm at least $\sqrt\mu$ away from the
roots. Assumption~\ref{ass:ND} is condition (1.10) of \citet{nesterov2020flexible} and the uniform dual
nondegeneracy of \citet{nesterov2007modified}. It requires $m\le n$ and implies Assumption~\ref{ass:PL} with
$\fstar=0$: indeed $\norm{J^{\T}F}^{2}=\ip{JJ^{\T}F}{F}\ge\mu\norm{F}^{2}$, and the infimum of $f$ is zero by
Lemma~\ref{lem:curve} below. The converse fails: for $m>n$ a solvable system can satisfy
Assumption~\ref{ass:PL} but never Assumption~\ref{ass:ND}.

Three examples fix the ideas. For a consistent linear system $F(x)=Ax-b$ the Jacobian is constant. When $A\ne0$, \eqref{eq:PL} holds with $\mu$ equal to the smallest positive eigenvalue of $AA^{\T}$. When $A=0$, consistency gives $F\equiv0$. For an over-parameterized regression
model with $m$ residuals and $n>m$ parameters, $J(x)J(x)^{\T}$ is the Gram matrix of the gradients of the
residuals and Assumption~\ref{ass:ND} states that it is uniformly positive definite, which is the regime in
which the training residual can be driven to zero. For one equation, $m=1$, Assumption~\ref{ass:ND} reads
$\norm{\nabla F(x)}^{2}\ge\mu$; this case will carry the lower bounds.

\subsection{Two upper models}

For $x,y\in\R^{n}$ let $\lin{x}{y}=F(x)+J(x)(y-x)$ be the linearization of $F$ at $x$. For $\beta>0$ define the
\emph{norm model} and, at points with $F(x)\ne0$, the \emph{three-squares model}:
\begin{align}
 \psin_{x,\beta}(y)&=\norm{\lin{x}{y}}+\frac{\beta}{2}\norm{y-x}^{2},\label{eq:norm-model}\\
 \psit_{x,\beta}(y)&=\frac{1}{2}f(x)+\frac{\norm{\lin{x}{y}}^{2}}{2f(x)}+\frac{\beta}{2}\norm{y-x}^{2}.\label{eq:ts-model}
\end{align}
The second model is obtained from the first by the elementary inequality
$a\le\frac{\tau}{2}+\frac{a^{2}}{2\tau}$, valid for $a\ge0$ and $\tau>0$ with equality at $\tau=a$, applied with
$a=\norm{\lin{x}{y}}$ and $\tau=f(x)$. Its three terms are the three squares of the name: the model is a
convex quadratic function of $y$.

\begin{lemma}[\citealp{nesterov2020flexible}, Lemma~1]\label{lem:major}
Under Assumption~\ref{ass:L}, for all $x,y$, all $\beta\ge L$ and $F(x)\neq0$,
\begin{equation}\label{eq:major}
 f(y)\ \le\ \psin_{x,\beta}(y)\ \le\ \psit_{x,\beta}(y),\qquad
 \psit_{x,\beta}(y)-\psin_{x,\beta}(y)=\frac{\bigl(f(x)-\norm{\lin{x}{y}}\bigr)^{2}}{2f(x)}.
\end{equation}
\end{lemma}

Both models are strongly convex in $y$, so each has a unique minimizer:
\[
 \Tn_{\beta}(x)=\argmin_{y}\psin_{x,\beta}(y),\qquad \Tt_{\beta}(x)=\argmin_{y}\psit_{x,\beta}(y).
\]
At a root we extend both iteration maps by $\Tn_{\beta}(x)=\Tt_{\beta}(x)=x$. Away from the roots the minimizer of the quadratic model is explicit, with $J=J(x)$, $F=F(x)$, $f=f(x)$:
\begin{equation}\label{eq:ts-step}
 \Tt_{\beta}(x)=x-\bigl(J^{\T}J+\beta f\,I_n\bigr)^{-1}J^{\T}F=x-J^{\T}\bigl(JJ^{\T}+\beta f\,I_m\bigr)^{-1}F .
\end{equation}
This is a Levenberg--Marquardt step whose damping parameter $\lambda=\beta f(x)$ is proportional to the
current residual. Along a sequence approaching a root, this damping tends to zero. Under Assumption~\ref{ass:ND}, the inverse of $JJ^{\T}$ stays bounded on $\cL_0$, and the regularized step approaches the minimum-norm Gauss--Newton step. The minimizer of the norm model has the same form with a
smaller damping parameter that solves a scalar equation (Proposition~\ref{prop:secular}):
\begin{equation}\label{eq:norm-step}
 \Tn_{\beta}(x)=x-\bigl(J^{\T}J+\lambda I_n\bigr)^{-1}J^{\T}F,\qquad \lambda=\beta\,\norm{\lin{x}{\Tn_{\beta}(x)}}\le\beta f(x),
\end{equation}
with the convention that $\lambda=0$ gives the minimum-norm Gauss--Newton step $x-J^{+}F$.
Figure~\ref{fig:models}(a) shows the two models for a scalar equation.

\begin{lemma}[Model decrease]\label{lem:decrease}
Let $F(x)\ne0$ and $\beta>0$. Then
\begin{align}
 f(x)-\psin_{x,\beta}(\Tn_{\beta}(x))&\ \ge\ \frac{\beta}{2}\norm{\Tn_{\beta}(x)-x}^{2},\label{eq:dec-norm}\\
 f(x)-\psit_{x,\beta}(\Tt_{\beta}(x))&\ =\ \frac{1}{2f(x)}\ip{JJ^{\T}\bigl(JJ^{\T}+\beta f(x)I_m\bigr)^{-1}F}{F}\ \ge\ \frac{\beta}{2}\norm{\Tt_{\beta}(x)-x}^{2}.\label{eq:dec-ts}
\end{align}
\end{lemma}

The identity in \eqref{eq:dec-ts} is Lemma~2 of \citet{nesterov2020flexible}. The next lemma places the
methods of this paper in the class of Definition~\ref{def:gn}.

\begin{lemma}[Steps stay in the row space]\label{lem:range}
For every $x$, $\beta>0$ and $\lambda\ge0$, the vectors $\Tn_{\beta}(x)-x$, $\Tt_{\beta}(x)-x$,
$-(J^{\T}J+\lambda I)^{-1}J^{\T}F$ (for $\lambda>0$), $-J^{+}F$ and $J^{\T}F$ belong to $\range(J(x)^{\T})$. The same holds for
the minimizer of either model over any subspace of $\range(J(x)^{\T})$ and for every iterate of a Krylov
method applied to the normal equations and started from zero.
\end{lemma}

\subsection{Measures of stationarity}

When no regularity is assumed, the natural accuracy measure of a model-based method is the length of
its own step. For $\beta>0$ we set
\begin{equation}\label{eq:gm}
 \cG_{\beta}(x)=\beta\norm{\Tn_{\beta}(x)-x},\qquad \hG_{\beta}(x)=\beta\norm{\Tt_{\beta}(x)-x}.
\end{equation}
The first quantity is the norm of the prox-linear gradient mapping of
\citet{drusvyatskiy2019efficiency}; it depends on the point only. Both vanish exactly at the points where
$J(x)^{\T}F(x)=0$, and they compare with the gradient of the merit function as follows.

\begin{lemma}[Stationarity measures]\label{lem:measures}
Let $F(x)\neq0$ and $\beta>0$. Then
\begin{equation}\label{eq:measures}
 \hG_{\beta}(x)\ \le\ \cG_{\beta}(x)\ \le\ \norm{\nabla f(x)}=\frac{\norm{J(x)^{\T}F(x)}}{\norm{F(x)}} ,
\end{equation}
and if $\norm{J(x)}\le M$, then
$\hG_{\beta}(x)\ \ge\ \dfrac{\beta f(x)}{\beta f(x)+M^{2}}\,\norm{\nabla f(x)}$.
\end{lemma}

Thus the three measures are equivalent up to the factor $1+\frac{M^{2}}{\beta f(x)}$, which is of order one as
long as the residual is not small relative to $\frac{M^{2}}{\beta}$.

\section{The Methods}
\label{sec:methods}

We present the two basic methods for nonlinear systems. Their accelerated versions for the convex
composite setting are Algorithms~\ref{alg:agn} and \ref{alg:restart} of Section~\ref{sec:convex}.

\subsection{Method of three squares and norm-model Gauss--Newton method}

Both methods repeat one operation: linearize $F$ at the current point, minimize an upper model, and
accept the minimizer if the model value bounds the new residual. By Lemma~\ref{lem:major} the test is
passed whenever the regularization parameter is at least $L$, so the constant $L$ need not be known: the
parameter is doubled until the test is passed and halved after each iteration, as in the scheme (2.22)
of \citet{nesterov2020flexible}.

\begin{algorithm}[H]
\caption{Method of three squares \citep{nesterov2020flexible} with backtracking}
\label{alg:ts}
\begin{algorithmic}[1]
\Require starting point $x_0$, initial estimate $L_0>0$, tolerance $\eps\ge0$
\For{$k=0,1,2,\dots$}
  \State call the oracle: $r_k=F(x_k)$, $J_k=F'(x_k)$; set $f_k=\norm{r_k}$; \textbf{if} $f_k\le\eps$ \textbf{then stop}
  \State prepare $J_k$ for shifted solves (one factorization or one Krylov space, Section~\ref{sec:implementation})
  \State $M\gets L_k$
  \Loop
     \State $h\gets-\bigl(J_k^{\T}J_k+Mf_k\,I\bigr)^{-1}J_k^{\T}r_k$ \Comment{minimizer of $\psit_{x_k,M}$}
     \If{$\norm{F(x_k+h)}\le\frac12f_k+\frac{1}{2f_k}\norm{r_k+J_kh}^{2}+\frac{M}{2}\norm{h}^{2}$} \textbf{break} \EndIf
     \State $M\gets2M$
  \EndLoop
  \State $x_{k+1}\gets x_k+h$,\quad $M_k\gets M$,\quad $L_{k+1}\gets\frac{M}{2}$
\EndFor
\end{algorithmic}
\end{algorithm}

\begin{algorithm}[H]
\caption{Norm-model Gauss--Newton method \citep{nesterov2007modified} with backtracking}
\label{alg:norm}
\begin{algorithmic}[1]
\Require starting point $x_0$, initial estimate $L_0>0$, tolerance $\eps\ge0$
\For{$k=0,1,2,\dots$}
  \State call the oracle: $r_k=F(x_k)$, $J_k=F'(x_k)$; set $f_k=\norm{r_k}$; \textbf{if} $f_k\le\eps$ \textbf{then stop}
  \State prepare $J_k$ for the shifted solves $h(\lambda)=-\bigl(J_k^{\T}J_k+\lambda I\bigr)^{-1}J_k^{\T}r_k$
  \State $M\gets L_k$
  \Loop
     \State choose $\lambda$ by the zero-shift test or the positive secular root in Algorithm~\ref{alg:secular}
     \State $h\gets h(\lambda)$ \Comment{minimizer of $\psin_{x_k,M}$}
     \If{$\norm{F(x_k+h)}\le\norm{r_k+J_kh}+\frac{M}{2}\norm{h}^{2}$} \textbf{break} \EndIf
     \State $M\gets2M$
  \EndLoop
  \State $x_{k+1}\gets x_k+h$,\quad $M_k\gets M$,\quad $L_{k+1}\gets\frac{M}{2}$
\EndFor
\end{algorithmic}
\end{algorithm}

With a known constant $L$ one sets $M\equiv L$ and skips the inner loop; this is the version analysed in
the theorems of Section~\ref{sec:nonconvex}, and Remark~\ref{rem:adaptive} explains what changes with
backtracking.

\paragraph{How the methods work.} Each iteration calls the linearization oracle once. The trial points of
the inner loop need only residual evaluations, and all of them reuse the factorization of $J_k$, so each shift costs a diagonal solve in singular-vector coordinates; forming a trial point also requires a change of basis (Section~\ref{sec:implementation}). The
acceptance test guarantees the decrease
\begin{equation}\label{eq:accept}
 f(x_k)-f(x_{k+1})\ \ge\ f(x_k)-\min_{y}\psit_{x_k,M_k}(y)\quad\text{or}\quad f(x_k)-f(x_{k+1})\ \ge\ f(x_k)-\min_{y}\psin_{x_k,M_k}(y),
\end{equation}
respectively, so the whole analysis reduces to lower bounds on the model decrease. The two methods
differ in one respect. The method of three squares fixes the damping at $M f_k$ and its step is a single
linear solve. The norm-model method lets the model choose the damping
$\lambda_k=M\norm{r_k+J_kh}\le Mf_k$. The positive damping solves a scalar equation and can be approximated by Newton iteration.
The norm-model step is at least as long as the three-squares step: in the far regime both methods behave alike, near a nondegenerate
solution the norm-model method takes the undamped Gauss--Newton step as soon as it is safe
(Proposition~\ref{prop:secular}).

\begin{lemma}[Backtracking]\label{lem:backtracking}
Under Assumption~\ref{ass:L}, Algorithms~\ref{alg:ts} and \ref{alg:norm} are well defined, the accepted
parameters satisfy $M_k\le\max\{L_0,2L\}$, and the first $N\ge1$ completed iterations use $N$ oracle calls and at most
$2N+\log_{2}\frac{\max\{L_0,2L\}}{2L_0}$ residual evaluations at trial points.
\end{lemma}

\subsection{A worked example}

\begin{figure}[ht]
\centering
\includegraphics[width=\textwidth]{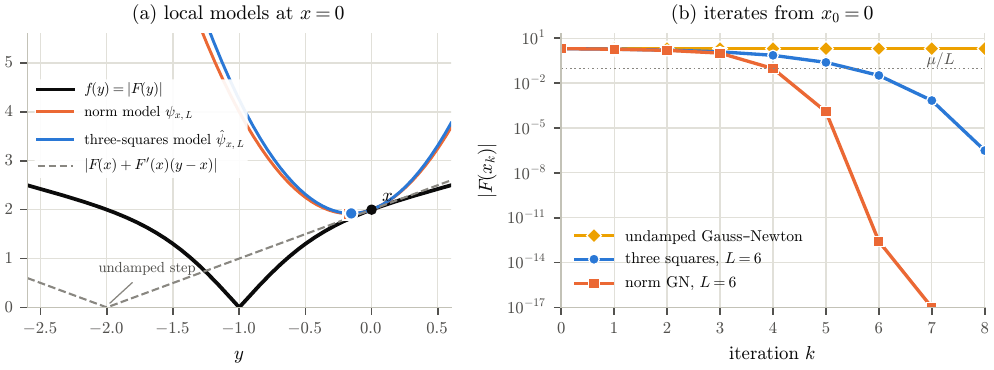}
\caption{Example~\ref{ex:scalar}. (a)~The merit function $f=|F|$, the modulus of the linearization at
$x=0$, and the two upper models with $\beta=L=6$; the square and the circle mark the model minimizers
$\Tn_{L}(x)$ and $\Tt_{L}(x)$. (b)~Residuals of the undamped Gauss--Newton method, which cycles, and of
Algorithms~\ref{alg:ts} and \ref{alg:norm} with $M\equiv L$.}
\label{fig:models}
\end{figure}

\begin{example}\label{ex:scalar}\normalfont{}
Consider one equation with one unknown,
\[
 F(x)=(x+1)+\frac{2(x+1)}{1+(x+1)^{2}},\qquad x_0=0 .
\]
The root is $x_{*}=-1$, and a direct computation gives $\frac34\le F'(x)\le3$ and $|F''(x)|\le6$, so
Assumptions~\ref{ass:L} and \ref{ass:ND} hold with $L=6$ and $\mu=\frac{9}{16}$. The undamped
Gauss--Newton (Newton) method started at $x_0=0$ produces $x_1=-2$, $x_2=0$ and cycles forever with
$|F(x_k)|=2$: uniform nondegeneracy does not make the undamped method globally convergent. The two
models at $x_0$ are shown in Figure~\ref{fig:models}(a). Both are upper bounds of $f=|F|$ that touch it at
$x_0$; the undamped step goes to the root $y=-2$ of the linearization, far outside the region where the
linearization is accurate. The norm-model and three-squares minimizers are $-1/6$ and $-2/13$, respectively. The floating-point iterations
of Algorithms~\ref{alg:ts} and \ref{alg:norm} with $M\equiv L$ are shown in Figure~\ref{fig:models}(b). For both
there is a first phase in which the residual decreases by an amount of order $\frac{\mu}{L}\approx0.09$ per
step, and a second phase of quadratic convergence that starts when the residual is of order
$\frac{\mu}{L}$:
\begin{center}\small\setlength{\tabcolsep}{4pt}
\begin{tabular}{@{}lccccccccc@{}}
\toprule
$k$ & 0 & 1 & 2 & 3 & 4 & 5 & 6 & 7 & 8\\
\midrule
three squares & $2.00$ & $1.83$ & $1.60$ & $1.23$ & $0.71$ & $0.24$ & $3.2\cdot10^{-2}$ & $6.8\cdot10^{-4}$ & $3.1\cdot10^{-7}$\\
norm model & $2.00$ & $1.82$ & $1.53$ & $1.00$ & $9.3\cdot10^{-2}$ & $1.2\cdot10^{-4}$ & $2.6\cdot10^{-13}$ & $0$ & \\
\bottomrule
\end{tabular}
\end{center}
Theorem~\ref{thm:pl-upper} guarantees at most $\frac{4Lf(x_0)}{\mu}\approx85$ and $\frac{2Lf(x_0)}{\mu}\approx43$ steps for the
first phase of the two methods; the worst case is far from this particular instance. With
backtracking from $L_0=1$, Algorithm~\ref{alg:ts} accepts every first trial and gives a floating-point residual of zero after five iterations, because the local curvature along the trajectory is smaller than the global constant $L=6$.
\end{example}

\begin{remark}[Three squares as a level method]\label{rem:level-ts}\normalfont{}
The identity $\norm{u}=\inf_{\tau>0}\bigl(\frac{\tau}{2}+\frac{\norm{u}^{2}}{2\tau}\bigr)$ shows that
$\psin_{x,\beta}(y)=\inf_{\tau>0}\bigl(\frac{\tau}{2}+\frac{\norm{\lin{x}{y}}^{2}}{2\tau}+\frac{\beta}{2}\norm{y-x}^{2}\bigr)$. The parameter $\tau$ is a
guess of the linearized residual at the next point, that is, a target level. The method of three squares
takes the current level $\tau=f(x_k)$. The norm model minimizes over levels, with the limiting level $\tau\downarrow0$ when the linearized residual vanishes. Section~\ref{sec:levels}
develops this point of view.
\end{remark}

\section{Upper Bounds for Nonlinear Systems}
\label{sec:nonconvex}

This section gives the guarantees of Algorithms~\ref{alg:ts} and \ref{alg:norm} in the three nonconvex
regimes of Table~\ref{tab:nonconvex}. The statements are for the constant parameter $M\equiv L$;
Remark~\ref{rem:adaptive} covers backtracking. Proofs are in Appendix~\ref{app:upper}.

\subsection{No regularity: short steps}

\begin{theorem}[Stationarity]\label{thm:stat-upper}
Let Assumption~\ref{ass:L} hold and let $x_0,x_1,\dots$ be generated by Algorithm~\ref{alg:ts} or by
Algorithm~\ref{alg:norm} with $M\equiv L$ and $\eps=0$. Extend stopped runs by repeating the root. Then for every $N\ge1$
\begin{equation}\label{eq:stat-sum}
 \frac{L}{2}\sum_{k=0}^{N-1}\norm{x_{k+1}-x_k}^{2}\ \le\ f(x_0)-f(x_N)\ \le\ \Delta ,
\end{equation}
so that $\min_{0\le k<N}L\norm{x_{k+1}-x_k}\le\sqrt{\frac{2L\Delta}{N}}$. In particular, for $\eps>0$, among the first
$\max\{1,\lceil2L\Delta/\eps^{2}\rceil\}$ iterates of Algorithm~\ref{alg:norm} there is one with $\cG_{L}(x_k)\le\eps$, and among those of
Algorithm~\ref{alg:ts} there is one with $\hG_{L}(x_k)\le\eps$. If moreover $\fstar>0$ and $\norm{J(x)}\le M_J$ on
$\cL_0$, then for both algorithms
\begin{equation}\label{eq:stat-grad}
 \min_{0\le k<N}\norm{\nabla f(x_k)}\ \le\ \Bigl(1+\frac{M_J^{2}}{L\fstar}\Bigr)\sqrt{\frac{2L\Delta}{N}} .
\end{equation}
\end{theorem}

Inequality \eqref{eq:stat-sum} for the norm model is Theorem~1 of \citet{nesterov2007modified}; for the
method of three squares it follows from \eqref{eq:dec-ts}, and \eqref{eq:stat-grad} is a version of Theorem~2 of
\citet{nesterov2020flexible} for the unsquared merit. Nothing more than stationarity can be expected at this
level of generality. For the scalar equation $F(x)=1-x^{2}$ and $x_0=0$ the Jacobian vanishes at the
starting point, so every method of Gauss--Newton type stays at $x_0$ forever by \eqref{eq:span}, although
the equation has two nondegenerate roots.

\subsection{Distance to a lower residual level}

All estimates under the Polyak--\L{}ojasiewicz inequality rest on the following lemma. It compares the
current point with a point at which the merit function is smaller by a prescribed amount and which is
not too far away.

\begin{lemma}[Distance to a lower level]\label{lem:curve}
Let Assumption~\ref{ass:L} hold, let $x\in\cL_0$, and let $\mu>0$ and $c\in[0,f(x))$ satisfy
$\norm{J(y)^{\T}F(y)}^{2}\ge\mu\bigl(f(y)^{2}-c^{2}\bigr)$ for all $y\in\cL_0$. Then for every
$\delta\in(0,f(x)-c]$ there is a point $z$ such that
\begin{equation}\label{eq:curve}
 f(z)=f(x)-\delta,\qquad \norm{z-x}\ \le\ \frac{1}{\sqrt\mu}\Bigl(\sqrt{f(x)^{2}-c^{2}}-\sqrt{(f(x)-\delta)^{2}-c^{2}}\Bigr).
\end{equation}
In particular, under Assumption~\ref{ass:PL} this holds with $c=\fstar$: the infimum $\fstar$ is attained
and $\dist(x,\Xstar)\le\sqrt{\frac{f(x)^{2}-\fstar^{2}}{\mu}}$, where $\Xstar=\{y:\ f(y)=\fstar\}$. In the solvable case
$\fstar=0$ the bound \eqref{eq:curve} reads $\norm{z-x}\le\frac{\delta}{\sqrt\mu}$, and there is a root within distance
$\frac{f(x)}{\sqrt\mu}$ of $x$.
\end{lemma}

The proof bounds the distance to a lower level of $\sqrt{f^2-c^2}$ using its gradient norm on
$\{y:c<f(y)\le f(x)\}$. Combining this distance bound with the linearization error gives,
for a model with parameter $\beta\ge L$,
\begin{equation}\label{eq:compare}
 \psin_{x,\beta}(z)\ \le\ f(z)+\beta\norm{z-x}^{2},
\end{equation}
so that the model minimum is at most $f(x)-\delta+\beta\norm{z-x}^{2}$, and one optimizes over $\delta$.
No bound on the Jacobian is needed, because the comparison point is defined by the function and not by the model.

\subsection{Solvable systems}

\begin{theorem}[One step for solvable systems]\label{thm:pl-upper}
Let Assumption~\ref{ass:L} hold, let $\fstar=0$, and let $x\in\cL_0$ with $F(x)\ne0$. Write $f=f(x)$,
$f_{+}^{\mathrm n}=f(\Tn_{L}(x))$ and $f_{+}^{\mathrm t}=f(\Tt_{L}(x))$ for the residuals after one step of
Algorithms~\ref{alg:norm} and \ref{alg:ts} with $M\equiv L$.
\begin{enumerate}[label=(\roman*),leftmargin=2em]
\item Under Assumption~\ref{ass:PL}:
\begin{equation}\label{eq:pl-norm}
 f_{+}^{\mathrm n}\le f-\frac{\mu}{4L}\ \ \text{if } f\ge\frac{\mu}{2L},\qquad
 f_{+}^{\mathrm n}\le\frac{L}{\mu}f^{2}\ \ \text{if } f\le\frac{\mu}{2L};
\end{equation}
\begin{equation}\label{eq:pl-ts}
 f-f_{+}^{\mathrm t}\ \ge\ \frac{\mu f}{2(2Lf+\mu)},\qquad
 f_{+}^{\mathrm t}\le\frac74\sqrt{\frac{L}{\mu}}\,f^{\frac32}\ \ \text{if } Lf\le\mu .
\end{equation}
\item Under Assumption~\ref{ass:ND}:
\begin{equation}\label{eq:nd-norm}
 f_{+}^{\mathrm n}\le f-\frac{\mu}{2L}\ \ \text{if } f\ge\frac{\mu}{L},\qquad
 f_{+}^{\mathrm n}\le\frac{L}{2\mu}f^{2}\ \ \text{if } f\le\frac{\mu}{L};
\end{equation}
\begin{equation}\label{eq:nd-ts}
 f-f_{+}^{\mathrm t}\ \ge\ \frac{\mu f}{2(Lf+\mu)},\qquad
 f_{+}^{\mathrm t}\le\frac{3L}{2\mu}f^{2}\ \ \text{if } Lf\le\mu .
\end{equation}
\end{enumerate}
\end{theorem}

Estimate \eqref{eq:nd-norm} is Theorem~3 of \citet{nesterov2007modified} and the first inequality of
\eqref{eq:nd-ts} is contained in the proof of Theorem~1 of \citet{nesterov2020flexible}. The second inequality
of \eqref{eq:nd-ts} is new relative to that preprint, which concludes from the value of the quadratic model
that the local rate is linear with the coefficient $\frac12$. The model value $\psit_{x,L}(\Tt_{L}(x))$ indeed
cannot be smaller than $\frac12f(x)$, but the residual at the new point is bounded by the tighter norm model
of Lemma~\ref{lem:major}, and
\[
 f(\Tt_{L}(x))\ \le\ \psin_{x,L}(\Tt_{L}(x))\ \le\ \frac{Lf^{2}}{\mu+Lf}+\frac{L}{2}\cdot\frac{\mu f^{2}}{(\mu+Lf)^{2}}\ \le\ \frac{3L}{2\mu}f^{2}
\]
when $Lf\le\mu$: the damping $Lf(x_k)$ vanishes with the residual and the method of three squares
converges quadratically. Under the Polyak--\L{}ojasiewicz inequality alone we prove the order $\frac32$ in \eqref{eq:pl-ts}.

\begin{corollary}[Complexity for solvable systems]\label{cor:pl-complexity}
Let the assumptions of Theorem~\ref{thm:pl-upper} hold and let $0<\eps\le\frac{\mu}{2L}$. The algorithms
with $M\equiv L$ satisfy $f(x_N)\le\eps$ for every $N$ that is not smaller than the following numbers:
\begin{center}\small
\renewcommand{\arraystretch}{1.35}\setlength{\tabcolsep}{5pt}
\begin{tabular}{@{}lll@{}}
\toprule
 & Algorithm~\ref{alg:norm} (norm model) & Algorithm~\ref{alg:ts} (three squares)\\
\midrule
Assumption~\ref{ass:ND} & $\frac{2Lf(x_0)}{\mu}+\log_{2}\log_{2}\frac{\mu}{L\eps}+2$ & $\frac{4Lf(x_0)}{\mu}+\log_{2}\log_{2}\frac{\mu}{L\eps}+5$\\
Assumption~\ref{ass:PL} & $\frac{4Lf(x_0)}{\mu}+\log_{2}\log_{2}\frac{\mu}{L\eps}+1$ & $\frac{8Lf(x_0)}{\mu}+\log_{3/2}\log_{2}\frac{\mu}{L\eps}+5$\\
\bottomrule
\end{tabular}
\end{center}
\end{corollary}

In every case the first term counts the steps of the global phase, in which the residual decreases by
a constant of order $\frac{\mu}{L}$, and the second term the steps of the local superlinear phase.
The global estimate $f(x_k)\le f(x_0)\exp\bigl(-\frac{\mu k}{2(Lf(x_0)+\mu)}\bigr)$ of
\citet{nesterov2020flexible} for the method of three squares gives $2\bigl(\frac{Lf(x_0)}{\mu}+1\bigr)\ln\frac{f(x_0)}{\eps}$
iterations; the corollary shows that the logarithm multiplies neither term. Section~\ref{sec:lower}
shows that the term $\frac{Lf(x_0)}{\mu}$ cannot be improved by any method of Gauss--Newton type.

\subsection{Systems with a positive residual floor}

When $\fstar>0$ the merit function is differentiable everywhere, its minimizers are not roots, and, wherever the residuals are twice differentiable, the term $\sum_iF_i(x)\nabla^{2}F_i(x)$ in the Hessian of $f_2$ can be nonzero even at a minimizer. The Gauss--Newton model omits this term. We obtain a linear convergence guarantee.

\begin{theorem}[Positive floor]\label{thm:floor-upper}
Let Assumptions~\ref{ass:L} and \ref{ass:PL} hold with $\fstar>0$, and let $x\in\cL_0$. Then, with the
notation of Theorem~\ref{thm:pl-upper},
\begin{align}
 f_{+}^{\mathrm n}-\fstar&\ \le\ \max\Bigl\{\frac12,\ 1-\frac{\mu}{16Lf(x)}\Bigr\}\bigl(f(x)-\fstar\bigr),\label{eq:floor-norm}\\
 f_{+}^{\mathrm t}-\fstar&\ \le\ \Bigl(1-\frac{\mu}{16Lf(x)+2\mu}\Bigr)\bigl(f(x)-\fstar\bigr).\label{eq:floor-ts}
\end{align}
Consequently both algorithms with $M\equiv L$ reach $f(x_N)-\fstar\le\eps$ as soon as
\begin{equation}\label{eq:floor-complexity}
 N\ \ge\ \frac{36L\Delta}{\mu}+\Bigl(18+\frac{32L\fstar}{\mu}\Bigr)\lnp\frac{\max\{\fstar,\mu/L\}}{\eps},
\end{equation}
where $\lnp t=\max\{\ln t,0\}$, and also as soon as $N\ge\bigl(2+\frac{16Lf(x_0)}{\mu}\bigr)\ln\frac{\Delta}{\eps}$ when $\Delta>0$. Both bounds use $\eps>0$.
\end{theorem}

Estimate \eqref{eq:floor-complexity} has two terms. The first one counts the steps of a global phase, which
lasts while $f(x_k)\ge\max\{2\fstar,\frac{\mu}{L}\}$ and in which the residual decreases by at least $\frac{\mu}{36L}$ per
step, as in the solvable case. The second one is the price of the floor: near the solution the gap
contracts by the factor $1-\bigl(18+\frac{32L\fstar}{\mu}\bigr)^{-1}$ per step, so the ratio $\frac{L\fstar}{\mu}$ multiplies
$\ln\frac1\eps$. Proposition~\ref{prop:floor-lower} gives separate lower bounds for these contributions in its stated parameter and accuracy ranges. As $\fstar\to0$ the second
term does not vanish in our estimate, because the argument through Lemma~\ref{lem:curve} loses the
superlinear rate; for $\fstar=0$ Theorem~\ref{thm:pl-upper} applies.

\begin{remark}[Backtracking]\label{rem:adaptive}\normalfont{}
With the backtracking of Algorithms~\ref{alg:ts} and \ref{alg:norm} the accepted parameters satisfy
$M_k\le\bar L=\max\{L_0,2L\}$ (Lemma~\ref{lem:backtracking}). Theorems~\ref{thm:stat-upper}, \ref{thm:pl-upper} and
\ref{thm:floor-upper} and Corollary~\ref{cor:pl-complexity} use $\bar L$ in place of $L$, with the qualifications below. In \eqref{eq:stat-sum} use $M_k/2$ inside the sum. The resulting short-step estimate is $\min_{k<N}M_k\norm{x_{k+1}-x_k}\le\sqrt{2\bar L\Delta/N}$. At the fixed comparison parameter $\bar L$, the same upper bound holds for the smallest stationarity measure of the corresponding method, and \eqref{eq:stat-grad} holds with $L=\bar L$. The proofs use the parameter only
through the acceptance test \eqref{eq:accept} and through an upper bound on the model at a comparison
point, which holds with $\frac{L+M_k}{2}\le\bar L$ in place of $L$. There is one exception: under
Assumption~\ref{ass:PL} alone, the local estimate of order $\frac32$ for Algorithm~\ref{alg:ts} is proved with
backtracking only if its acceptance test is replaced by the stronger test
$\norm{F(x_k+h)}\le\norm{r_k+J_kh}+\frac{M}{2}\norm{h}^{2}$, which is also passed for all $M\ge L$
(Appendix~\ref{app:upper}).
\end{remark}

\begin{remark}[What the assumptions exclude]\label{rem:necessity}\normalfont{}
Example~\ref{ex:scalar} shows that uniform nondegeneracy does not make the undamped Gauss--Newton
method convergent, so the regularization is essential. The equation $F(x)=1-x^{2}$ with $x_0=0$ shows
that nondegeneracy at the roots is not sufficient without a condition on the level set. Finally, for
$m>n$ a Polyak--\L{}ojasiewicz inequality can hold although no Jacobian is surjective, which is why
Theorem~\ref{thm:pl-upper}(i) is stated separately.
\end{remark}

\section{Lower Bounds for Nonlinear Systems}
\label{sec:lower}

We give lower bounds for stationarity, the global phase of a solvable system and the two contributions to the positive-floor rate. Each bound states the parameter and accuracy range of its hard instances. Proofs are in Appendix~\ref{app:lower}.

\subsection{The principle: one equation and a chain}

The hard instances have a single equation, $m=1$, whose left-hand side is a positive function on the
region visited by the method. For such a system $f=F$, the Jacobian is the row $\nabla F(x)^{\T}$, the
linearization oracle returns the pair $(F(x),\nabla F(x))$, and condition \eqref{eq:span} becomes the linear
span condition $x_k\in x_0+\spn\{\nabla F(x_0),\dots,\nabla F(x_{k-1})\}$ of first-order methods. Lower bounds for
systems with any number of equations follow by adding equations that do not interact with the first
one.

Following \citet{nesterov2018lectures} and \citet{carmon2020lower}, we call a differentiable function
$g:\R^{T}\to\R$ a \emph{zero-chain} if
\begin{equation}\label{eq:zero-chain}
 x\in\E_{j}\ \Longrightarrow\ \nabla g(x)\in\E_{j+1}\qquad\text{for all }0\le j<T,
\end{equation}
that is, if the gradient at a point supported on the first $j$ coordinates is supported on the first
$j+1$ coordinates.

\begin{lemma}[One coordinate per call]\label{lem:one-coordinate}
Let $m=1$, $F=g$ be a zero-chain and $x_0=0$. Then for every method of Gauss--Newton type and every
$k\le T$ the set $\mathcal{S}_k$ of \eqref{eq:span} is contained in $\E_k$. In particular, every point at which
the method evaluates the residual before its $T$-th oracle call, and every point it can output after
$T-1$ oracle calls, has a zero last coordinate.
\end{lemma}

A lower bound therefore needs a zero-chain that is smooth, that satisfies the assumptions of the class
\emph{on the whole space} (the method is free to leave the region where we want it to be slow), and
that has a large residual, or a large gradient, on the hyperplane $\{x_T=0\}$.

\subsection{A piecewise quadratic chain and its elbow}

\begin{figure}[ht]
\centering
\includegraphics[width=\textwidth]{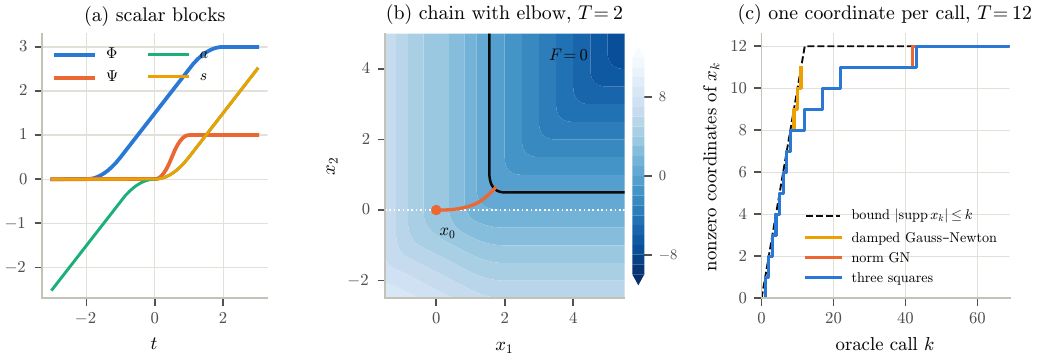}
\caption{The hard instances. (a)~The scalar blocks. (b)~Level sets of the scaled chain with an
elbow for $T=2$; the starting point lies on the hyperplane $\{x_2=0\}$, where the residual is large, and
the set of roots (black) can be approached only after the second coordinate has been discovered; the
curve is the trajectory of Algorithm~\ref{alg:norm}. (c)~Number of nonzero coordinates of the iterates on
the instance with $T=12$: it grows by at most one per oracle call (Lemma~\ref{lem:one-coordinate}).}
\label{fig:chain}
\end{figure}

All functions are built from four scalar functions with Lipschitz derivatives
(Figure~\ref{fig:chain}(a)):
\begin{align*}
 \Phi(t)&=\int_{-2}^{t}\min\{1,\max\{0,2-|\tau|\}\}\,d\tau, &
 \Psi(t)&=\begin{cases}0,&t\le0,\\ 2t^{2},&0\le t\le\frac12,\\ 1-2(1-t)^{2},&\frac12\le t\le1,\\ 1,&t\ge1,\end{cases}\\[2pt]
 s(t)&=\begin{cases}0,&t\le0,\\ \frac12t^{2},&0\le t\le1,\\ t-\frac12,&t\ge1,\end{cases} &
 a(t)&=\begin{cases}\frac12t|t|,&|t|\le1,\\ \operatorname{sign}(t)\bigl(|t|-\frac12\bigr),&|t|\ge1.\end{cases}
\end{align*}
The function $\Phi$ is a ramp that increases from $0$ to $3$ with slope $1$ on $[-1,1]$ and is constant
outside $[-2,2]$; $\Psi$ is a gate that is closed on $(-\infty,0]$ and open on $[1,\infty)$; $s$ is a smoothed
positive part; $a$ is an odd function with $a'(t)=\min\{|t|,1\}$. With the convention $x_0=1$ we define the
\emph{saturating chain}
\begin{equation}\label{eq:chain}
 c_T(x)=-\sum_{i=1}^{T}\Bigl[\Psi(x_{i-1})\Phi(x_i)-\Psi(-x_{i-1})\Phi(-x_i)\Bigr],\qquad x\in\R^{T},
\end{equation}
and, for $T\ge2$, the \emph{chain with an elbow}
\begin{equation}\label{eq:elbow}
 e_T(x)=c_{T-1}(x_1,\dots,x_{T-1})+\lambda(x_{T-1},x_T),\qquad
 \lambda(u,v)=-2\Bigl[(v+1)-s\bigl(v+1-a(u)\bigr)\Bigr].
\end{equation}
The chain \eqref{eq:chain} follows the construction of \citet{carmon2020lower} with explicit piecewise quadratic
blocks in place of infinitely smooth ones. Its mechanism is the following. The $i$-th term can decrease
only after the gate $\Psi(\pm x_{i-1})$ has opened, which requires $|x_{i-1}|>0$; hence at a point of $\E_j$ only
the first $j+1$ terms have nonzero derivatives. As long as some coordinate is in $[-1,1]$, the first such
coordinate sees an open gate and a ramp of slope one, so the gradient has norm at least one. The
function attains its minimum at $(2,\dots,2)$ and thus has a stationary point. Stationary points occur
only when all $T$ coordinates have left $[-1,1]$.

Boundedness is the obstacle for the nondegenerate class: a function with $\norm{\nabla F}\ge\sqrt\mu$ everywhere
is unbounded below along its gradient flow, and a chain made of saturating ramps cannot have this
property. The term $\lambda$ in \eqref{eq:elbow} resolves this. Since $b-s(b-a)$ is a smooth version of
$\min\{a+\frac12,b\}$, the elbow $\lambda(u,v)$ behaves like $-2\min\{a(u)+\frac12,\ v+1\}$: it is a smooth minimum
of two unbounded functions, one of the last coordinate and one of the coordinate before it. At a point
with $x_{T-1}=x_T=0$ the minimum is attained by the first function, whose derivative $a'(0)$ vanishes, so
the last coordinate remains hidden; once $x_{T-1}$ has moved, the elbow provides descent along $x_T$, and
if both arguments are large one of its two partial derivatives is of order one. Figure~\ref{fig:chain}(b)
shows the level sets of $e_2$.

\begin{lemma}[Properties of the chains]\label{lem:chain}
For every $T\ge1$ (and $T\ge2$ for $e_T$):
\begin{enumerate}[label=(\alph*),leftmargin=2em]
\item $c_T$ and $e_T$ are continuously differentiable zero-chains, and their gradients are Lipschitz with constant $17$;
\item $-3T\le c_T(x)\le3T$ for all $x$, $c_T(0)=-\frac32$, and $\min_x c_T(x)=c_T(2,\dots,2)=-3T$;
\item if $|x_i|\le1$ for some $i\le T$, then $\norm{\nabla c_T(x)}\ge1$; in particular $\norm{\nabla c_T(x)}\ge1$ on $\E_{T-1}$;
\item $\norm{\nabla e_T(x)}\ge1$ for all $x\in\R^{T}$;
\item $e_T(0)=-\frac52$ and $e_T(x)\ge-3T+1$ for all $x\in\E_{T-1}$.
\end{enumerate}
\end{lemma}

The properties were also checked numerically on random points and segments (script
\texttt{verify/check\_chain.py} of the supplementary code).

\subsection{Stationarity}

\begin{theorem}[Lower bound for stationarity]\label{thm:stat-lower}
Let $L>0$, $\eps>0$, $\Delta\ge\frac{408\,\eps^{2}}{L}$ and $\fstar\ge0$ be given, and let
\[
 T=\Bigl\lfloor\frac{L\Delta}{816\,\eps^{2}}+\frac12\Bigr\rfloor .
\]
For all $n\ge T$ and $m\ge1$ there is a map $F:\R^{n}\to\R^{m}$ that satisfies Assumption~\ref{ass:L}, with
$\inf f=\fstar$ and $f(0)-\fstar\le\Delta$, such that for every method of Gauss--Newton type started at $x_0=0$
and every point $x\in\mathcal{S}_{T-1}$
\[
 \hG_{L}(x)\ge\frac43\eps,\qquad \cG_{L}(x)\ge2\eps,\qquad \norm{\nabla f(x)}\ge4\eps .
\]
Consequently the method needs at least $T$ oracle calls to produce a point at which any of the three
stationarity measures is at most $\eps$.
\end{theorem}

The instance is $F(x)=\frac{272\eps^{2}}{L}\bigl(c_T\bigl(\frac{Lx}{68\eps}\bigr)+3T\bigr)+\fstar$. Compared with
Theorem~\ref{thm:stat-upper}, the leading constants in the upper and lower estimates for $L\Delta/\eps^2$ differ by a factor of $1632$;
the corresponding integer bounds include the displayed rounding terms. The statement for $\norm{\nabla f}$ with $\fstar>0$ is the classical bound for smooth
nonconvex minimization \citep{carmon2020lower} in the present notation; the statements for the step
lengths $\hG_L$ and $\cG_L$, which are the quantities that Algorithms~\ref{alg:ts} and \ref{alg:norm}
control, use in addition that a nonnegative function with $L$-Lipschitz gradient satisfies
$F\ge\frac{1}{2L}\norm{\nabla F}^{2}$, so that the damping never shortens the step by more than a constant factor.

\subsection{Nondegenerate systems}

\begin{theorem}[Lower bound under uniform nondegeneracy]\label{thm:nd-lower}
Let $L>0$, $\mu>0$ and $f_0\ge\frac{60\mu}{L}$ be given, and let
\[
 T=\Bigl\lfloor\frac{Lf_0}{51\,\mu}+\frac56\Bigr\rfloor\ \ge\ 2 .
\]
For all $m\ge1$ and $n\ge T+m-1$ there is a map $F:\R^{n}\to\R^{m}$ such that
\begin{enumerate}[label=(\roman*),leftmargin=2em]
\item the Jacobian of $F$ is $L$-Lipschitz and $F'(x)F'(x)^{\T}\succeq\mu I_m$ \emph{for all} $x\in\R^{n}$, so that
Assumptions~\ref{ass:L}, \ref{ass:PL} and \ref{ass:ND} hold and the system $F(x)=0$ is solvable;
\item $f(0)=f_0$;
\item for every method of Gauss--Newton type started at $x_0=0$, every point $x\in\mathcal{S}_{T-1}$ satisfies
$f(x)\ge\frac{17\mu}{L}$.
\end{enumerate}
Consequently, for every $\eps<\frac{17\mu}{L}$, the method needs at least
$T\ge\bigl\lfloor\frac{Lf_0}{51\mu}\bigr\rfloor$ oracle calls to produce a point with $f(x)\le\eps$.
\end{theorem}

For $m=1$ the instance is
\begin{equation}\label{eq:nd-instance}
 F(x)=\frac{17\mu}{L}\Bigl(e_T\Bigl(\frac{Lx}{17\sqrt\mu}\Bigr)+3T\Bigr)+\Bigl(f_0-\frac{17\mu}{L}\Bigl(3T-\frac52\Bigr)\Bigr),
\end{equation}
where the last bracket is a nonnegative constant. Its gradient has norm at least $\sqrt\mu$ everywhere by
Lemma~\ref{lem:chain}(d), its value on the hyperplane $\{x_T=0\}$ is at least $\frac{17\mu}{L}$ by
Lemma~\ref{lem:chain}(e), and the method stays on this hyperplane during its first $T-1$ oracle calls by
Lemma~\ref{lem:one-coordinate}.

\paragraph{Discussion.} Together with Corollary~\ref{cor:pl-complexity}, Theorem~\ref{thm:nd-lower} shows that
the number of linearizations needed to reach the region of superlinear convergence, $f\le\frac{\mu}{L}$,
is $\Theta\bigl(\frac{Lf(x_0)}{\mu}\bigr)$ in the class of uniformly nondegenerate systems, and also in the larger class
of solvable systems with the Polyak--\L{}ojasiewicz inequality, since the instance belongs to both. The
norm-model method of \citet{nesterov2007modified} and the method of three squares of
\citet{nesterov2020flexible} therefore attain the optimal global order. Under uniform nondegeneracy their leading constants are within factors $102$ and $204$ of the lower bound, respectively. Under the solvable PL assumption the corresponding factors are $204$ and $408$.
On the instances in Figure~\ref{fig:hard}, both Armijo methods reach the level in $T$ linearizations. The Levenberg--Marquardt implementation records $T+1$, including the Jacobian prepared for the next step. At $T=256$ the two methods with fixed parameter $L$ take about $4.7T$ linearizations.

For a scalar equation with $|F'|\ge\sqrt\mu$, \citet[Lemma~2]{shi2026lower} prove a local
lower bound of order $\log\log(\mu/(L\eps))$ in their oracle model. Definition~\ref{def:gn} counts
linearizations and permits additional residual evaluations throughout the current span. After the
first linearization on this scalar instance, $\mathcal S_1=\R$. A search through the rationals then
finds a point with $|F(x)|<\eps$ using residual evaluations alone, since $F$ is continuous and has
a root. The cited local bound therefore does not establish a local lower bound for the number of
linearizations in Definition~\ref{def:gn}. The same
authors prove a bound of the form $\Omega\bigl(\frac{L\Delta}{\sigma^{2}}\bigr)$ under a regularity condition imposed only at the
points queried by the method; the purpose of the elbow is to obtain an instance that is nondegenerate
on the whole space.

\subsection{Positive residual floor}

\begin{proposition}[Lower bounds with a positive floor]\label{prop:floor-lower}
Let $L,\mu>0$ and $\fstar>0$.
\begin{enumerate}[label=(\alph*),leftmargin=2em]
\item Let $f_0>\fstar$ with $\sqrt{f_0^{2}-\fstar^{2}}\ge\frac{60\mu}{L}$ and
$T=\bigl\lfloor\frac{L\sqrt{f_0^{2}-\fstar^{2}}}{51\mu}+\frac56\bigr\rfloor$. There is a system with $m=2$ and $n=T$ that satisfies
Assumptions~\ref{ass:L} and \ref{ass:PL} on the whole space, with $\inf f=\fstar$ and $f(0)=f_0$, such that for
every method of Gauss--Newton type started at $x_0=0$ every point $x\in\mathcal{S}_{T-1}$ satisfies
$f(x)-\fstar\ge\sqrt{\fstar^{2}+\bigl(\frac{17\mu}{L}\bigr)^{2}}-\fstar$.
\item Let $g:\R^{n}\to\R$ be a function with $L$-Lipschitz gradient and minimal value zero that satisfies
$\norm{\nabla g(x)}^{2}\ge2\mu_g\,g(x)$ for all $x$. Then the system with the single equation $F(x)=g(x)+\fstar$
satisfies Assumption~\ref{ass:L} and Assumption~\ref{ass:PL} with $\mu=\mu_g\fstar$ and $\inf f=\fstar$, its
linearization oracle is the first-order oracle of $g$, and $f-\fstar=g$. Consequently, any lower bound
$N(L,\mu_g,\eps)$ on the number of gradient evaluations needed by first-order span methods, with the same access to uncounted function
values on the current span, to guarantee
$g(x)\le\eps$ on the class of such functions is a lower bound for methods of Gauss--Newton type on the class
of systems with parameters $L$, $\mu=\mu_g\fstar$ and floor $\fstar$.
In particular, for $L\ge816\mu_g$, $\Delta>0$, $0<\eps<\Delta/8$ and each integer
$1\le k\le\frac{L}{816\mu_g}\ln\frac{\Delta}{8\eps}$, there is a scalar residual on $\R^{2k}$ with
$f(0)-\fstar=\Delta$ such that $f(x)-\fstar>\eps$ throughout $\mathcal S_k$.
\end{enumerate}
\end{proposition}

The zero-chain of \citet{yue2023lower} bounds the objective on the entire accessible coordinate
subspace, so additional function values within that subspace preserve their lower bound. Their
Lemma~3 and Theorem~4 give a bound of order $\frac{L}{\mu_g}\log(\Delta/\eps)$ for
$L/\mu_g$ above a universal constant and $0<\eps<0.01\Delta$, where $\Delta=g(x_0)>0$.
Part~(b) thus yields $\Omega(\frac{L\fstar}{\mu}\log(\Delta/\eps))$ linearizations on the corresponding
system class. Part~(a) supplies a separate lower bound when
$\eps<\sqrt{\fstar^2+(17\mu/L)^2}-\fstar$. Hence the linear rate of
Gauss--Newton methods on problems with a nonzero residual is a property of the problem class and not
of the methods: for one equation, the Gauss--Newton model is the linear model of $g$, and the method is a
gradient method for a function that satisfies only a Polyak--\L{}ojasiewicz inequality.

\subsection{Remarks}

\begin{remark}[Deterministic methods]\label{rem:deterministic}\normalfont{}
The theorems of this section are stated for the methods of Definition~\ref{def:gn}, and their proofs use
only that the support of the iterates grows by at most one coordinate per oracle call. The classes of
Section~\ref{sec:setup} are invariant under orthogonal changes of variables, $F\mapsto F(U^{\T}\,\cdot)$ with
$U^{\T}U=I$. For such classes the adversarial rotation argument of \citet{nemirovski1983problem}, in the form
given by \citet[Proposition~1]{carmon2020lower}, transfers lower bounds from zero-respecting methods to all
deterministic methods at the price of a larger dimension, and \citet[Proposition~2]{shi2026lower} carry out
such a reduction for the feasibility problem. Those reductions use their respective oracle models.
An extension to deterministic methods with unrestricted, uncounted residual queries would require
a separate argument.
\end{remark}

\begin{remark}[Dimension]\label{rem:dimension}\normalfont{}
The lower bounds need $n\ge T$, that is, a number of unknowns of the order of the number of
linearizations. Some dependence on the dimension is unavoidable. For $n=1$ the span condition is void as
soon as $F'(x_0)\ne0$. If a root exists, continuity guarantees that an enumeration of the rationals
will find $|F(x)|<\eps$ after finitely many uncounted residual evaluations. Thus a single
linearization suffices in this scalar case for every $\eps>0$.
\end{remark}

\section{Convex Composite Structure: Acceleration, Models and Levels}
\label{sec:convex}

The lower bound $\Omega\bigl(\frac{Lf(x_0)}{\mu}\bigr)$ of Section~\ref{sec:lower} cannot be improved for general
nondegenerate systems. In this section we show that it can be improved to its square root when the
linearized model is a global minorant of the merit function. Proofs are in Appendix~\ref{app:convex}.

\subsection{Problems with a minorizing model}

Let $h:\R^{m}\to\R$ be a convex function that is $1$-Lipschitz in the Euclidean norm, and consider
\begin{equation}\label{eq:composite}
 \min_{x\in\R^{n}} f(x),\qquad f(x)=h(F(x)),
\end{equation}
with the optimal value $\fstar$ and the set of minimizers $\Xstar\ne\emptyset$. The case $h=\norm{\cdot}$ is the merit function
\eqref{eq:merit}. The Gauss--Newton model of $f$ at a point $x$ is the convex function
\[
 m_x(y)=h\bigl(F(x)+F'(x)(y-x)\bigr),
\]
and the step of all methods below is the \emph{prox-linear step} from a prox-center $v$ with the model built at $x$,
\begin{equation}\label{eq:prox-linear}
 P_{\beta}(x,v)=\argmin_{u}\Bigl\{m_x(u)+\frac{\beta}{2}\norm{u-v}^{2}\Bigr\},
\end{equation}
so that $\Tn_{\beta}(x)=P_{\beta}(x,x)$ for $h=\norm{\cdot}$. Since $h$ is $1$-Lipschitz, Assumption~\ref{ass:L} gives
the two-sided estimate
\begin{equation}\label{eq:two-sided}
 \bigl|f(y)-m_x(y)\bigr|\le\frac{L}{2}\norm{y-x}^{2}\qquad\text{for all }x,y .
\end{equation}

\begin{assumption}[Minorizing model]\label{ass:C}
For all $x,y\in\R^{n}$, \ $m_x(y)\le f(y)$.
\end{assumption}

Under Assumptions~\ref{ass:L} and \ref{ass:C},
\begin{equation}\label{eq:model}
 m_x(y)\ \le\ f(y)\ \le\ m_x(y)+\frac{L}{2}\norm{y-x}^{2},\qquad m_x(x)=f(x),
\end{equation}
and $f=\sup_xm_x$ is convex. Relation \eqref{eq:model} says that $m_x(y)-f(x)$ is an $(0,L)$-model of $f$ in the
sense of \citet{gasnikov2019fast} and \citet{stonyakin2021inexact}: a convex function of $y$ that bounds $f$ from
below and, after adding a quadratic term, from above. The linear model of a smooth convex function,
the composite model of \citet{nesterov2013gradient} and the max-type model of minimax problems
\citep[Section~2.3]{nesterov2018lectures} are of this form, and so is the Gauss--Newton model in the following
cases.

\begin{example}[Problems that satisfy Assumption~\ref{ass:C}]\label{ex:convex}\normalfont{}
(a)~\emph{Systems of convex inequalities} $F_i(x)\le0$, $i=1,\dots,m$, with convex components $F_i$ and
$h(u)=\norm{u_{+}}$, the distance from $u$ to the nonpositive orthant, or $h(u)=\max_i(u_i)_{+}$. Each component
satisfies $F_i(y)\ge F_i(x)+\ip{\nabla F_i(x)}{y-x}$ and $h$ is nondecreasing in each argument, which gives
Assumption~\ref{ass:C}; the system is solvable if and only if $\fstar=0$.
(b)~\emph{Minimax problems} $f(x)=\max_iF_i(x)$ with convex $F_i$ and $h(u)=\max_iu_i$.
(c)~\emph{Smooth convex minimization}: $m=1$, $h(u)=u$, $F$ convex with $L$-Lipschitz gradient.
(d)~\emph{Affine maps} $F(x)=Ax-b$ with any $h$: here $L=0$ and the model is exact.
For a system of nonlinear \emph{equations} with $h=\norm{\cdot}$ the assumption holds only in special cases,
because it requires the linearization at every point to vanish at every root; equations are covered by
the theory of Sections~\ref{sec:nonconvex} and \ref{sec:lower}.
\end{example}

\subsection{Accelerated Gauss--Newton method}

With a minorizing model, the scheme of accelerated methods with models applies. We use the method of
similar triangles \citep{gasnikov2018universal} with the Gauss--Newton model. In the algorithms and
bounds involving $1/L$ we use a positive upper bound $L$ on the Jacobian Lipschitz constant. This
also allows affine residual maps.

\begin{algorithm}[H]
\caption{Accelerated Gauss--Newton method}
\label{alg:agn}
\begin{algorithmic}[1]
\Require starting point $x_0$, constant $L$, number of iterations $N$
\State $u_0\gets x_0$, $A_0\gets0$
\For{$k=0,1,\dots,N-1$}
  \State $\alpha_{k+1}\gets\frac{1+\sqrt{1+4LA_k}}{2L}$,\quad $A_{k+1}\gets A_k+\alpha_{k+1}$ \Comment{so that $L\alpha_{k+1}^{2}=A_{k+1}$}
  \State $y_{k+1}\gets\frac{A_k}{A_{k+1}}x_k+\frac{\alpha_{k+1}}{A_{k+1}}u_k$
  \State call the oracle at $y_{k+1}$
  \State $u_{k+1}\gets P_{1/\alpha_{k+1}}(y_{k+1},u_k)=\argmin_{u}\bigl\{\alpha_{k+1}m_{y_{k+1}}(u)+\frac12\norm{u-u_k}^{2}\bigr\}$
  \State $x_{k+1}\gets\frac{A_k}{A_{k+1}}x_k+\frac{\alpha_{k+1}}{A_{k+1}}u_{k+1}$
\EndFor
\Ensure $x_N$
\end{algorithmic}
\end{algorithm}

The method keeps three sequences. The points $u_k$ make long prox-linear steps, with the step parameter
$\alpha_k$ growing linearly in $k$; the points $x_k$ are the averages of the $u_i$ with the weights
$\alpha_i$; the linearization is taken at the intermediate point $y_{k+1}$, which lies on the segment between
$x_k$ and $u_k$. The triangles $(x_k,u_k,u_{k+1})$ and $(x_k,y_{k+1},x_{k+1})$ are similar, which gives the name of the
scheme. Each iteration calls the oracle once and solves one subproblem \eqref{eq:prox-linear}; for $h=\norm{\cdot}$
this is the subproblem of Algorithm~\ref{alg:norm} with a shifted center and is solved by the same
secular equation (Section~\ref{sec:implementation}). The step $u_{k+1}-u_k$ belongs to the range of
$F'(y_{k+1})^{\T}$, so the method is of Gauss--Newton type with the oracle points $y_1=x_0,y_2,y_3,\dots$

\begin{theorem}[Accelerated Gauss--Newton method]\label{thm:agn}
Let Assumptions~\ref{ass:L} and \ref{ass:C} hold and let $R=\dist(x_0,\Xstar)$. The points generated by
Algorithm~\ref{alg:agn} satisfy, for every $N\ge1$,
\begin{equation}\label{eq:agn-rate}
 f(x_N)-\fstar\ \le\ \frac{R^{2}}{2A_N}\ \le\ \frac{2LR^{2}}{(N+1)^{2}} .
\end{equation}
The method with $u_{k+1}=x_{k+1}=P_{L}(x_k,x_k)$, which for $h=\norm{\cdot}$ is Algorithm~\ref{alg:norm} with $M\equiv L$,
satisfies $f(x_N)-\fstar\le\frac{LR^{2}}{2N}$.
\end{theorem}

Thus $\lceil\sqrt{2LR^{2}/\eps}\rceil$ linearizations suffice for accuracy $\eps$, against
$\lceil LR^{2}/(2\eps)\rceil$ without acceleration. For $m=1$ and $h(u)=u$ the class of this section contains all convex functions with
$L$-Lipschitz gradient, and the methods of Gauss--Newton type are the first-order methods with the
linear span property. By Theorem~2.1.7 of \citet{nesterov2018lectures}, for every $N\le\frac{n-1}{2}$ there is a
problem of the class on which every such method has $f(x_N)-\fstar\ge\frac{3LR^{2}}{32(N+1)^{2}}$. The rate
\eqref{eq:agn-rate} is therefore optimal up to the factor $\frac{64}{3}$.

\begin{remark}[Unknown $L$]\label{rem:agn-adaptive}\normalfont{}
The proof uses $L$ only through the inequality
\[
 f(x_{k+1})\le m_{y_{k+1}}(x_{k+1})+\frac{L}{2}\norm{x_{k+1}-y_{k+1}}^{2}.
\]
If iteration $k$ is repeated with a trial constant
$L_{k+1}$ in place of $L$, doubled until this inequality holds and halved after the iteration, the accepted
constants satisfy $L_{k+1}\le\max\{L_0,2L\}$, the first inequality in \eqref{eq:agn-rate} remains true, and
$A_N\ge\frac{(N+1)^{2}}{4\max\{L_0,2L\}}$. Each trial uses one linearization at $y_{k+1}$ and a residual evaluation at $x_{k+1}$ for the test.
The number of trials in $N$ iterations is at most
$2N+\log_{2}\frac{\max\{L_0,2L\}}{L_0}$.
\end{remark}

\begin{proposition}[Inexact model]\label{prop:inexact-model}
Suppose that instead of \eqref{eq:model} the model satisfies, for some $\delta\ge0$ and all $x,y$,
\[
 m_x(y)-\delta\ \le\ f(y)\ \le\ m_x(y)+\frac{L}{2}\norm{y-x}^{2}+\delta .
\]
Then the points of Algorithm~\ref{alg:agn} satisfy $f(x_N)-\fstar\le\frac{2LR^{2}}{(N+1)^{2}}+2N\delta$.
\end{proposition}

The proposition is the Gauss--Newton instance of the theory of inexact models
\citep{devolder2014first,stonyakin2021inexact}. It covers Jacobians and residuals computed with errors and maps
whose components are convex up to a small defect, and it shows the usual price of acceleration: the
error of the model is accumulated linearly in the number of iterations.

\subsection{Sharpness and restarts driven by the level}

\begin{assumption}[Sharpness]\label{ass:sharp}
There is $\gamma>0$ such that $f(x)-\fstar\ge\gamma\,\dist(x,\Xstar)$ for all $x\in\cL_0$.
\end{assumption}

For a system of convex inequalities with a Slater point $\bar x$, $F_i(\bar x)\le-\eta<0$ for all $i$, and a
bounded level set $\cL_0$, the merit functions of Example~\ref{ex:convex}(a) satisfy Assumption~\ref{ass:sharp}
with $\gamma=\eta/R_S$ for any positive $R_S\ge\max_{x\in\cL_0}\norm{x-\bar x}$ (Lemma~\ref{lem:slater}). Sharpness is the convex counterpart
of Assumption~\ref{ass:PL}: by Lemma~\ref{lem:curve}, a solvable system with the Polyak--\L{}ojasiewicz inequality
satisfies $f(x)\ge\sqrt\mu\,\dist(x,\Xstar)$ on $\cL_0$, so that $\gamma^{2}$ plays the role of $\mu$.

When the optimal value $\fstar$ is known, as it is for a solvable system ($\fstar=0$), the accelerated
method can be restarted each time the gap $f-\fstar$ has been halved.

\begin{algorithm}[H]
\caption{Accelerated Gauss--Newton method with restarts driven by the level}
\label{alg:restart}
\begin{algorithmic}[1]
\Require starting point $x_0$, constant $L$, optimal value $\fstar$, tolerance $\eps>0$
\State $z_0\gets x_0$
\For{$s=0,1,2,\dots$}
  \State \textbf{if} $f(z_s)-\fstar\le\eps$ \textbf{then stop}
  \State set the level $\ell_s\gets\fstar+\frac12\bigl(f(z_s)-\fstar\bigr)$
  \State run Algorithm~\ref{alg:agn} from $z_s$, evaluating $f(x_k)$ after each iteration, until $f(x_k)\le\ell_s$
  \State $z_{s+1}\gets x_k$
\EndFor
\end{algorithmic}
\end{algorithm}

The rule needs neither $\gamma$ nor a schedule of restarts. The test in line~5 costs one evaluation of the
residual per iteration, at a point of the current span, and no linearization; the first linearization of a
new stage is taken at $z_{s+1}$ itself.

\begin{theorem}[Sharp problems]\label{thm:restart}
Let Assumptions~\ref{ass:L}, \ref{ass:C} and \ref{ass:sharp} hold, let $\delta_0=f(x_0)-\fstar$ and
$0<\eps\le\frac{\gamma^{2}}{2L}$.
\begin{enumerate}[label=(\roman*),leftmargin=2em]
\item The method $x_{k+1}=P_{L}(x_k,x_k)$ satisfies, with $\delta_k=f(x_k)-\fstar$,
\[
 \delta_{k+1}\le\delta_k-\frac{\gamma^{2}}{2L}\ \ \text{if }\delta_k\ge\frac{\gamma^{2}}{L},\qquad
 \delta_{k+1}\le\frac{L}{2\gamma^{2}}\delta_k^{2}\ \ \text{if }\delta_k\le\frac{\gamma^{2}}{L},
\]
and reaches $\delta_N\le\eps$ for $N\ge\frac{2L\delta_0}{\gamma^{2}}+\log_{2}\log_{2}\frac{\gamma^{2}}{L\eps}+2$.
\item Algorithm~\ref{alg:restart} stops after at most
\[
 \bigl(4+2\sqrt2\bigr)\sqrt{\frac{L\delta_0}{\gamma^{2}}}+\log_{2}\log_{2}\frac{\gamma^{2}}{L\eps}+1
\]
oracle calls. Stage $s$ takes at most $\max\bigl\{1,\,2\sqrt{L\delta_s/\gamma^{2}}\bigr\}$ iterations, where
$\delta_s=f(z_s)-\fstar\le2^{-s}\delta_0$, and once $L\delta_s\le\frac{\gamma^{2}}{4}$ every stage is a single step with
$\delta_{s+1}\le\frac{L}{2\gamma^{2}}\delta_s^{2}$.
\end{enumerate}
\end{theorem}

Part~(i) has the same form as estimate \eqref{eq:nd-norm} for nondegenerate systems with $\gamma^{2}$ in place of
$\mu$. Part~(ii) replaces the ratio $\frac{L\delta_0}{\gamma^{2}}$ by its square root, since $4+2\sqrt2<7$. This is the
best possible dependence:

\begin{theorem}[Lower bound for sharp problems]\label{thm:convex-lower}
Let $L,\gamma,\delta_0>0$ with $L\delta_0\ge6\gamma^{2}$, and let $k=\Bigl\lfloor\sqrt{\frac{L\delta_0}{6\gamma^{2}}}\Bigr\rfloor\ge1$.
For every $n\ge k+1$ there is a convex quadratic function $q:\R^{n}\to\R$ such that the problem
\eqref{eq:composite} with $m=1$, $F=q$ and $h(u)=u_{+}$ satisfies Assumptions~\ref{ass:L} and \ref{ass:C}, satisfies
Assumption~\ref{ass:sharp} on the whole space, has $\fstar=0$ and $f(0)-\fstar=\delta_0$, and for every method of
Gauss--Newton type started at $x_0=0$ every point $x\in\mathcal{S}_k$ satisfies
\[
 f(x)-\fstar\ \ge\ \frac{11}{75}\,\delta_0 .
\]
Consequently more than $\sqrt{\frac{L\delta_0}{6\gamma^{2}}}$ oracle calls are needed to reach $f(x)-\fstar\le\frac17\delta_0$.
\end{theorem}

The instance is $f(x)=\bigl(\frac12\ip{D(x-x_{*})}{x-x_{*}}-\frac{\delta_0}{3}\bigr)_{+}$, the distance-like merit of a single
convex quadratic inequality whose solution set is an ellipsoid. The spectrum of $D$ consists of the $k+1$
extremal points of the Chebyshev polynomial of degree $k$ on $\bigl[\frac{L}{\kappa},L\bigr]$, $\kappa=\frac{2L\delta_0}{3\gamma^{2}}$, and
the coordinates of $x_{*}$ are chosen so that, in each Krylov subspace of dimension $j\le k$,
the scaled Chebyshev polynomial of degree $j$ minimizes the residual energy (Lemma~\ref{lem:chebyshev}). This
gives a lower bound that holds for every $n\ge k+1$ with an explicit constant, and the same lemma gives
the lower bound for the linear algebra subproblem in Section~\ref{sec:implementation}.

\subsection{Gauss--Newton steps as level steps}
\label{sec:levels}

The regularization parameter of a Gauss--Newton step can be traded for a level of the model, which
connects the methods of this paper with level methods \citep{lemarechal1995new,lan2015bundle}.

\begin{proposition}[Level form of the step]\label{prop:level}
Let $\beta>0$, let $y_{+}=P_{\beta}(x,x)$ be the prox-linear step and $t=m_x(y_{+})$ the value of the model at the
new point. Then $y_{+}$ is the Euclidean projection of $x$ onto the level set $\{y:\ m_x(y)\le t\}$ of the model.
Let now Assumptions~\ref{ass:L} and \ref{ass:C} hold, and let $x_{+}$ be the projection of $x$ onto the level set
$\{y:\ m_x(y)\le\fstar\}$ of the optimal level. Then, with $d=\dist(x,\Xstar)$:
\begin{enumerate}[label=(\alph*),leftmargin=2em]
\item the level set contains $\Xstar$, and $\norm{x_{+}-x_{*}}^{2}\le\norm{x-x_{*}}^{2}-\norm{x_{+}-x}^{2}$ for every $x_{*}\in\Xstar$;
\item $f(x_{+})-\fstar\le\frac{L}{2}\norm{x_{+}-x}^{2}\le\frac{L}{2}d^{2}$;
\item if the sharpness inequality $f(y)-\fstar\ge\gamma\,\dist(y,\Xstar)$ holds at the point $y=x_{+}$, then we have
$\dist(x_{+},\Xstar)\le\frac{L}{2\gamma}d^{2}$; if it holds at $y=x$ and $\norm{F'(x)}\le M_J$ for some $M_J>0$, then
$\dist(x_{+},\Xstar)^{2}\le\bigl(1-\frac{\gamma^{2}}{M_J^{2}}\bigr)d^{2}$.
\end{enumerate}
\end{proposition}

For $h=\norm{\cdot}$ and $\fstar=0$ the level step $x_{+}$ is the undamped minimum-norm Gauss--Newton step
$x-F'(x)^{+}F(x)$; for one equation with $\nabla F(x)\ne0$ it is the step $x-\frac{F(x)}{\norm{\nabla F(x)}^{2}}\nabla F(x)$ of
\citet{polyak1969minimization} with the known optimal value, one of the gradient methods for equations and
inequalities of \citet{polyak1964gradient}; for systems of convex inequalities it is the projection onto the
linearized feasible set $\{y:F(x)+F'(x)(y-x)\le0\}$. The proposition explains the role of convexity. With a minorizing model the solution set lies inside every
level set of the model at the optimal level. The distance to each solution is nonincreasing.
If sharpness holds at every iterate and $M_J$ bounds the Jacobian norms along the sequence,
part~(c) gives linear convergence of the distances to $\Xstar$ and a quadratic estimate near
$\Xstar$. The step uses no estimate of $L$. Without Assumption~\ref{ass:C} the
level set of the model need not contain a solution, the undamped method can cycle
(Example~\ref{ex:scalar}), and the level must be raised: this is what the regularization does. By the first
part of the proposition, Algorithm~\ref{alg:norm} is a level method in which the level
$t_k=\norm{F(x_k)+F'(x_k)(x_{k+1}-x_k)}$ is chosen implicitly by the parameter $M_k$, and the method of three
squares replaces the unknown level by the current value $f(x_k)$ (Remark~\ref{rem:level-ts}).

The restart rule of Algorithm~\ref{alg:restart} is a level rule of the same kind: the target
$\ell_s=\fstar+\frac12(f(z_s)-\fstar)$ is the midpoint between the known lower bound $\fstar$ and the best value found
so far, which is the choice of the level in the method of \citet{lemarechal1995new} with the parameter
$\frac12$, and each stage is a gap reduction phase in the terminology of the accelerated bundle-level
methods of \citet{lan2015bundle}. Those methods keep a bundle of linearizations and a lower bound computed
from it, are uniformly optimal for smooth and nonsmooth problems and do not need $\fstar$. Under
Assumption~\ref{ass:C} every past Gauss--Newton model is a minorant of $f$, so a bundle
$\max_{i\in I}m_{y_i}(\cdot)$ of such models is again a minorizing model that is at least as tight; we leave the
analysis of the bundle version to future work (Section~\ref{sec:discussion}).

\section{Implementation and Numerical Linear Algebra}
\label{sec:implementation}

The complexity bounds of the previous sections count linearizations. This section shows that the work
per linearization depends on the choice of factorization or iterative solver. We also give sufficient accuracy criteria for approximate solves.
Throughout, $J\in\R^{m\times n}$ is the Jacobian at the current point, $r\ne0$ the residual, $f=\norm{r}$, and
\[
 h(\lambda)=-\bigl(J^{\T}J+\lambda I\bigr)^{-1}J^{\T}r,\quad\lambda>0,\qquad h(0)=-J^{+}r .
\]
Proofs are in Appendix~\ref{app:linalg}.

\subsection{The two steps as shifted least-squares solves}

The step of the method of three squares with a trial parameter $M$ is $h(Mf)$. The step of the
norm-model method is also of the form $h(\lambda)$; only the shift has to be found.

\begin{proposition}[Secular equation of the norm model]\label{prop:secular}
Let $\beta>0$, let $J=U\Sigma V^{\T}$ be a thin singular value decomposition with singular values $s_1\ge\dots\ge s_p>0$, let
$c=U^{\T}r$ and $c_{\perp}=\norm{r-Uc}$, and for $\lambda>0$ let
\[
 \rho(\lambda)=\norm{r+Jh(\lambda)}=\Bigl(c_{\perp}^{2}+\sum_{i=1}^{p}\frac{\lambda^{2}c_i^{2}}{(s_i^{2}+\lambda)^{2}}\Bigr)^{\frac12},\qquad
 \omega(\lambda)=\frac{c_{\perp}^{2}}{\lambda^{2}}+\sum_{i=1}^{p}\frac{c_i^{2}}{(s_i^{2}+\lambda)^{2}} .
\]
The minimizer of $\norm{r+Jh}+\frac{\beta}{2}\norm{h}^{2}$ over $h\in\R^{n}$ is $h(\lambda_{*})$, where:
\begin{enumerate}[label=(\roman*),leftmargin=2em]
\item $\lambda_{*}=0$ if $c_{\perp}=0$ and $\beta\norm{(JJ^{\T})^{+}r}\le1$; in this case the step is the undamped minimum-norm
Gauss--Newton step and the linearized residual vanishes;
\item otherwise $\lambda_{*}$ is the unique positive solution of $\lambda=\beta\rho(\lambda)$, equivalently of
$\theta(\lambda):=\omega(\lambda)^{-\frac12}=\beta$, and $\beta c_{\perp}\le\lambda_{*}\le\beta f$.
\end{enumerate}
The function $\theta$ is increasing and concave on $(0,\infty)$. Consequently Newton's method for the equation
$\theta(\lambda)=\beta$ started at $\lambda_0=\beta c_{\perp}$ (or any $\lambda_0\in[0,\lambda_*]$ if $c_{\perp}=0$, using the continuous extension at zero) increases monotonically to
$\lambda_{*}$ and converges quadratically.
\end{proposition}

\begin{algorithm}[H]
\caption{Norm-model step from a factorization of $J$}
\label{alg:secular}
\begin{algorithmic}[1]
\Require singular values $s_i$ and coefficients $c_i$, $c_\perp$ (of $J$, or of the projected matrix of Section~\ref{sec:krylov}); $\beta>0$
\If{$c_\perp=0$ and $\beta\bigl(\sum_ic_i^{2}s_i^{-4}\bigr)^{1/2}\le1$} \Return $\lambda_*=0$ \EndIf
\State $\lambda\gets\beta c_\perp$. Omit the $c_\perp$ terms below whenever $c_\perp=0$.
\Repeat
  \State $\omega\gets\frac{c_\perp^{2}}{\lambda^{2}}+\sum_i\frac{c_i^{2}}{(s_i^{2}+\lambda)^{2}}$,\quad
         $\omega'\gets-\frac{2c_\perp^{2}}{\lambda^{3}}-\sum_i\frac{2c_i^{2}}{(s_i^{2}+\lambda)^{3}}$
  \State $\lambda\gets\lambda+\dfrac{2\,\omega\,\bigl(\beta\sqrt{\omega}-1\bigr)}{-\omega'}$ \Comment{Newton step for $\omega^{-1/2}=\beta$}
\Until{the relative change of $\lambda$ is below the tolerance}
\State \Return $\lambda_*=\lambda$ and the step $h(\lambda_*)=-V\,\mathrm{diag}\bigl(\frac{s_i}{s_i^{2}+\lambda_*}\bigr)c$
\end{algorithmic}
\end{algorithm}

The equation is of the type solved in trust-region methods \citep{more1983computing,conn2000trust}; the
reciprocal form $\omega^{-1/2}$ is what makes Newton's method globally convergent, and \citet{nesterov2007modified}
already observed that the norm-model subproblem reduces to a one-dimensional one. One iteration costs
$O(p)$ operations. In our tests with the relative tolerance $10^{-13}$ the median number of iterations was
three and the largest seven. Part~(i) says when
the norm-model method takes the undamped step: the linear system $r+Jh=0$ must be consistent and its
minimum-norm solution must satisfy $\beta\norm{(JJ^{\T})^{+}r}\le1$. Under Assumption~\ref{ass:ND} this holds as soon as
$f\le\frac{\mu}{\beta}$, which is how Algorithm~\ref{alg:norm} switches to the Gauss--Newton method near a solution.
The same algorithm solves the subproblem of the accelerated method (Algorithm~\ref{alg:agn}) for
$h=\norm{\cdot}$: one replaces $r$ by $F(y_{k+1})+F'(y_{k+1})(u_k-y_{k+1})$ and $\beta$ by $\frac{1}{\alpha_{k+1}}$.

\subsection{One factorization for all shifts}

An iteration of Algorithms~\ref{alg:ts} and \ref{alg:norm} needs the steps $h(\lambda)$ for several shifts: one per
trial value of $M$ in the method of three squares, and a few more per trial value in the norm-model
method. Refactoring $J^{\T}J+\lambda I$ for every shift would multiply the cost of an iteration by the number of
shifts. It is not necessary:
\begin{itemize}[leftmargin=1.5em]
\item \emph{Singular value decomposition.} After $J=U\Sigma V^{\T}$, every $h(\lambda)$ costs $O(p)$ operations in the basis
$V$ and one product with $V$.
\item \emph{Bidiagonalization.} A Householder bidiagonalization $J=PBQ^{\T}$ \citep{golub1965calculating} can be reused for all shifts. For $m\ge n$, $B^{\T}B+\lambda I$ is tridiagonal and each shifted solve costs $O(n)$ operations \citep{elden1977algorithms}.
\item \emph{Normal equations.} If $m\gg n$ and $J$ is well conditioned, one can form $J^{\T}J$ once and reduce it to
tridiagonal form; each shift is then an $O(n)$ solve.
\end{itemize}
Table~\ref{tab:cost} summarizes the costs. Experiment~4 in Section~\ref{sec:experiments} quantifies the gain: for a
$1600\times800$ Jacobian one tridiagonalization costs as much as about $\BreakEvenTridiag$ Cholesky factorizations, after
which the additional cost per shift is a tridiagonal solve and, when the step is required in the original coordinates, a basis transformation.

\begin{table}[ht]
\centering\small
\renewcommand{\arraystretch}{1.2}
\begin{tabular}{@{}>{\raggedright\arraybackslash}p{3.4cm}>{\raggedright\arraybackslash}p{5.6cm}>{\raggedright\arraybackslash}p{5.2cm}@{}}
\toprule
Regime & Preparation, once per linearization & Each further shift $\lambda$\\
\midrule
dense, moderate size & SVD or bidiagonalization, $O(mn\min\{m,n\})$ & $O(\min\{m,n\})$, plus $O(n\min\{m,n\})$ for the step\\
large sparse or matrix-free & $k$ Golub--Kahan steps: $k$ products with $J$ and $k$ with $J^{\T}$ & $O(k)$, plus $O(nk)$ for the step\\
tall dense, $m\gg n$ & one-sparse sketch, conditional on an embedding with $d=O(n)$ rows, and its SVD, $O(mn+n^{3})$ & $O(1)$ iterations of cost $O(mn)$ for fixed accuracy and embedding distortion\\
\bottomrule
\end{tabular}
\caption{Cost of the residual-norm model solves in Algorithms~\ref{alg:ts}--\ref{alg:restart}. For a general composite merit function $h$, the inner solver also depends on $h$. Each three-squares trial uses one shift. For the norm model, the number of Newton iterations depends on the trial. Lemma~\ref{lem:backtracking} bounds the total number of trials, and the median Newton count in our tests was three.}
\label{tab:cost}
\end{table}

\subsection{Large problems: one Krylov space for all shifts}
\label{sec:krylov}

When $J$ is available only through products $v\mapsto Jv$ and $u\mapsto J^{\T}u$, the steps are computed in the
Krylov subspaces
\[
 \cK_k=\spn\bigl\{J^{\T}r,\ (J^{\T}J)J^{\T}r,\ \dots,\ (J^{\T}J)^{k-1}J^{\T}r\bigr\}.
\]
Before breakdown, the Golub--Kahan process started from $r$ produces, with $k$ products by $J$ and $k$ by $J^{\T}$, matrices
$V_k\in\R^{n\times k}$ and $U_{k+1}\in\R^{m\times(k+1)}$ with orthonormal columns and a lower bidiagonal
$B_k\in\R^{(k+1)\times k}$ such that $JV_k=U_{k+1}B_k$, $U_{k+1}e_1=\frac{r}{f}$ and $\range(V_k)=\cK_k$
\citep{golub1965calculating,paige1982lsqr}. At a terminal zero left recurrence coefficient, omit the
last row of $B_k$ and the corresponding column of $U_{k+1}$. If $J^{\T}r=0$ both steps vanish.

\begin{proposition}[Projected models]\label{prop:krylov}
For every $y\in\R^{k}$, $M>0$ and $\lambda\ge0$,
\[
 \norm{r+JV_ky}=\norm{fe_1+B_ky},\qquad \norm{V_ky}=\norm{y},
\]
so the restrictions of both models \eqref{eq:norm-model} and \eqref{eq:ts-model} to $x+\cK_k$ are the same models
for the small matrix $B_k$ and the vector $fe_1$. Moreover:
\begin{enumerate}[label=(\roman*),leftmargin=2em]
\item $\cK_k$ does not depend on the shift: the $k$-th iterate of the conjugate gradient method applied to
$(J^{\T}J+\lambda I)h=-J^{\T}r$ from $h=0$ is the minimizer of $\norm{r+Jh}^{2}+\lambda\norm{h}^{2}$ over $\cK_k$, for every $\lambda\ge0$;
\item $\cK_k\subset\range(J^{\T})$, so a method that takes its steps in $x_k+\cK_k$ is of Gauss--Newton type;
\item if the process breaks down at step $k$, that is $\cK_{k+1}=\cK_k$, or if $k=\min\{m,n\}$, the minimizers of
both models over $x+\cK_k$ are their minimizers over $\R^{n}$.
\end{enumerate}
\end{proposition}

Hence one Krylov space, built once per linearization, serves all trial values of $M$ and all iterations of
the secular equation, which are solved for the $(k+1)\times k$ bidiagonal matrix by Algorithm~\ref{alg:secular}
at the cost $O(k)$ per shift after an SVD of $B_k$. This is the multi-shift property used by LSQR and LSMR
\citep{paige1982lsqr,fong2011lsmr}. Since the minimizers over $\cK_k$ are in general inexact steps, we need a
stopping rule for $k$.

\subsection{Inexact steps}

\begin{proposition}[Inexact steps]\label{prop:inexact}
Let $Q(h)=\psit_{x,M}(x+h)$ and let $h$ be any vector with
\begin{equation}\label{eq:inexact-test}
 \norm{\nabla Q(h)}^{2}\ \le\ M\bigl(Q(0)-Q(h)\bigr),\qquad \nabla Q(h)=\frac{1}{f}J^{\T}(r+Jh)+Mh .
\end{equation}
Then $Q(0)-Q(h)\ge\frac23\bigl(Q(0)-\min Q\bigr)$. If the steps of Algorithm~\ref{alg:ts} are replaced by vectors
$h_k\in\range(J_k^{\T})$ that satisfy $Q(0)-Q(h_k)\ge\theta\,(Q(0)-\min Q)$ for a fixed $\theta\in(0,1]$ and pass the acceptance test,
then:
\begin{enumerate}[label=(\roman*),leftmargin=2em]
\item the method is of Gauss--Newton type and $\min_{k<N}\hG_{L}(x_k)\le\sqrt{\frac{2L\Delta}{\theta N}}$ for $M\equiv L$;
\item if every accepted $M_k\le L$, the decrease estimates of Theorem~\ref{thm:pl-upper} hold with the factor $\theta$, that is
$f-f_{+}\ge\frac{\theta\mu f}{2(2Lf+\mu)}$ under Assumption~\ref{ass:PL} with $\fstar=0$ and $f-f_{+}\ge\frac{\theta\mu f}{2(Lf+\mu)}$
under Assumption~\ref{ass:ND}; the sufficient global-phase budget for reaching $f\le\frac{\mu}{L}$ scales by
$\frac1\theta$ before integer rounding, and afterwards $f_{+}\le\bigl(1-\frac{\theta}{6}\bigr)f$.
\end{enumerate}
\end{proposition}

The test \eqref{eq:inexact-test} is computable: CG already maintains the residual of the shifted normal equations, which equals $-f\nabla Q(h)$ with the right-hand side $-J^{\T}r$. Inexact
steps with fixed $\theta$ retain the order of the global-phase bound and have a local linear guarantee. For related analyses of increasing inner accuracy in Newton methods, see \citet{dembo1982inexact,eisenstat1996choosing}. The number of inner iterations is governed by
the condition number of the quadratic model, for which we use the bound
\begin{equation}\label{eq:kappa-inner}
 \frac{\lambda_{\max}(\nabla^{2}Q)}{\lambda_{\min}(\nabla^{2}Q)}\ \le\ \kappa:=1+\frac{\norm{J}^{2}}{Mf},
\end{equation}
since $\nabla^{2}Q=\frac1fJ^{\T}J+MI$. For fixed $M$ and $\norm{J}$, this bound decreases as the residual increases.

\begin{proposition}[Inner complexity]\label{prop:inner}
Let $\kappa$ be defined by \eqref{eq:kappa-inner}.
(i)~The conjugate gradient method applied to $Q$ from $h=0$ passes the test \eqref{eq:inexact-test} after at most
$\bigl\lceil\frac{\sqrt\kappa}{4}\ln(8\kappa+4)\bigr\rceil$ iterations, and reaches $Q(0)-Q(h)\ge\frac23(Q(0)-\min Q)$ after at most
$\lceil0.63\sqrt\kappa\,\rceil$ iterations.
(ii)~For every $M,f>0$ and $\kappa\ge8$ there are a diagonal matrix $J$ and a vector $r$ with $\norm{r}=f$ and
$1+\frac{\norm{J}^{2}}{Mf}=\kappa$ such that every $h\in\cK_j$ with $j\le\sqrt{\kappa/8}$ satisfies
$Q(0)-Q(h)\le\frac{16}{25}\bigl(Q(0)-\min Q\bigr)$.
\end{proposition}

Thus $\Theta\bigl(\sqrt{1+\norm{J}^{2}/(Mf)}\bigr)$ products with $J$ and $J^{\T}$ are necessary in the worst case and sufficient to obtain two thirds of the model decrease by Krylov methods. Under Assumption~\ref{ass:ND} with $\norm{J(x)}\le M_J$, the
global phase of the method of three squares with $M=L$ and these Krylov steps therefore costs
$O\bigl(\frac{Lf(x_0)}{\mu}\sqrt{1+\frac{M_J^{2}}{\mu}}\bigr)$ products in total, since $f_k\ge\frac{\mu}{L}$ in this phase.

\subsection{Tall problems: sketching the Jacobian once}

For $m\gg n$ and an ill-conditioned dense $J$, Krylov methods need many iterations and factorizations
cost $O(mn^{2})$. Randomized sketching removes the dependence on the conditioning
\citep{rokhlin2008fast,avron2010blendenpik,meng2014lsrn,martinsson2020randomized}: one compresses $J$ to a
matrix $SJ$ with $d=O(n)$ rows, factors the small matrix, and uses the factor as a preconditioner. For
Gauss--Newton methods the important point is that one sketch serves all shifts.

\begin{proposition}[A preconditioner for all shifts]\label{prop:sketch}
Let $S\in\R^{d\times m}$ satisfy $(1-\eta)\norm{Jv}^{2}\le\norm{SJv}^{2}\le(1+\eta)\norm{Jv}^{2}$ for all $v\in\R^{n}$ and some $\eta\in(0,1)$.
Let $SJ=\widehat U\widehat\Sigma\widehat V^{\T}$ with an orthogonal $\widehat V\in\R^{n\times n}$, and for $\lambda>0$ let
$P_{\lambda}=\widehat V(\widehat\Sigma^{\T}\widehat\Sigma+\lambda I)^{-\frac12}$. Then for every $\lambda>0$ the eigenvalues of
$P_{\lambda}^{\T}(J^{\T}J+\lambda I)P_{\lambda}$ lie in $\bigl[\frac{1}{1+\eta},\frac{1}{1-\eta}\bigr]$.
\end{proposition}

With $\eta=\frac12$ the preconditioned systems have condition number at most $3$ for all positive shifts
simultaneously, so each shifted solve takes a number of iterations that depends only on the required
accuracy. At zero shift the same argument applies when $SJ$ has full column rank. The embedding probability depends on the sketch distribution, its sparsity and the row count.
Dense Gaussian embeddings attain $d=O(n)$ for fixed distortion and failure probability.
Experiment~4 uses a single nonzero per column and measures its performance on the stated test matrix
\citep{clarkson2017low,woodruff2014sketching,martinsson2020randomized}; the test \eqref{eq:inexact-test} certifies
the computed step whether or not the embedding succeeded. Regularization makes sketching easier, not
harder: for a large shift, sketches of the size of the effective dimension suffice \citep{frangella2023randomized}.

\section{Numerical Experiments}
\label{sec:experiments}

The experiments have three purposes: to confirm that the lower bounds are attained on their instances
and that the methods behave as the theory predicts (Experiments 1 and 3), to show the methods on
standard test systems and on real data together with their limits (Experiments 2 and 5), and to measure
the gain from the linear algebra of Section~\ref{sec:implementation} (Experiment 4). All experiments were run
in double precision on one machine with two cores; the code, the raw results and the scripts that
generate every figure and table are in the supplementary material. Complexity is measured in calls of
the linearization oracle; residual evaluations at trial points are reported in
Appendix~\ref{app:experiments}, which also contains all settings and the complete tables. The code of the experiments is in the GitHub repository\footnote{\url{https://github.com/neyudin/Optimal-Gauss-Newton-Methods}}.

We compare Algorithm~\ref{alg:ts} (three squares) and Algorithm~\ref{alg:norm} (norm model) with three
standard methods implemented with the same kernels: the Levenberg--Marquardt method with the gain-ratio
update of the damping parameter, the Gauss--Newton method with the minimum-norm direction and an Armijo
line search, and the gradient method for $\frac12\norm{F}^{2}$ with an Armijo line search. In Experiment 2 we add
the MINPACK implementation of the Levenberg--Marquardt method \citep{more1978levenberg} as an external
reference, and in Experiment 5 the first-order method Adam.

\subsection{Experiment 1: the worst-case instances}

We run the methods on the instance \eqref{eq:nd-instance} of Theorem~\ref{thm:nd-lower} with $L=\mu=1$ and
$T=4,8,\dots,256$, and on the instance of Theorem~\ref{thm:stat-lower}. Algorithms~\ref{alg:ts} and \ref{alg:norm}
use the constant $M\equiv L$, for which the upper bounds are stated. The results are shown in
Figure~\ref{fig:hard} in the introduction and in Table~\ref{tab:exp1}.

No method passes the level $\frac{\mu}{L}$ before its $T$-th linearization, as Theorem~\ref{thm:nd-lower}
requires. The gradient and damped Gauss--Newton methods reach the level in exactly $T$ calls at
every tested dimension. The Levenberg--Marquardt run records $T+1$ calls, including the Jacobian at the
accepted point for its next iteration. With fixed $L$ the norm model and three squares take $1212$ and
$1219$ calls at $T=256$, about $4.7T$ in each case. At this dimension the global-phase estimates
$2Lf(x_0)/\mu$ and $4Lf(x_0)/\mu$ exceed the respective counts by factors of $21.5$ and $42.7$.
On the stationarity instance both runs check $\cG_L\le\eps$, including the linearization used to
verify the condition at the final point. At $T=256$ the norm model takes $1241$ calls and three squares
takes $1250$. The common lower bound is $T$; the displayed upper bound $2L\Delta/\eps^2$ controls
$\cG_L$ for the norm model and $\hG_L$ for three squares (Theorem~\ref{thm:stat-upper}).

\subsection{Experiment 2: Nesterov's test systems}

\citet{nesterov2020flexible} proposes to test Gauss--Newton methods on the systems
\[
 F_1(x)=x_1-1,\qquad F_i(x)=x_i-\phi(x_{i-1}),\quad i=2,\dots,n,
\]
with $\phi(t)=2t^{2}-1$ (Chebyshev oscillator) or $\phi(t)=-\cos\pi t$ (trigonometric oscillator), started from
$\bar x=(-1,1,\dots,1)$. Successive substitution gives the unique root $x_\ast=(1,\dots,1)$.
The Jacobian has unit diagonal and subdiagonal entries $-\phi'(x_i)$, so it is invertible at every point.
For Chebyshev, $\sigma_{\min}(J(x_\ast))\sim(15/16)4^{1-n}$; at $n=10$ it is
$3.6\cdot10^{-6}$. Any constant $\mu$ in Assumption~\ref{ass:ND} on a set containing the root
therefore satisfies $\mu\le\sigma_{\min}(J(x_\ast))^2$.
At $\bar x$ both systems have $F(\bar x)=J(\bar x)^{\T}F(\bar x)=-2e_1$.
The gradient method rejects its initial trial of length two and accepts length one, which takes it
to the root. For the experiment we perturb each coordinate of $\bar x$ independently by a centered
Gaussian variable of standard deviation $0.05$. Algorithms~\ref{alg:ts} and \ref{alg:norm}
use backtracking from $L_0=1$. We count a run as successful when its final residual satisfies
$\norm{F}\le10^{-10}$. The iteration limit is $40000$ for our solvers; for MINPACK the limit
is $40000$ residual evaluations, and its linearization count is the number of Jacobian evaluations.

\begin{figure}[ht]
\centering
\includegraphics[width=0.95\textwidth]{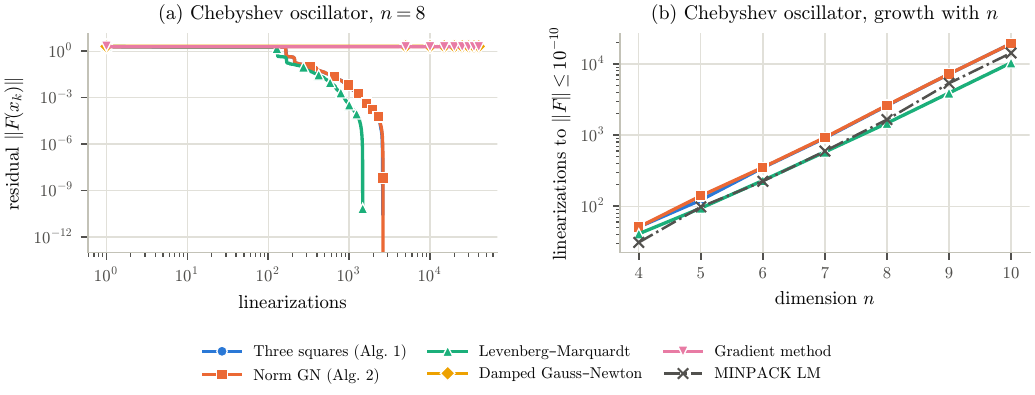}
\caption{Experiment 2, Chebyshev oscillator. (a)~Residual for $n=8$. (b)~Linearizations needed to reach
$\norm{F}\le10^{-10}$ as a function of the dimension. The curves of Algorithms~\ref{alg:ts} and \ref{alg:norm} nearly
coincide. The gradient method does not reach the tolerance within $40000$ linearizations for any $n$ shown,
and the Gauss--Newton method with a line search fails for $n\ge8$.}
\label{fig:exp2}
\end{figure}

On the Chebyshev oscillator (Figure~\ref{fig:exp2}, Table~\ref{tab:exp2}) all four regularized methods
reach the tolerance for $n=4,\ldots,10$. Algorithm~\ref{alg:ts} takes $51$, $348$, $2599$
and $19321$ linearizations at $n=4,6,8,10$, against $41$, $230$, $1471$, $10388$ for
our Levenberg--Marquardt implementation and $31$, $224$, $1655$, $14273$ for MINPACK. From the
first to the last dimension, the geometric mean increase per dimension is $2.69$, $2.52$ and
$2.78$, respectively. Both proposed methods stay within a factor of two of both Levenberg--Marquardt
implementations in these tests. Across the four tested values of $L_0$ at $n=6,8$, the largest
ratio of the maximum to the minimum count for the same method and dimension is $356/336<1.06$
(Table~\ref{tab:exp2-sens}). The gradient method exhausts its budget for $n=4,\ldots,10$,
as does Gauss--Newton with a line search for $n=8,9,10$.

On the trigonometric oscillator, $\phi'$ vanishes at $\pm1$, so $J(\bar x)=J(x_\ast)=I$.
At the perturbed starts the Levenberg--Marquardt method takes $6$--$10$ linearizations for the
four dimensions tested, and MINPACK takes $6$--$13$ for $n=5,10,20$. Algorithms~\ref{alg:ts} and \ref{alg:norm} with $L_0=1$ start with a damping
of the order of $f(x_0)$; they need $95$ linearizations for $n=5$ and about $12500$ for $n=10$, and for $n=20$ and
$n=40$ they stop making progress at $\norm{F}\approx1.65$ with $1.5\cdot10^{-6}\le\norm{\nabla f}\le8.4\cdot10^{-6}$ and a smallest singular value of the
Jacobian below $10^{-7}$; for $n=40$ MINPACK stops at the same value. The trajectory has entered a region
where the Jacobian is severely ill-conditioned. For fixed $n$, write $J=I-B$, where $B$ is
strictly lower bidiagonal with $\norm{B}\le\pi$. Then $B^n=0$ and
$J^{-1}=\sum_{j=0}^{n-1}B^j$. Thus Assumption~\ref{ass:ND} holds globally with
$\mu=(\sum_{j=0}^{n-1}\pi^j)^{-2}$, which can give a very large iteration bound. On this problem the outcome depends on the
initial estimate: at both $L_0=10^{-6}$ and $L_0=10^{-3}$ Algorithm~\ref{alg:ts} solves the systems with $n=10$ and $n=20$ in $8$
linearizations, while for $n=40$ it stalls for every $L_0$ that we tried (Table~\ref{tab:exp2-sens}). A good
initial estimate of the local curvature is therefore valuable in practice, and the theory, which
holds for every $L_0$, allows this sensitivity.

\subsection{Experiment 3: convex composite problems}

\begin{figure}[ht]
\centering
\includegraphics[width=0.95\textwidth]{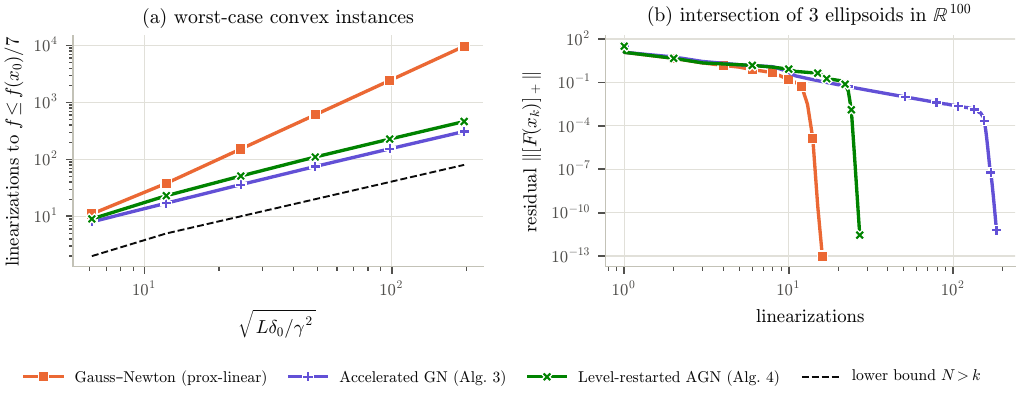}
\caption{Experiment 3. (a)~Worst-case instances of Theorem~\ref{thm:convex-lower}: linearizations needed to
reduce $f(x_0)$ by the factor $7$, with the constant $L$; the dashed line is $k$ in the lower bound $N>k$. (b)~A
system of three convex quadratic inequalities with $100$ unknowns and a Slater margin of one per cent.}
\label{fig:exp3}
\end{figure}

Panel~(a) of Figure~\ref{fig:exp3} shows the instances of Theorem~\ref{thm:convex-lower} for
$\kappa=25,\dots,25600$. The non-accelerated method needs a number of linearizations proportional to
$\frac{L\delta_0}{\gamma^{2}}$ ($9695$ for the largest instance), the accelerated methods a number proportional to
$\sqrt{L\delta_0/\gamma^{2}}$ ($309$ for Algorithm~\ref{alg:agn} and $462$ for Algorithm~\ref{alg:restart}), about $3.8$ and $5.7$
times the lower bound $81$ on the largest instance. On this instance, with fixed $L$ and a
target of $10^{-9}$, the restarted method takes $874$ linearizations and the non-accelerated method
takes $14259$. The accelerated run without restarts does not reach that target within its budget of
$1536200$ iterations (Table~\ref{tab:exp3}).

For the three random ellipsoids in $\R^{100}$, the non-accelerated method with backtracking reduces
the constraint residual from $5.1\cdot10^{-2}$ after $12$ linearizations to $9.5\cdot10^{-16}$
after $16$ (Figure~\ref{fig:exp3}(b)). It reaches the tolerance $10^{-11}$ in $16$ linearizations,
compared with $27$ for the restarted method and $183$ without restarts.

\subsection{Experiment 4: linear algebra}

\begin{figure}[ht]
\centering
\includegraphics[width=0.95\textwidth]{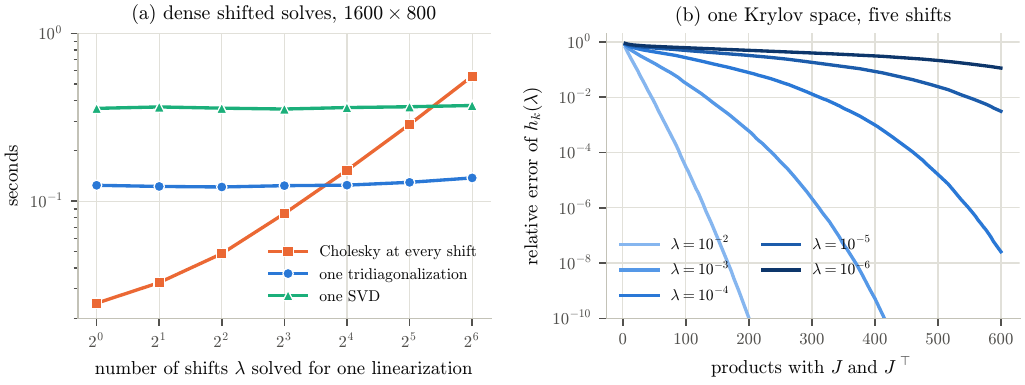}
\caption{Experiment 4. (a)~Time to compute the steps $h(\lambda)$ for a growing number of shifts with a dense
$1600\times800$ Jacobian. (b)~Relative error of the Krylov approximations of $h(\lambda)$ for five shifts
computed from one Golub--Kahan process, as a function of the number of products with $J$ and $J^{\T}$.}
\label{fig:exp4}
\end{figure}

\emph{Shifts.} For a dense $1600\times800$ Jacobian, a Cholesky factorization of $J^{\T}J+\lambda I$ for every shift costs
$\CholOneSeconds$ seconds for one shift and $\CholMaxSeconds$ seconds for $64$ shifts, while one tridiagonalization costs
about $\TridiagSeconds$ seconds for any number of shifts and one SVD about $\SvdSeconds$ seconds
(Figure~\ref{fig:exp4}(a)). The break-even points are about $\BreakEvenTridiag$ and $\BreakEvenSvd$ shifts. These estimates use the measured Cholesky times at one and $64$ shifts and the median
time of each reusable factorization. Each trial value of $M$ costs one shift for three squares.
For the norm model the number of shifts also depends on the secular equation; the median Newton
count in the kernel tests was three. In the Krylov setting of the next paragraph
additional shifts require only small projected solves and basis products.

\emph{Krylov spaces.} For a $2000\times1000$ matrix with singular values between $10^{-4}$ and $1$,
Figure~\ref{fig:exp4}(b) shows the error of the approximations of $h(\lambda)$ in $\cK_k$ for five shifts obtained from
the same Golub--Kahan process. We checked even subspace dimensions $k=2,4,\ldots,300$, using $k$ products with
$J$ and $k$ with $J^{\T}$ to form each prefix. For $\lambda=10^{-2},10^{-3},10^{-4}$ the first
tested prefixes with relative error at most $10^{-6}$ in the shifted energy norm require $132$,
$312$ and $552$ products. At the two smaller shifts the tolerance is not reached at any tested
prefix. Table~\ref{tab:exp4} compares these counts with the classical CG estimate for the actual
condition number $(1+\lambda)/(10^{-8}+\lambda)$ of the shifted normal matrix.

\emph{Sketching.} For a dense $20000\times200$ Jacobian with column scales spanning five orders of magnitude before rotation, LSQR without
preconditioning reaches its $5000$-iteration limit at $\lambda=0$ and $\lambda=10^{-10}\norm{J}^{2}$ and needs $1514$ iterations
for $\lambda=10^{-6}\norm{J}^{2}$. With the preconditioner of Proposition~\ref{prop:sketch}, built once from a sparse
sign sketch with $8n$ rows in \SketchSetupSeconds{} seconds, the full-column-rank test matrix gives one unshifted and three positively shifted systems, solved in $23$, $22$,
$18$ and $12$ iterations, each in less than $0.1$ seconds (Table~\ref{tab:exp4}).

\subsection{Experiment 5: regression with real data}

\begin{figure}[ht]
\centering
\includegraphics[width=0.95\textwidth]{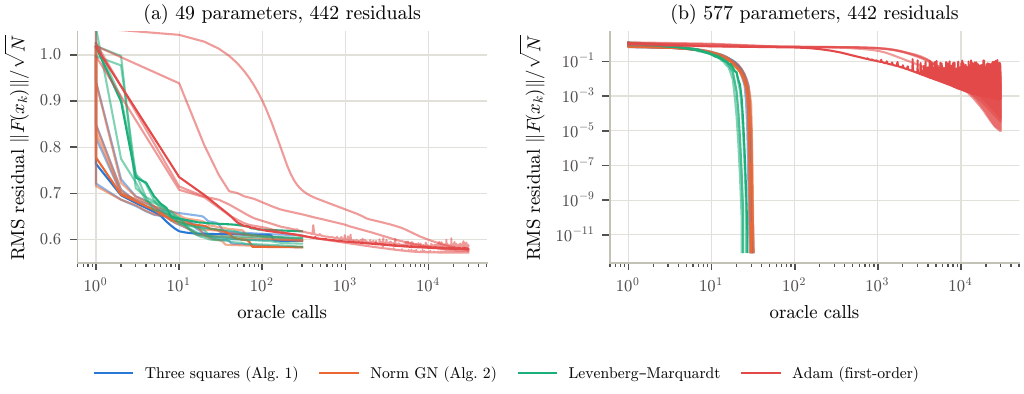}
\caption{Experiment 5: fitting a network with one hidden layer to the diabetes data set, five random
initializations per method. An oracle call is a linearization for the Gauss--Newton-type methods and a
gradient evaluation for Adam. (a)~Fewer parameters than residuals. (b)~More parameters than residuals.}
\label{fig:exp5}
\end{figure}

We fit a network with one hidden layer of $\tanh$ units to the diabetes data set of scikit-learn ($442$
observations, $10$ standardized features), which gives a nonlinear least-squares problem with $m=442$
residuals. With $4$ hidden units the network has $49$ parameters; with $48$ hidden units it has
$577$. Figure~\ref{fig:exp5} and Table~\ref{tab:exp5} compare the observed residuals.
For both widths the global optimum and the validity of the PL inequality on the starting sublevel
set remain unknown.

With $49$ parameters the final root-mean-square (RMS) residuals range from $0.572$ to $0.618$
over all methods and seeds. The median for Adam, taking the best of three step sizes for each
seed after $30000$ gradient evaluations per step size, is $0.577$. The three Gauss--Newton-type
methods give medians between $0.597$ and $0.603$ after $300$ linearizations.
With $577$ parameters all three reach $\norm{F}\le10^{-10}$ in $23$--$32$ linearizations for every
seed. Their final RMS residuals range from $1.6\cdot10^{-15}$ to $1.1\cdot10^{-12}$,
and Adam's from $9.9\cdot10^{-6}$ to $7.8\cdot10^{-4}$ in the original run. The oracle counts
measure different operations: a Gauss--Newton linearization forms the analytic Jacobian, and
Adam computes a full gradient by backpropagation. Table~\ref{tab:exp5} also gives elapsed times.

\section{Discussion and Future Work}
\label{sec:discussion}

\paragraph{What is settled.} Tables~\ref{tab:nonconvex} and \ref{tab:convex} give matching orders for stationarity, the global phase of solvable systems and the two global convex rates under the row-span oracle. For a positive floor the bounds capture a logarithmic dependence on accuracy when $L\fstar/\mu$ is sufficiently large. The norm-model method of
\citet{nesterov2007modified} and the method of three squares of \citet{nesterov2020flexible} attain the optimal order for the global phase of uniformly nondegenerate nonlinear systems.
Both methods then converge quadratically. Acceleration attains the optimal global order in the convex
minorizing-model class. The picture
has a simple reading: the quantity that governs the complexity is $\frac{Lf(x_0)}{\mu}$, the number of steps of
length $\frac{\sqrt\mu}{L}$, on which the linearization is reliable, that fit into the upper bound
$\frac{f(x_0)}{\sqrt\mu}$ on the distance to the solution set; without convexity these steps cannot be combined, and with
convexity they can, which gives the square root.

\paragraph{What is not.} The constants of the upper and lower bounds differ by factors between $20$ and
$1600$, and Experiment~1 suggests that the truth is closer to the lower bounds for methods with a line
search. The lower bounds need a dimension of the order of the number of linearizations and are proved
for the span class. The coordinate-support argument applies pathwise to methods that randomize
inside the allowed span. Extending it to unrestricted queries requires a different oracle argument
(Remark~\ref{rem:deterministic}). The optimal local dependence on accuracy with free residual
evaluations remains open for uniformly nondegenerate systems. For a positive
floor the logarithmic lower bound requires the parameter and accuracy ranges of Proposition~\ref{prop:floor-lower}(b), and the logarithmic term of our
upper bound does not vanish as $\fstar\to0$; under sharpness the doubly logarithmic term of
Theorem~\ref{thm:restart} has no matching lower bound. Under the
Polyak--\L{}ojasiewicz inequality alone we proved only the local order $\frac32$ for the method of three
squares, and we do not know whether it is quadratic. Finally, the experiments on the trigonometric
oscillator show that a small nondegeneracy constant at fixed dimension can make the guaranteed
iteration count large and the observed behaviour sensitive to the initial damping.

We see the following directions for further work.

\paragraph{Stochastic and finite-sum problems.} In regression, $F$ is a sum or an expectation of residual
blocks and only mini-batches of Jacobian rows are available. Stochastic versions of the method of three
squares were proposed by \citet{nesterov2020flexible} and analysed by \citet{yudin2021flexible}; stochastic
prox-linear and Gauss--Newton methods with variance reduction are studied by \citet{duchi2018stochastic},
\citet{davis2019stochastic}, \citet{trandinh2020stochastic} and \citet{zhang2022stochastic}. Lower bounds for this setting
are open. For interpolating finite sums, every residual block vanishes at a common root, so sampling noise in the least-squares gradient vanishes there, so one
expects the batch size, and not the accuracy, to enter the complexity, in the spirit of interpolation
results for stochastic gradient methods; the chain with an elbow of Section~\ref{sec:lower} is a natural
starting point for a lower bound, because its residual stays large until the last coordinate is found.

\paragraph{Inexact oracles.} Proposition~\ref{prop:inexact-model} gives the accumulation of a model error in the
accelerated method, and Proposition~\ref{prop:inexact} treats inexact solutions of the subproblem. A
theory of inexact residuals and Jacobians for the nonconvex regimes, with an explicit trade-off between
the rate and the accumulation of the error as in the intermediate methods for inexact first-order
oracles \citep{devolder2014first,stonyakin2021inexact}, would cover Jacobians obtained by finite differences, by
low-precision automatic differentiation or by sketching of the rows.

\paragraph{Simple constraints and non-Euclidean setups.} If the unknowns are restricted to a simple
closed convex set, minimizing the models over this set can produce steps outside the range of
the transposed Jacobian. The upper bounds under
Lemma~\ref{lem:curve} then require a constrained analogue of the distance estimate, and the lower bounds require
a definition of the method class that replaces the span condition by a condition on the support, as
in the zero-respecting methods of \citet{carmon2020lower}. General norms in the spaces of unknowns and of
residuals, which the scheme of \citet{nesterov2007modified} allows, and models with Bregman distances are
further steps.

\paragraph{Adaptivity.} Backtracking makes all methods of this paper adaptive to $L$, and
Algorithm~\ref{alg:restart} is adaptive to the sharpness constant because it uses the known optimal value.
For a positive floor the optimal value is unknown, and restart schemes need either the growth constant,
as in the fixed-length restarts used for quasar-convex acceleration by \citet{kuruzov2026continuized}, or
a search over it \citep{roulet2020sharpness,renegar2022simple}. An accelerated Gauss--Newton method that is adaptive
to the unknown floor and to the unknown Polyak--\L{}ojasiewicz or sharpness constant, without logarithmic
overhead, is an open problem; a bundle of Gauss--Newton models, which provides a lower bound on the
optimal value under Assumption~\ref{ass:C}, is one way to approach it along the lines of
\citet{lan2015bundle}. Structures between the Polyak--\L{}ojasiewicz inequality and convexity, such as
quasar-convexity of the merit function \citep{kuruzov2026continuized}, are also of interest: for them
acceleration is possible, although the lower bound of Theorem~\ref{thm:nd-lower} excludes it for
nondegenerate systems in general.
Universal versions that adapt to a H\"older continuous Jacobian in the sense of
\citet{gasnikov2018universal} are a related question.

\paragraph{Generalized smoothness.} For some models used in deep learning the Jacobian has no global Lipschitz constant, and conditions of the form $\norm{J(x)-J(y)}\le(L_0+L_1\norm{F(x)})\norm{x-y}$ for nearby points,
in the spirit of the generalized smoothness of \citet{zhang2020why}, are more realistic. The damping
$Mf(x)$ of the method of three squares already scales with the residual, which suggests that this
method is the natural candidate for such classes, with $M$ replaced by an affine function of the
residual; both the upper bounds and the chain constructions would have to be redone.

\paragraph{Other extensions.} (i)~Higher-order information: models that include second derivatives of
$F$, or tensor methods for the merit function, leave the class of Definition~\ref{def:gn}, and the
corresponding complexity is not known for nondegenerate systems. (ii)~Accumulated Jacobians: the lower bounds apply to an update based on
several past linearizations whenever its displacement belongs to their joint row space.
An arbitrary secant update need not have this property.
(iii)~Formal verification: the accompanying Lean development proves the span obstruction
and the analytic properties of both chain families used in Theorems~\ref{thm:stat-lower}
and~\ref{thm:nd-lower}. Appendix~\ref{app:tools} describes the formalization.

\acks{The authors thank Yurii Nesterov for the preprint on which this work builds.}

\appendix
\section{Proofs for Sections~\ref{sec:setup} and \ref{sec:methods}}
\label{app:basic}

Throughout the appendix, $J=J(x)$, $F=F(x)$ and $f=f(x)$ when the point $x$ is fixed, and
$h(\lambda)=-(J^{\T}J+\lambda I)^{-1}J^{\T}F$ for $\lambda>0$. We use repeatedly the identities
\begin{equation}\label{eq:push}
 \bigl(J^{\T}J+\lambda I_n\bigr)^{-1}J^{\T}=J^{\T}\bigl(JJ^{\T}+\lambda I_m\bigr)^{-1},\qquad
 I_m-J\bigl(J^{\T}J+\lambda I_n\bigr)^{-1}J^{\T}=\lambda\bigl(JJ^{\T}+\lambda I_m\bigr)^{-1},
\end{equation}
valid for $\lambda>0$; the first follows from $J^{\T}(JJ^{\T}+\lambda I)=(J^{\T}J+\lambda I)J^{\T}$ and the second from the first.

\begin{proofof}{Lemma~\ref{lem:major}}
By the Newton--Leibniz formula and Assumption~\ref{ass:L},
\[
 \norm{F(y)-\lin{x}{y}}=\Norm{\int_{0}^{1}\bigl(J(x+t(y-x))-J(x)\bigr)(y-x)\,dt}\le\int_{0}^{1}Lt\norm{y-x}^{2}dt=\frac{L}{2}\norm{y-x}^{2}.
\]
Hence $f(y)\le\norm{\lin{x}{y}}+\frac{L}{2}\norm{y-x}^{2}\le\psin_{x,\beta}(y)$ for $\beta\ge L$. With $a=\norm{\lin{x}{y}}$,
\[
 \psit_{x,\beta}(y)-\psin_{x,\beta}(y)=\frac{f}{2}+\frac{a^{2}}{2f}-a=\frac{(f-a)^{2}}{2f}\ge0 .
\]
\end{proofof}

\begin{proofof}{Lemma~\ref{lem:decrease}}
Both models are the sum of a convex function and $\frac{\beta}{2}\norm{y-x}^{2}$, hence $\beta$-strongly convex, and both
take the value $f(x)$ at $y=x$. For a $\beta$-strongly convex function $\varphi$ with minimizer $y_{*}$ one has
$\varphi(x)\ge\varphi(y_{*})+\frac{\beta}{2}\norm{x-y_{*}}^{2}$, which gives \eqref{eq:dec-norm} and the inequality in \eqref{eq:dec-ts}.

The quadratic function $\norm{F+Jh}^{2}+\lambda\norm{h}^{2}$ of $h$ with $\lambda=\beta f$ is minimized by $h(\lambda)$, and by \eqref{eq:push}
its minimal value is $\ip{(I-J(J^{\T}J+\lambda I)^{-1}J^{\T})F}{F}=\lambda\ip{(JJ^{\T}+\lambda I)^{-1}F}{F}$. Therefore
$\Tt_{\beta}(x)=x+h(\beta f)$, which is \eqref{eq:ts-step}, and
\[
 f-\psit_{x,\beta}(\Tt_{\beta}(x))=\frac{f}{2}-\frac{\beta}{2}\ip{(JJ^{\T}+\beta fI)^{-1}F}{F}
 =\frac{1}{2f}\ip{\bigl(I-\beta f(JJ^{\T}+\beta fI)^{-1}\bigr)F}{F},
\]
which equals the middle expression of \eqref{eq:dec-ts} because $I-\lambda(JJ^{\T}+\lambda I)^{-1}=JJ^{\T}(JJ^{\T}+\lambda I)^{-1}$.
\end{proofof}

\begin{proofof}{Lemma~\ref{lem:range}}
By \eqref{eq:push}, $h(\lambda)=-J^{\T}(JJ^{\T}+\lambda I)^{-1}F\in\range(J^{\T})$, which covers $\Tt_{\beta}(x)-x$; the vectors
$J^{+}F=J^{\T}(JJ^{\T})^{+}F$ and $J^{\T}F$ are in $\range(J^{\T})$ as well. Let $h$ be the minimizer of
$\varphi(h)=g(Jh)+\frac{\beta}{2}\norm{h-v}^{2}$, where $g$ is any function and $v$ any vector (for the norm model
$g=\norm{F+\cdot\,}$ and $v=0$). Decompose $h-v=p+q$ with $p\in\range(J^{\T})$ and $q\in\ker J$. Then $Jh=J(v+p)$ and
$\norm{h-v}^{2}=\norm{p}^{2}+\norm{q}^{2}$, so $\varphi(v+p)\le\varphi(h)$ with equality only if $q=0$. Hence
$h-v\in\range(J^{\T})$. For a minimizer over a subspace of $\range(J^{\T})$ there is nothing to prove.
Finally, the iterates of a Krylov method for the normal equations started from zero lie in
$\spn\{(J^{\T}J)^{i}J^{\T}F:\ i\ge0\}$, and $(J^{\T}J)^{i}J^{\T}F=J^{\T}(JJ^{\T})^{i}F\in\range(J^{\T})$.
\end{proofof}

\begin{proofof}{Lemma~\ref{lem:measures}}
Let $h=\Tn_{\beta}(x)-x$ and $\varphi_0(u)=\norm{F+Ju}$. The function $\varphi_0$ is convex and differentiable at $u=0$ with
$\nabla\varphi_0(0)=\frac{J^{\T}F}{\norm{F}}=\nabla f(x)$, hence $\varphi_0(h)\ge f+\ip{\nabla f(x)}{h}$. By \eqref{eq:dec-norm},
$f-\varphi_0(h)-\frac{\beta}{2}\norm{h}^{2}\ge\frac{\beta}{2}\norm{h}^{2}$. Combining the two inequalities,
\[
 \beta\norm{h}^{2}\le f-\varphi_0(h)\le-\ip{\nabla f(x)}{h}\le\norm{\nabla f(x)}\norm{h},
\]
that is, $\cG_{\beta}(x)=\beta\norm{h}\le\norm{\nabla f(x)}$.

By Proposition~\ref{prop:secular}, whose proof in Appendix~\ref{app:linalg} does not use the present lemma,
$h=h(\lambda_{*})$ with $0\le\lambda_{*}\le\beta f$ (and $h(0)=-J^{+}F$). In the notation of that proposition
$\norm{h(\lambda)}^{2}=\sum_i\frac{s_i^{2}c_i^{2}}{(s_i^{2}+\lambda)^{2}}$ is nonincreasing in $\lambda\ge0$, so
$\norm{\Tt_{\beta}(x)-x}=\norm{h(\beta f)}\le\norm{h(\lambda_{*})}=\norm{\Tn_{\beta}(x)-x}$, which is $\hG_{\beta}(x)\le\cG_{\beta}(x)$.

Finally, if $\norm{J}\le M$, all eigenvalues of $J^{\T}J+\beta fI$ are at most $M^{2}+\beta f$, hence
$\norm{h(\beta f)}\ge\frac{\norm{J^{\T}F}}{M^{2}+\beta f}$ and
$\hG_{\beta}(x)\ge\frac{\beta f}{M^{2}+\beta f}\cdot\frac{\norm{J^{\T}F}}{f}=\frac{\beta f}{\beta f+M^{2}}\norm{\nabla f(x)}$.
\end{proofof}

\begin{proofof}{Lemma~\ref{lem:backtracking}}
By Lemma~\ref{lem:major} the acceptance test of either algorithm holds for every trial value $M\ge L$ and every
trial step, so the inner loop terminates. If the accepted value $M_k$ is not the first trial value $L_k$,
then $\frac{M_k}{2}$ was rejected, hence $\frac{M_k}{2}<L$. Thus $M_k\le\max\{L_k,2L\}$ and
$L_{k+1}=\frac{M_k}{2}\le\max\{\frac{L_k}{2},L\}$. By induction $L_k\le\max\{L_0,L\}$ and $M_k\le\max\{L_0,2L\}$ for all $k$.
If iteration $k$ makes $i_k+1$ trials, then $M_k=2^{i_k}L_k$ and $L_{k+1}=2^{i_k-1}L_k$, that is
$i_k+1=2+\log_{2}\frac{L_{k+1}}{L_k}$. Summing over $k<N$ gives $2N+\log_{2}\frac{L_N}{L_0}$ trial points, and
$L_N=\frac{M_{N-1}}{2}\le\frac12\max\{L_0,2L\}$.
\end{proofof}

\section{Proofs for Section~\ref{sec:nonconvex}}
\label{app:upper}

Throughout this appendix the algorithms run with $M\equiv L$ unless backtracking is mentioned. If an
algorithm stops at a root $x_k$, we continue the sequence by $x_j=x_k$ for $j>k$; all statements are then
trivially true for the continued part.

\begin{proofof}{Theorem~\ref{thm:stat-upper}}
For Algorithm~\ref{alg:norm}, Lemma~\ref{lem:major} and \eqref{eq:dec-norm} give
\[
 f(x_{k+1})\le\psin_{x_k,L}(x_{k+1})\le f(x_k)-\frac{L}{2}\norm{x_{k+1}-x_k}^{2},
\]
and for Algorithm~\ref{alg:ts} the same inequality follows from $f(x_{k+1})\le\psit_{x_k,L}(x_{k+1})$ and
\eqref{eq:dec-ts}. Summing over $k<N$ gives \eqref{eq:stat-sum}, and the smallest of $N$ nonnegative numbers is at most
their mean, which gives the bound on $\min_kL\norm{x_{k+1}-x_k}$. By definition \eqref{eq:gm},
$L\norm{x_{k+1}-x_k}$ equals $\cG_{L}(x_k)$ for Algorithm~\ref{alg:norm} and $\hG_{L}(x_k)$ for
Algorithm~\ref{alg:ts}; with $N=\max\{1,\lceil2L\Delta/\eps^{2}\rceil\}$ the bound is at most $\eps$.

Let now $\fstar>0$ and $\norm{J(x)}\le M_J$ on $\cL_0$. The iterates stay in $\cL_0$ because $f(x_k)$ does not
increase. By Lemma~\ref{lem:measures}, for both algorithms $\hG_{L}(x_k)\le L\norm{x_{k+1}-x_k}$ and
\[
 \norm{\nabla f(x_k)}\le\Bigl(1+\frac{M_J^{2}}{Lf(x_k)}\Bigr)\hG_{L}(x_k)\le\Bigl(1+\frac{M_J^{2}}{L\fstar}\Bigr)L\norm{x_{k+1}-x_k},
\]
which gives \eqref{eq:stat-grad}.
\end{proofof}

\begin{proofof}{Lemma~\ref{lem:curve}}
Set $g(y)=\sqrt{\max\{f(y)^2-c^2,0\}}$, $a=\sqrt\mu$, $b=f(x)-\delta$ and
$t=\sqrt{b^2-c^2}$. Then $c\le b<f(x)$, $0\le t<g(x)$ and $g$ is continuous. At each $y$ with
$t<g(y)\le g(x)$ we have $c<f(y)\le f(x)$ and
\[
 \nabla g(y)=\frac{J(y)^{\T}F(y)}{g(y)},\qquad \norm{\nabla g(y)}\ge a.
\]

Let $R=(g(x)-t)/a$ and $B=\{y:\norm{y-x}\le R\}$. We show that $B$ contains a point where
$g=t$. Otherwise $g>t$ throughout $B$, by continuity along line segments from $x$.
Let $w$ minimize $g$ on the compact ball $B$, and put $\eta=(g(w)-t)/(2a)>0$.
Choose a minimizer $z$ on $B$ of
\[
 H(y)=g(y)+a\sqrt{\norm{y-x}^2+\eta^2}.
\]
Comparison with $x$ gives $H(z)\le g(x)+a\eta$ and hence $g(z)\le g(x)$. At any boundary point
$y$ we have $H(y)>g(w)+aR=g(x)+2a\eta$. Thus $z$ is interior. Since $t<g(z)\le g(x)$,
$H$ is differentiable at $z$ and $\nabla H(z)=0$, so
\[
 \norm{\nabla g(z)}
 =a\frac{\norm{z-x}}{\sqrt{\norm{z-x}^2+\eta^2}}<a .
\]
This contradicts the lower bound for $\norm{\nabla g(z)}$.

Consequently some $w\in B$ satisfies $g(w)=t$, which implies $f(w)\le b$, also when $b=c$.
Continuity of $f$ on the segment $[x,w]$ gives a point $z\in B$ with $f(z)=b$.
The definition of $R$ gives \eqref{eq:curve}.

Under Assumption~\ref{ass:PL} the hypothesis holds with $c=\fstar$. If $f(x)>\fstar$, the point $z$ with
$\delta=f(x)-\fstar$ satisfies $f(z)=\fstar$, so the infimum is attained and
$\dist(x,\Xstar)\le\norm{z-x}\le\sqrt{(f(x)^{2}-\fstar^{2})/\mu}$; if $f(x)=\fstar$ there is nothing to prove. For $c=0$ the
right-hand side of \eqref{eq:curve} is $\frac{\delta}{\sqrt\mu}$. Under Assumption~\ref{ass:ND} the hypothesis holds with
$c=0$ because $\norm{J^{\T}F}^{2}=\ip{JJ^{\T}F}{F}\ge\mu\norm{F}^{2}$; the point $z$ with $\delta=f(x)$ is then a root of the system,
which shows that $\fstar=0$ and that Assumption~\ref{ass:ND} implies Assumption~\ref{ass:PL}.
\end{proofof}

\begin{proofof}{Theorem~\ref{thm:pl-upper}}
We use the following consequences of Lemma~\ref{lem:major}: for every $z$,
\begin{equation}\label{eq:lin-at-z}
 \norm{\lin{x}{z}}\le f(z)+\frac{L}{2}\norm{z-x}^{2},\qquad \psin_{x,L}(z)\le f(z)+L\norm{z-x}^{2},
\end{equation}
and for the points after one step
\begin{equation}\label{eq:after-step}
 f_{+}^{\mathrm n}\le\min_{y}\psin_{x,L}(y),\qquad f_{+}^{\mathrm t}\le\psin_{x,L}(\Tt_{L}(x))\le\psit_{x,L}(\Tt_{L}(x))=\min_{y}\psit_{x,L}(y).
\end{equation}

\emph{Part (i), norm model.} For $\delta\in(0,f]$ let $z$ be the point of Lemma~\ref{lem:curve} with $c=0$:
$f(z)=f-\delta$ and $\norm{z-x}\le\frac{\delta}{\sqrt\mu}$. By \eqref{eq:after-step} and \eqref{eq:lin-at-z},
\[
 f_{+}^{\mathrm n}\le\psin_{x,L}(z)\le f-\delta+\frac{L}{\mu}\delta^{2}.
\]
If $f\ge\frac{\mu}{2L}$, the choice $\delta=\frac{\mu}{2L}$ gives $f_{+}^{\mathrm n}\le f-\frac{\mu}{4L}$; otherwise $\delta=f$ gives
$f_{+}^{\mathrm n}\le\frac{L}{\mu}f^{2}$. This is \eqref{eq:pl-norm}.

\emph{Part (i), three squares, decrease.} Let $\delta=\frac{\mu f}{2Lf+\mu}\in(0,f]$ and let $z$ be as above. Put
$s=\delta-\frac{L}{2\mu}\delta^{2}$. Since $\frac{L\delta}{2\mu}=\frac{Lf}{2(2Lf+\mu)}\le\frac14$, we have $0\le s\le\delta\le f$, and by
\eqref{eq:lin-at-z}, $0\le\norm{\lin{x}{z}}\le f-\delta+\frac{L}{2\mu}\delta^{2}=f-s$. Therefore
\begin{align*}
 \psit_{x,L}(z)&\le\frac{f}{2}+\frac{(f-s)^{2}}{2f}+\frac{L}{2\mu}\delta^{2}=f-s+\frac{s^{2}}{2f}+\frac{L}{2\mu}\delta^{2}\\
 &\le f-\delta+\frac{L}{\mu}\delta^{2}+\frac{\delta^{2}}{2f}=f-\delta+\frac{2Lf+\mu}{2\mu f}\delta^{2}=f-\frac{\delta}{2}.
\end{align*}
By \eqref{eq:after-step}, $f_{+}^{\mathrm t}\le\psit_{x,L}(z)\le f-\frac{\mu f}{2(2Lf+\mu)}$, the first inequality in \eqref{eq:pl-ts}.

\emph{Part (i), three squares, local rate.} Let $Lf\le\mu$, $q=\frac{Lf}{\mu}\le1$, and let $z$ be a root with
$\norm{z-x}\le\frac{f}{\sqrt\mu}$ (Lemma~\ref{lem:curve} with $\delta=f$). By \eqref{eq:lin-at-z},
$\norm{\lin{x}{z}}\le\frac{L}{2\mu}f^{2}$, hence
\[
 \psit_{x,L}(z)\le\frac{f}{2}+\frac{L^{2}f^{3}}{8\mu^{2}}+\frac{Lf^{2}}{2\mu}=\frac{f}{2}+E,\qquad E=f\Bigl(\frac{q}{2}+\frac{q^{2}}{8}\Bigr).
\]
Let $a=\norm{\lin{x}{\Tt_{L}(x)}}$ and $d=\norm{\Tt_{L}(x)-x}$. Since
$\psit_{x,L}(\Tt_{L}(x))=\frac f2+\frac{a^{2}}{2f}+\frac L2d^{2}\le\psit_{x,L}(z)$, we get $\frac{a^{2}}{2f}+\frac{L}{2}d^{2}\le E$, so
$a\le\sqrt{2fE}$ and $\frac L2d^{2}\le E$. By \eqref{eq:after-step},
\[
 f_{+}^{\mathrm t}\le a+\frac{L}{2}d^{2}\le\sqrt{2fE}+E=f\sqrt{q}\Bigl(\sqrt{1+\frac{q}{4}}+\frac{\sqrt q}{2}+\frac{q^{3/2}}{8}\Bigr)
 \le f\sqrt q\Bigl(\frac{\sqrt5}{2}+\frac58\Bigr)\le\frac74f\sqrt q ,
\]
which is the second inequality in \eqref{eq:pl-ts}.

\emph{Part (ii), norm model.} Under Assumption~\ref{ass:ND} the matrix $JJ^{\T}$ is invertible. For $t\in[0,1]$ let
$y_t=x-tJ^{\T}(JJ^{\T})^{-1}F$. Then $\lin{x}{y_t}=(1-t)F$ and
$\norm{y_t-x}^{2}=t^{2}\ip{(JJ^{\T})^{-1}F}{F}\le\frac{t^{2}f^{2}}{\mu}$, hence by \eqref{eq:after-step}
\[
 f_{+}^{\mathrm n}\le\psin_{x,L}(y_t)\le(1-t)f+\frac{L f^{2}}{2\mu}t^{2}.
\]
If $f\ge\frac{\mu}{L}$, the choice $t=\frac{\mu}{Lf}$ gives $f_{+}^{\mathrm n}\le f-\frac{\mu}{2L}$; otherwise $t=1$ gives
$f_{+}^{\mathrm n}\le\frac{L}{2\mu}f^{2}$. This is \eqref{eq:nd-norm}.

\emph{Part (ii), three squares.} The eigenvalues of $JJ^{\T}$ are at least $\mu$ and $t\mapsto\frac{t}{t+Lf}$ is increasing,
so \eqref{eq:dec-ts} gives $f-\psit_{x,L}(\Tt_{L}(x))\ge\frac{1}{2f}\cdot\frac{\mu}{\mu+Lf}f^{2}$, and the first inequality in
\eqref{eq:nd-ts} follows from \eqref{eq:after-step}. For the second one, let $\lambda=Lf\le\mu$. By \eqref{eq:push},
\[
 \lin{x}{\Tt_{L}(x)}=\lambda(JJ^{\T}+\lambda I)^{-1}F,\qquad
 \norm{\Tt_{L}(x)-x}^{2}=\ip{JJ^{\T}(JJ^{\T}+\lambda I)^{-2}F}{F}.
\]
The first vector has norm at most $\frac{\lambda f}{\mu+\lambda}$. The function $t\mapsto\frac{t}{(t+\lambda)^{2}}$ is decreasing for
$t\ge\lambda$, and all eigenvalues of $JJ^{\T}$ are at least $\mu\ge\lambda$, so the second quantity is at most
$\frac{\mu f^{2}}{(\mu+\lambda)^{2}}$. By \eqref{eq:after-step},
\[
 f_{+}^{\mathrm t}\le\frac{Lf^{2}}{\mu+Lf}+\frac{L}{2}\cdot\frac{\mu f^{2}}{(\mu+Lf)^{2}}\le\frac{Lf^{2}}{\mu}+\frac{Lf^{2}}{2\mu}=\frac{3L}{2\mu}f^{2}.
\]
\end{proofof}

\begin{proofof}{Corollary~\ref{cor:pl-complexity}}
Let $f_k=f(x_k)$, $q_k=\frac{Lf_k}{\mu}$ and $\ell=\log_{2}\frac{\mu}{L\eps}\ge1$. The sequence $f_k$ is nonincreasing. We use two
elementary facts. (A)~If $f_{k+1}\le f_k-b$ whenever $f_k\ge a$, where $0<b\le a$, then the number $K$ of indices
with $f_k\ge a$ is zero if $f_0<a$ and otherwise satisfies $K\le\frac{f_0-a}{b}+1$: these indices are $0,\dots,K-1$, and
$a\le f_{K-1}\le f_0-(K-1)b$. (B)~If $v_{j+1}\le v_j^{p}$ for $j\ge0$ with $p>1$ and $0\le v_0\le\frac12$, then
$v_j\le2^{-p^{j}}$.

\emph{Norm model under Assumption~\ref{ass:ND}.} By \eqref{eq:nd-norm} and (A) with $a=\frac{\mu}{L}$, $b=\frac{\mu}{2L}$, at most
$K\le\frac{2Lf_0}{\mu}-1$ indices have $f_k\ge\frac{\mu}{L}$ (or $K=0$). For $k\ge K$ the numbers $v=\frac{q_k}{2}<\frac12$ satisfy
$v_{+}\le v^{2}$, so by (B) $q_{K+j}\le2\cdot2^{-2^{j}}$, which is at most $\frac{L\eps}{\mu}$ as soon as $2^{j}\ge1+\ell$. Since
$\log_{2}(1+\ell)\le\log_{2}\ell+1$, it suffices to take $j=\lceil\log_{2}\ell\rceil+1\le\log_{2}\ell+2$, and
$K+j\le\frac{2Lf_0}{\mu}+\log_{2}\ell+2$.

\emph{Three squares under Assumption~\ref{ass:ND}.} If $f_k\ge\frac{\mu}{L}$, the first inequality in \eqref{eq:nd-ts} gives
$f_k-f_{k+1}\ge\frac{\mu f_k}{2(Lf_k+\mu)}\ge\frac{\mu}{4L}$, so by (A) at most $K\le\frac{4Lf_0}{\mu}-3$ indices have $f_k\ge\frac{\mu}{L}$.
If $q_k\le1$, the same inequality gives $f_{k+1}\le\bigl(1-\frac{1}{2(q_k+1)}\bigr)f_k\le\frac34f_k$, so
$q_{K+4}\le\bigl(\frac34\bigr)^{4}<\frac13$. By the second inequality in \eqref{eq:nd-ts}, the numbers $v=\frac32q_k$ satisfy
$v_{+}\le v^{2}$, and $v_{K+4}<\frac12$. By (B), $q_{K+4+j}\le\frac23\cdot2^{-2^{j}}\le\frac{L\eps}{\mu}$ for $j=\lceil\log_{2}\ell\rceil$. Hence
$K+4+j\le\frac{4Lf_0}{\mu}+\log_{2}\ell+2$ if $K\ge1$ and at most $\log_{2}\ell+5$ if $K=0$.

\emph{Norm model under Assumption~\ref{ass:PL}.} By \eqref{eq:pl-norm} and (A) with $a=\frac{\mu}{2L}$, $b=\frac{\mu}{4L}$,
$K\le\frac{4Lf_0}{\mu}-1$. For $k\ge K$, $q_k<\frac12$ and $q_{k+1}\le q_k^{2}$, so by (B) $q_{K+j}\le2^{-2^{j}}\le\frac{L\eps}{\mu}$ for
$j=\lceil\log_{2}\ell\rceil$, and $K+j\le\frac{4Lf_0}{\mu}+\log_{2}\ell+1$.

\emph{Three squares under Assumption~\ref{ass:PL}.} If $f_k\ge\frac{\mu}{2L}$, the first inequality in \eqref{eq:pl-ts} gives
$f_k-f_{k+1}\ge\frac{\mu f_k}{2(2Lf_k+\mu)}\ge\frac{\mu}{8L}$, so $K\le\frac{8Lf_0}{\mu}-3$ by (A). If $q_k\le\frac12$, the same
inequality gives $f_{k+1}\le\bigl(1-\frac{1}{2(2q_k+1)}\bigr)f_k\le\frac34f_k$, so $q_{K+4}<\frac12\bigl(\frac34\bigr)^{4}<\frac{8}{49}$. By the
second inequality in \eqref{eq:pl-ts}, $q_{k+1}\le\frac74q_k^{3/2}$, so the numbers $v=\frac{49}{16}q_k$ satisfy
$v_{+}\le v^{3/2}$, and $v_{K+4}<\frac12$. By (B), $q_{K+4+j}\le\frac{16}{49}\cdot2^{-(3/2)^{j}}\le\frac{L\eps}{\mu}$ for
$j=\lceil\log_{3/2}\ell\rceil$. Hence $K+4+j\le\frac{8Lf_0}{\mu}+\log_{3/2}\ell+2$ if $K\ge1$ and at most $\log_{3/2}\ell+5$ if $K=0$.

In all four cases $f_N\le\eps$ for every $N$ not smaller than the stated bound, because $f_k$ is nonincreasing.
\end{proofof}

\begin{proofof}{Theorem~\ref{thm:floor-upper}}
Let $x\in\cL_0$, $f=f(x)$ and $\Delta_x=f-\fstar>0$ (if $\Delta_x=0$ there is nothing to prove). For $\delta\in(0,\Delta_x]$ let $z$ be
the point of Lemma~\ref{lem:curve} with $c=\fstar$, and let $g(t)=\sqrt{t^{2}-\fstar^{2}}$. Since
$g(f)^{2}-g(f-\delta)^{2}=\delta(2f-\delta)\le2f\delta$ and $g(f)^{2}=(f-\fstar)(f+\fstar)\ge\Delta_xf$,
\begin{equation}\label{eq:floor-dist}
 \norm{z-x}^{2}\le\frac{1}{\mu}\bigl(g(f)-g(f-\delta)\bigr)^{2}\le\frac{1}{\mu}\Bigl(\frac{2f\delta}{g(f)}\Bigr)^{2}\le\frac{4f}{\mu\Delta_x}\delta^{2}.
\end{equation}
Put $\nu=\frac{4Lf}{\mu\Delta_x}$, so that $L\norm{z-x}^{2}\le\nu\delta^{2}$.

\emph{Norm model.} By \eqref{eq:after-step}, \eqref{eq:lin-at-z} and \eqref{eq:floor-dist}, $f_{+}^{\mathrm n}\le f-\delta+\nu\delta^{2}$ for all
$\delta\in(0,\Delta_x]$. If $\frac{1}{2\nu}\le\Delta_x$, that is $\mu\le8Lf$, the choice $\delta=\frac{1}{2\nu}$ gives
$f_{+}^{\mathrm n}\le f-\frac{1}{4\nu}=f-\frac{\mu}{16Lf}\Delta_x$. Otherwise $\nu\Delta_x<\frac12$ and $\delta=\Delta_x$ gives
$f_{+}^{\mathrm n}-\fstar\le\nu\Delta_x^{2}<\frac12\Delta_x$. This is \eqref{eq:floor-norm}.

\emph{Three squares.} Let $\delta\in(0,\Delta_x]$ with $\nu\delta\le2$ and $s=\delta-\frac{\nu}{2}\delta^{2}\in[0,\delta]$. By \eqref{eq:lin-at-z} and
\eqref{eq:floor-dist}, $0\le\norm{\lin{x}{z}}\le f-\delta+\frac{\nu}{2}\delta^{2}=f-s$, and as in the proof of
Theorem~\ref{thm:pl-upper},
\begin{equation}\label{eq:floor-ts-model}
 f_{+}^{\mathrm t}\le\psit_{x,L}(z)\le\frac f2+\frac{(f-s)^{2}}{2f}+\frac{\nu}{2}\delta^{2}\le f-\delta+\Bigl(\nu+\frac{1}{2f}\Bigr)\delta^{2}.
\end{equation}
Let $\delta_{*}=\frac{1}{2\nu+1/f}=\frac{\mu\Delta_xf}{8Lf^{2}+\mu\Delta_x}$; then $\nu\delta_{*}\le\frac12$. If $\delta_{*}\le\Delta_x$, inequality
\eqref{eq:floor-ts-model} with $\delta=\delta_{*}$ gives
\[
 f-f_{+}^{\mathrm t}\ge\frac{\delta_{*}}{2}=\frac{\mu\Delta_xf}{2(8Lf^{2}+\mu\Delta_x)}\ge\frac{\mu\Delta_x}{2(8Lf+\mu)},
\]
where we used $\Delta_x\le f$. If $\delta_{*}>\Delta_x$, then $\mu\fstar>8Lf^{2}$, hence $\nu\Delta_x=\frac{4Lf}{\mu}<\frac{\fstar}{2f}\le\frac12$, and
\eqref{eq:floor-ts-model} with $\delta=\Delta_x$ gives
\[
 f-f_{+}^{\mathrm t}\ge\Delta_x\Bigl(1-\nu\Delta_x-\frac{\Delta_x}{2f}\Bigr)>\Delta_x\Bigl(1-\frac{\fstar}{2f}-\frac{f-\fstar}{2f}\Bigr)=\frac{\Delta_x}{2}\ge\frac{\mu\Delta_x}{2(8Lf+\mu)}.
\]
In both cases $f_{+}^{\mathrm t}-\fstar\le\bigl(1-\frac{\mu}{16Lf+2\mu}\bigr)\Delta_x$, which is \eqref{eq:floor-ts}.

\emph{Complexity.} Let $f_k=f(x_k)$ and $\Delta_k=f_k-\fstar$. Since
$\max\bigl\{\frac12,1-\frac{\mu}{16Lf_k}\bigr\}\le1-\frac{\mu}{16Lf_k+2\mu}$, both algorithms satisfy
\begin{equation}\label{eq:floor-contraction}
 \Delta_{k+1}\le\Bigl(1-\frac{\mu}{16Lf_k+2\mu}\Bigr)\Delta_k .
\end{equation}
Because $f_k\le f_0$, this gives $\Delta_N\le\bigl(1-\frac{1}{2+16Lf_0/\mu}\bigr)^{N}\Delta\le\exp\bigl(-\frac{N}{2+16Lf_0/\mu}\bigr)\Delta$, which is at
most $\eps$ for $N\ge\bigl(2+\frac{16Lf_0}{\mu}\bigr)\ln\frac{\Delta}{\eps}$.

For the second bound let $\phi=\max\bigl\{2\fstar,\frac{\mu}{L}\bigr\}$ and let $K$ be the number of indices with
$f_k\ge\phi$. For such $k$ we have $\Delta_k\ge\frac{f_k}{2}$ and $Lf_k\ge\mu$, so \eqref{eq:floor-contraction} gives
$f_k-f_{k+1}\ge\frac{\mu}{18Lf_k}\cdot\frac{f_k}{2}=\frac{\mu}{36L}$. Hence $\fstar\le f_K\le f_0-K\frac{\mu}{36L}$, that is
$K\le\frac{36L\Delta}{\mu}$. For $k\ge K$ we have $f_k<\phi$, so $16Lf_k+2\mu<\max\{32L\fstar,16\mu\}+2\mu\le32L\fstar+18\mu$ and
\eqref{eq:floor-contraction} gives $\Delta_{k+1}\le\bigl(1-\frac{1}{18+32L\fstar/\mu}\bigr)\Delta_k$. Moreover
$\Delta_K<\phi-\fstar\le\max\bigl\{\fstar,\frac{\mu}{L}\bigr\}$. Therefore $\Delta_N\le\eps$ as soon as
$N\ge\frac{36L\Delta}{\mu}+\bigl(18+\frac{32L\fstar}{\mu}\bigr)\lnp\frac{\max\{\fstar,\mu/L\}}{\eps}$.
\end{proofof}

\begin{proofof}{the statements of Remark~\ref{rem:adaptive}}
Let $M_k\le\bar L$ be the accepted parameter of iteration $k$. The acceptance tests give
$f(x_{k+1})\le\min_y\psin_{x_k,M_k}(y)$ for Algorithm~\ref{alg:norm} and $f(x_{k+1})\le\min_y\psit_{x_k,M_k}(y)$ for
Algorithm~\ref{alg:ts}. Lemma~\ref{lem:decrease} holds for every $\beta>0$, which gives \eqref{eq:stat-sum} with $\frac{M_k}{2}$
inside the sum. Since $M_k^2\le\bar L M_k$, this bounds $\sum_{k<N}M_k^2\norm{x_{k+1}-x_k}^2$ by $2\bar L\Delta$. For either model $\psi$, the accepted residual is at most $\min_y\psi_{x_k,M_k}(y)\le\min_y\psi_{x_k,\bar L}(y)$ because the model is nondecreasing in its parameter. Lemma~\ref{lem:decrease} at $\bar L$ therefore bounds the square of the corresponding fixed-parameter stationarity measure by $2\bar L(f(x_k)-f(x_{k+1}))$. Summation and Lemma~\ref{lem:measures} give the fixed-parameter and gradient estimates. For every $z$, by the first inequality in \eqref{eq:lin-at-z},
$\psin_{x_k,M_k}(z)\le f(z)+\frac{L+M_k}{2}\norm{z-x_k}^{2}$, and $\frac{L+M_k}{2}\le\bar L$ because $L\le\frac{\bar L}{2}$ and
$M_k\le\bar L$. Hence the proofs of
Theorems~\ref{thm:pl-upper} and \ref{thm:floor-upper} based on Lemma~\ref{lem:curve} go through with $\bar L$ in place of
$L$, as do the proofs under Assumption~\ref{ass:ND}, where the model values at the comparison points are
nondecreasing in the parameter. The only step that uses more than the acceptance test is the local
estimate for Algorithm~\ref{alg:ts}, where the residual at the new point is bounded by the norm model.
Under Assumption~\ref{ass:ND} this bound holds for every step $h=-J^{\T}(JJ^{\T}+M_kfI)^{-1}F$ with the true constant:
$f_{+}\le\norm{\lin{x}{x+h}}+\frac{L}{2}\norm{h}^{2}\le\frac{M_kf^{2}}{\mu}+\frac{Lf^{2}}{2\mu}\le\frac{3\bar L}{2\mu}f^{2}$. Under
Assumption~\ref{ass:PL} alone, the local estimate in \eqref{eq:pl-ts} is obtained with $\bar L$ in place of $L$ if the
acceptance test of Algorithm~\ref{alg:ts} is replaced by the stronger test
$\norm{F(x_k+h)}\le\norm{r_k+J_kh}+\frac{M}{2}\norm{h}^{2}$, which is also passed for all $M\ge L$ and for which the argument of
Theorem~\ref{thm:pl-upper} applies verbatim.
\end{proofof}

\section{Proofs for Section~\ref{sec:lower}}
\label{app:lower}

\begin{proofof}{Lemma~\ref{lem:one-coordinate}}
For $m=1$ the set in \eqref{eq:span} is $\mathcal{S}_k=\spn\{\nabla g(x_i):0\le i\le k-1\}$, since $x_0=0$. We prove by
induction that $\mathcal{S}_k\subset\E_k$ and $x_k\in\E_k$ for $0\le k\le T$, where $\mathcal{S}_0=\{0\}$. For $k=0$ this is true.
Let $1\le k\le T$ and suppose that $x_i\in\E_i$ for all $i\le k-1$. By \eqref{eq:zero-chain}, $\nabla g(x_i)\in\E_{i+1}\subset\E_k$ for
these $i$, hence $\mathcal{S}_k\subset\E_k$, and $x_k\in\mathcal{S}_k\subset\E_k$. All residual evaluations made before the $(k+1)$-th
oracle call are at points of $\mathcal{S}_k$ by Definition~\ref{def:gn}. Taking $k=T-1$ gives the last statement.
\end{proofof}

\subsection{Properties of the chains}

We first list the properties of the scalar blocks; all of them are read off from the definitions.
\begin{itemize}[leftmargin=1.5em,itemsep=1pt]
\item $0\le\Phi\le3$, $\Phi(0)=\frac32$, $\Phi(t)=3$ for $t\ge2$; $\Phi'(t)=\min\{1,\max\{0,2-|t|\}\}\in[0,1]$ is even and
$1$-Lipschitz, and $\Phi'(t)=1$ for $|t|\le1$.
\item $0\le\Psi\le1$, $\Psi(t)=0$ for $t\le0$, $\Psi(t)=1$ for $t\ge1$; $0\le\Psi'(t)\le\min\{2,4t_{+}\}$, and $\Psi'$ is $4$-Lipschitz.
\item $s\ge0$, $s(1)=\frac12$; $s'(t)=\min\{1,t_{+}\}\in[0,1]$ is $1$-Lipschitz.
\item $a(0)=0$; $a'(t)=\min\{|t|,1\}\in[0,1]$; $a$ and $a'$ are $1$-Lipschitz.
\end{itemize}
Let $B(u,v)=\Psi'(u)\Phi(v)+\Psi'(-u)\Phi(-v)\ge0$. Since $\Psi(t)+\Psi(-t)=\Psi(|t|)$ and $\Phi'$ is even,
differentiation of \eqref{eq:chain} and \eqref{eq:elbow} gives, with $x_0=1$,
\begin{align}
 &\partial_jc_T(x)=-\Phi'(x_j)\Psi(|x_{j-1}|)-B(x_j,x_{j+1})\ \ (j<T),\quad
 \partial_Tc_T(x)=-\Phi'(x_T)\Psi(|x_{T-1}|),\label{eq:chain-grad}\\
 &\partial_u\lambda(u,v)=-2\,\sigma\,a'(u),\qquad \partial_v\lambda(u,v)=-2(1-\sigma),\qquad \sigma=s'\bigl(v+1-a(u)\bigr),\label{eq:elbow-grad}
\end{align}
where $\sigma\in[0,1]$, and the partial derivatives of $e_T$ are $\partial_je_T=\partial_jc_{T-1}$ for $j\le T-2$,
\[
 \partial_{T-1}e_T=\partial_{T-1}c_{T-1}+\partial_u\lambda(x_{T-1},x_T),\qquad \partial_Te_T=\partial_v\lambda(x_{T-1},x_T).
\]

\begin{proofof}{Lemma~\ref{lem:chain}}
\emph{(a), zero-chain property.} All blocks are continuously differentiable, hence so are $c_T$ and $e_T$. Let
$x\in\E_j$ and $i\ge j+2$. Then $x_{i-1}=x_i=0$, so $\Psi(|x_{i-1}|)=0$ and $B(x_i,x_{i+1})=B(0,x_{i+1})=0$ because
$\Psi'(0)=0$; by \eqref{eq:chain-grad}, $\partial_ic_T(x)=0$. Thus $\nabla c_T(x)\in\E_{j+1}$. For $e_T$ and $j\le T-2$ the same
argument gives $\partial_ie_T(x)=0$ for $j+2\le i\le T-2$; moreover $x_{T-1}=x_T=0$, so $\sigma=s'(1)=1$ and
$a'(0)=0$ in \eqref{eq:elbow-grad}, which gives $\partial_u\lambda=\partial_v\lambda=0$, and $\partial_{T-1}c_{T-1}(x)=0$ if $j\le T-3$ by the
first part. Hence $\nabla e_T(x)\in\E_{j+1}$.

\emph{(a), Lipschitz constant.} For bounded Lipschitz functions,
$|p(t)q(w)-p(t')q(w')|\le\sup|q|\,|p(t)-p(t')|+\sup|p|\,|q(w)-q(w')|$. Hence
\[
 \bigl|\Phi'(t)\Psi(|w|)-\Phi'(t')\Psi(|w'|)\bigr|\le|t-t'|+2|w-w'| .
\]
For $u\ge0$, $B(u,v)=\Psi'(u)\Phi(v)$, and for $u\le0$, $B(u,v)=\Psi'(-u)\Phi(-v)$. Therefore
$|B(u,v)-B(u,v')|\le2|v-v'|$; $|B(u,v)-B(u',v)|\le12|u-u'|$ if $u$ and $u'$ have the same sign; and if
$u<0<u'$, then $|B(u,v)-B(u',v)|\le B(u,v)+B(u',v)\le12|u|+12|u'|=12|u-u'|$, because $\Psi'(t)\le4t_{+}$ and $\Phi\le3$.
With \eqref{eq:chain-grad} this gives for $c_T$
\[
 |\partial_jc_T(x)-\partial_jc_T(x')|\le2|x_{j-1}-x'_{j-1}|+13|x_j-x'_j|+2|x_{j+1}-x'_{j+1}|,
\]
where the terms with indices $0$ and $T+1$ are absent. From \eqref{eq:elbow-grad}, using that $s'$, $a$ and $a'$ are
$1$-Lipschitz and that $s'$ and $a'$ take values in $[0,1]$,
\begin{align*}
 |\partial_u\lambda(u,v)-\partial_u\lambda(u',v')|&\le2\bigl(|v-v'|+|a(u)-a(u')|\bigr)+2|a'(u)-a'(u')|\\
 &\le4|u-u'|+2|v-v'|,\\
 |\partial_v\lambda(u,v)-\partial_v\lambda(u',v')|&\le2|u-u'|+2|v-v'| .
\end{align*}
Consequently, for $g=c_T$ and for $g=e_T$ there is a symmetric tridiagonal matrix $W$ with nonnegative
entries such that $|\partial_jg(x)-\partial_jg(x')|\le\sum_iW_{ji}|x_i-x'_i|$ for all $j$: its off-diagonal entries equal
$2$, and its diagonal entries are $13$, except that for $e_T$ the last two diagonal entries are $1+4=5$ and $2$.
All row sums of $W$ are at most $17$, hence $\norm{W}\le17$ and
$\norm{\nabla g(x)-\nabla g(x')}\le\norm{W}\norm{x-x'}\le17\norm{x-x'}$.

\emph{(b).} In each term of \eqref{eq:chain} at most one of $\Psi(x_{i-1})$, $\Psi(-x_{i-1})$ is nonzero, and
$0\le\Psi\Phi\le3$, so each term lies in $[-3,3]$. At $x=0$ only the first bracket is nonzero and equals
$\Psi(1)\Phi(0)=\frac32$. At $x=(2,\dots,2)$ every bracket equals $3$. The minus sign in front of
the sum gives $c_T(0)=-\frac32$ and $c_T(2,\ldots,2)=-3T$.

\emph{(c).} Let $j$ be the smallest index with $|x_j|\le1$. Then $\Psi(|x_{j-1}|)=1$, because either $j=1$ and
$x_0=1$, or $|x_{j-1}|>1$. Since $\Phi'(x_j)=1$ and $B\ge0$, \eqref{eq:chain-grad} gives $\partial_jc_T(x)\le-1$, hence
$\norm{\nabla c_T(x)}\ge1$. A point of $\E_{T-1}$ has $x_T=0$.

\emph{(d).} Let $u=x_{T-1}$ and $v=x_T$. If $|x_j|\le1$ for some $j\le T-2$, then for the smallest such $j$ the
argument of (c) applied to $c_{T-1}$ gives $\partial_je_T(x)=\partial_jc_{T-1}(x)\le-1$. Otherwise $\Psi(|x_{T-2}|)=1$ (for
$T=2$ this is $\Psi(|x_0|)=1$), and by \eqref{eq:chain-grad} and \eqref{eq:elbow-grad}
\[
 \partial_{T-1}e_T(x)=-\Phi'(u)-2\sigma a'(u),\qquad \partial_Te_T(x)=-2(1-\sigma).
\]
If $|u|\le1$, then $\Phi'(u)=1$ and $\partial_{T-1}e_T(x)\le-1$. If $|u|>1$, then $a'(u)=1$, so
$|\partial_{T-1}e_T(x)|+|\partial_Te_T(x)|\ge2\sigma+2(1-\sigma)=2$ and $\norm{\nabla e_T(x)}\ge\sqrt2$. In all cases
$\norm{\nabla e_T(x)}\ge1$.

\emph{(e).} By (b), $e_T(0)=c_{T-1}(0)+\lambda(0,0)=-\frac32-2\bigl(1-s(1)\bigr)=-\frac52$. If $x_T=0$, then
$\lambda(x_{T-1},0)=-2\bigl(1-s(1-a(x_{T-1}))\bigr)\ge-2$ because $s\ge0$, and $c_{T-1}\ge-3(T-1)$ by (b); hence
$e_T(x)\ge-3T+1$.
\end{proofof}

\subsection{Stationarity}

\begin{lemma}[One equation with a positive left-hand side]\label{lem:scalar-steps}
Let $m=1$, let $F:\R^{n}\to\R$ be nonnegative with $L$-Lipschitz gradient, and let $g=\nabla F(x)\ne0$. Then
$F(x)\ge\frac{\norm{g}^{2}}{2L}$, and
\[
 \Tt_{L}(x)-x=-\frac{F(x)}{\norm{g}^{2}+LF(x)}\,g,\qquad \Tn_{L}(x)-x=-\min\Bigl\{\frac1L,\frac{F(x)}{\norm{g}^{2}}\Bigr\}\,g,
\]
so that $\hG_{L}(x)\ge\frac13\norm{g}$ and $\cG_{L}(x)\ge\frac12\norm{g}$.
\end{lemma}

\begin{proof}
By Lemma~\ref{lem:major} with $m=1$, $0\le F\bigl(x-\frac1Lg\bigr)\le F(x)-\frac1L\norm{g}^{2}+\frac{1}{2L}\norm{g}^{2}$, which is the
first claim; in particular $F(x)>0$ and $f=F$ near $x$. The formula for $\Tt_{L}$ is \eqref{eq:ts-step} with
$J=g^{\T}$. By Lemma~\ref{lem:range} the norm-model step is $-\tau g$, where $\tau$ minimizes the convex function
$\varphi(\tau)=\bigl|F(x)-\tau\norm{g}^{2}\bigr|+\frac{L}{2}\tau^{2}\norm{g}^{2}$. For $\tau<\frac{F(x)}{\norm{g}^{2}}$ its derivative is
$(L\tau-1)\norm{g}^{2}$ and for $\tau>\frac{F(x)}{\norm{g}^{2}}$ it is positive, so the minimizer is
$\min\bigl\{\frac1L,\frac{F(x)}{\norm{g}^{2}}\bigr\}\ge\frac{1}{2L}$. Finally,
$\hG_{L}(x)=\frac{LF(x)}{\norm{g}^{2}+LF(x)}\norm{g}\ge\frac{1/2}{1+1/2}\norm{g}$, because $t\mapsto\frac{t}{\norm{g}^{2}+t}$ is increasing
and $LF(x)\ge\frac12\norm{g}^{2}$, and $\cG_{L}(x)=L\min\bigl\{\frac1L,\frac{F(x)}{\norm{g}^{2}}\bigr\}\norm{g}\ge\frac12\norm{g}$.
\end{proof}

\begin{proofof}{Theorem~\ref{thm:stat-lower}}
Let $A=\frac{272\eps^{2}}{L}$, $B=\frac{68\eps}{L}$ and, for $x\in\R^{T}$,
\[
 F_1(x)=A\Bigl(c_T\Bigl(\frac{x}{B}\Bigr)+3T\Bigr)+\fstar .
\]
By Lemma~\ref{lem:chain}(b), $F_1\ge\fstar\ge0$ with equality at $x=B(2,\dots,2)$, and
$F_1(0)-\fstar=A\bigl(3T-\frac32\bigr)=\frac{816\eps^{2}}{L}\bigl(T-\frac12\bigr)\le\Delta$ by the choice of $T$. The gradient
$\nabla F_1(x)=\frac{A}{B}\nabla c_T\bigl(\frac xB\bigr)=4\eps\,\nabla c_T\bigl(\frac xB\bigr)$ is Lipschitz with constant $\frac{17A}{B^{2}}=L$ by
Lemma~\ref{lem:chain}(a), and $F_1$ is a zero-chain. For $n\ge T$ and $m\ge1$ define
$F(x)=\bigl(F_1(x_1,\dots,x_T),0,\dots,0\bigr)\in\R^{m}$. Then $f=F_1$, Assumption~\ref{ass:L} holds, $\inf f=\fstar$, and both
models of $F$ at any point coincide with those of the single equation $F_1$. The set $\mathcal{S}_k$ is spanned
by the gradients of $F_1$ at the previous oracle points, so Lemma~\ref{lem:one-coordinate} applies: every
$x\in\mathcal{S}_{T-1}$ has $x_T=0$ and vanishing coordinates beyond $T$. For such $x$, Lemma~\ref{lem:chain}(c) gives
$\norm{\nabla f(x)}=4\eps\norm{\nabla c_T(x/B)}\ge4\eps$, and Lemma~\ref{lem:scalar-steps} gives $\hG_{L}(x)\ge\frac43\eps$ and
$\cG_{L}(x)\ge2\eps$. A point at which one of the three measures is at most $\eps$ therefore does not belong to
$\mathcal{S}_{T-1}$, and the complexity of the method is at least $T$.
\end{proofof}

\subsection{Nondegenerate systems}

\begin{proofof}{Theorem~\ref{thm:nd-lower}}
Let $A=\frac{17\mu}{L}$, $B=\frac{17\sqrt\mu}{L}$ and $C=f_0-A\bigl(3T-\frac52\bigr)$. Since $3A=\frac{51\mu}{L}$, the choice of $T$
gives $C\ge0$, and $f_0\ge\frac{60\mu}{L}$ gives $T\ge2$. For $x\in\R^{T}$ let
\[
 F_1(x)=A\Bigl(e_T\Bigl(\frac{x}{B}\Bigr)+3T\Bigr)+C .
\]
By Lemma~\ref{lem:chain}: $F_1$ is a zero-chain; $\nabla F_1(x)=\frac AB\nabla e_T\bigl(\frac xB\bigr)=\sqrt\mu\,\nabla e_T\bigl(\frac xB\bigr)$ has norm at
least $\sqrt\mu$ for all $x$ and is Lipschitz with constant $\frac{17A}{B^{2}}=L$; $F_1(0)=A\bigl(3T-\frac52\bigr)+C=f_0$; and
$F_1(x)\ge A+C\ge\frac{17\mu}{L}$ whenever $x_T=0$.

For $m\ge1$ and $n\ge T+m-1$ write $x=(x',w,x'')$ with $x'\in\R^{T}$, $w\in\R^{m-1}$, and define
\[
 F(x)=\bigl(F_1(x'),\ \sqrt\mu\,w\bigr)\in\R^{m}.
\]
Its Jacobian has the rows $(\nabla F_1(x')^{\T},0,0)$ and $(0,\sqrt\mu\,I_{m-1},0)$. Therefore
$F'(x)F'(x)^{\T}=\mathrm{diag}\bigl(\norm{\nabla F_1(x')}^{2},\mu I_{m-1}\bigr)\succeq\mu I_m$ for all $x$, and
$\norm{F'(x)-F'(y)}=\norm{\nabla F_1(x')-\nabla F_1(y')}\le L\norm{x-y}$. This is (i); solvability follows from
Lemma~\ref{lem:curve}. Further $f(0)=|F_1(0)|=f_0$, which is (ii).

For (iii), the vectors $F'(x)^{\T}u$ have the $x'$-component $u_1\nabla F_1(x')$. Hence the projection of
$\mathcal{S}_k$ onto the first $T$ coordinates is contained in the span of the gradients of the zero-chain $F_1$ at
the $x'$-components of the previous oracle points, and the induction of Lemma~\ref{lem:one-coordinate} shows that
every $x\in\mathcal{S}_{T-1}$ has $x'_T=0$. For such $x$, $f(x)=\bigl(F_1(x')^{2}+\mu\norm{w}^{2}\bigr)^{1/2}\ge F_1(x')\ge\frac{17\mu}{L}$.
Finally $T=\bigl\lfloor\frac{Lf_0}{51\mu}+\frac56\bigr\rfloor\ge\bigl\lfloor\frac{Lf_0}{51\mu}\bigr\rfloor$.
\end{proofof}

\subsection{Positive floor}

\begin{proofof}{Proposition~\ref{prop:floor-lower}}
(a) Let $F_1:\R^{T}\to\R$ be the function from the proof of Theorem~\ref{thm:nd-lower} with $f_0$ replaced by
$\sqrt{f_0^{2}-\fstar^{2}}$, and let $F(x)=(F_1(x),\fstar)\in\R^{2}$. Then $f=\sqrt{F_1^{2}+\fstar^{2}}$, $f(0)=f_0$, and
$\inf f=\fstar$ because $F_1$ has a root. The Jacobian of $F$ has the rows $\nabla F_1(x)^{\T}$ and $0$, so it is
$L$-Lipschitz and
\[
 \norm{F'(x)^{\T}F(x)}^{2}=F_1(x)^{2}\norm{\nabla F_1(x)}^{2}\ge\mu F_1(x)^{2}=\mu\bigl(f(x)^{2}-\fstar^{2}\bigr)
\]
for all $x$. The set $\mathcal{S}_k$ is spanned by gradients of $F_1$, so every $x\in\mathcal{S}_{T-1}$ has $x_T=0$ and
$F_1(x)\ge\frac{17\mu}{L}$, that is $f(x)\ge\sqrt{\fstar^{2}+(17\mu/L)^{2}}$.

(b) Since $g\ge0$, $f=g+\fstar$, $\inf f=\fstar$ and $F'(x)=\nabla g(x)^{\T}$ is $L$-Lipschitz. Further,
\[
 \norm{F'(x)^{\T}F(x)}^{2}=(g+\fstar)^{2}\norm{\nabla g}^{2}\ge2\mu_g\,g\,(g+\fstar)^{2}\ge\mu_g\fstar\,g\,(g+2\fstar)=\mu_g\fstar\bigl(f^{2}-\fstar^{2}\bigr),
\]
where we used $2(g+\fstar)^{2}\ge2\fstar(g+\fstar)\ge\fstar(g+2\fstar)$. The oracle $\cO(x)=(g(x)+\fstar,\nabla g(x)^{\T})$ carries the
same information as the first-order oracle of $g$, and \eqref{eq:span} is the span condition for $g$. The
accuracy criterion $f(x)-\fstar\le\eps$ is $g(x)\le\eps$.

For the explicit bound in (b), fix $k\ge1$, let $n=2k$, and use the functions $\Psi,\Phi$ from
Section~\ref{sec:lower}. Put $\eta=\Phi/3$, $u_0=1$, $u_i=x_i/q^i$ and $w_i=q^{2i}$ for $1\le i\le n$,
where $0<q<1$. Consider
\[
 H(x)=\sum_{i=1}^{n}w_i\bigl(\tfrac12(u_i^-)^2+1-\Psi(u_{i-1})\eta(u_i)\bigr),
 \qquad u^- = \max\{-u,0\}.
\]
All terms are nonnegative and they vanish together at $x_i=2q^i$. The gradient has components
\[
 -\partial_i H/q^i=u_i^-+\Psi(u_{i-1})\eta'(u_i)+q^2\Psi'(u_i)\eta(u_{i+1}),
\]
with the last term omitted for $i=n$. The three summands are nonnegative. At $x\in\E_j$, the
components with $i>j+1$ vanish. The block bounds above give
$|\partial_i H(x)-\partial_i H(y)|\le2|x_{i-1}-y_{i-1}|+13|x_i-y_i|+2|x_{i+1}-y_{i+1}|$,
with missing endpoint terms omitted. Indeed the first two summands of $-\partial_i H/q^i$
change by at most $2|\Delta u_{i-1}|+2|\Delta u_i|$, and the last by at most
$q^2(4|\Delta u_i|+2|\Delta u_{i+1}|)$. As for \eqref{eq:chain-grad}, this gives a
$17$-Lipschitz gradient.

To verify the PL inequality, let $j$ be the first index with $u_j<1$, taking $j=n+1$ if there is
none. For $i<j$, $\Psi(u_{i-1})=1$ and $1-\eta(u_i)\le2\eta'(u_i)^2$.
The latter inequality follows from the formula for $\Phi'$ on $[1,2]$ and from $\eta=1$ on $[2,\infty)$.
Each such term in $H$ is at most $2(\partial_i H)^2$. For $i\ge j$, the $i$-th term is bounded by
$2(\partial_i H)^2+w_i$. If $j\le n$, the preceding gate is open and $u_j^-+\eta'(u_j)\ge1/3$,
so $(\partial_j H)^2\ge w_j/9$. Since $(1-q^2)\sum_{i=j}^n w_i\le w_j$, summation gives
$(1-q^2)H(x)\le12\norm{\nabla H(x)}^2$, also for $j=n+1$.

For $x\in\E_k$ each of the last $k$ blocks in parentheses is at least $1/2$, since $\eta(0)=1/2$.
Also $0<H(0)\le\sum_{i=1}^{2k}w_i$. The last $k$ weights sum to $q^{2k}$ times the sum of the first $k$,
hence $H(x)\ge q^{2k}H(0)/4$. Put $q^2=1-408\mu_g/L$, $A=\Delta/H(0)$,
$b=\sqrt{L/(17A)}$, and $g(x)=A H(bx)$. Then $g(0)=\Delta$, $\nabla g$ is $L$-Lipschitz and
$\norm{\nabla g}^2\ge2\mu_g g$. Since $408\mu_g/L\le1/2$, the inequality
$\ln(1-s)\ge-2s$ for $0\le s\le1/2$ gives $q^{2k}\Delta\ge8\eps$ in the stated range of $k$.
The gradient span after $k$ calls lies in $\E_k$, where $g\ge2\eps$. The shift $F=g+\fstar$
gives the asserted residual.
\end{proofof}

\section{Proofs for Section~\ref{sec:convex}}
\label{app:convex}

\subsection{Accelerated method}

We use the following property of prox-linear steps. Let $m$ be a convex function, $\alpha>0$, and
$u_{+}=\argmin_u\{\alpha m(u)+\frac12\norm{u-v}^{2}\}$. The function under the minimum is $1$-strongly convex, hence
for every $u$
\begin{equation}\label{eq:three-point}
 \alpha m(u_{+})+\frac12\norm{u_{+}-v}^{2}+\frac12\norm{u-u_{+}}^{2}\le\alpha m(u)+\frac12\norm{u-v}^{2}.
\end{equation}

\begin{proofof}{Theorem~\ref{thm:agn}}
Fix $k\ge0$ and write $\alpha=\alpha_{k+1}$, $y=y_{k+1}$, $m=m_{y_{k+1}}$. By the definitions of $y_{k+1}$ and $x_{k+1}$,
\[
 x_{k+1}-y_{k+1}=\frac{\alpha}{A_{k+1}}(u_{k+1}-u_k),\qquad x_{k+1}=\frac{A_k}{A_{k+1}}x_k+\frac{\alpha}{A_{k+1}}u_{k+1}.
\]
By the upper bound in \eqref{eq:model}, the convexity of $m$, and $L\alpha^{2}=A_{k+1}$,
\begin{align*}
 A_{k+1}f(x_{k+1})&\le A_{k+1}m(x_{k+1})+\frac{LA_{k+1}}{2}\norm{x_{k+1}-y_{k+1}}^{2}\\
 &\le A_km(x_k)+\alpha m(u_{k+1})+\frac{L\alpha^{2}}{2A_{k+1}}\norm{u_{k+1}-u_k}^{2}\\
 &=A_km(x_k)+\alpha m(u_{k+1})+\frac12\norm{u_{k+1}-u_k}^{2}.
\end{align*}
By Assumption~\ref{ass:C}, $m(x_k)\le f(x_k)$, and by \eqref{eq:three-point} with $v=u_k$ and Assumption~\ref{ass:C}
again, for every $u$,
\[
 \alpha m(u_{k+1})+\frac12\norm{u_{k+1}-u_k}^{2}\le\alpha f(u)+\frac12\norm{u-u_k}^{2}-\frac12\norm{u-u_{k+1}}^{2}.
\]
Hence $A_{k+1}f(x_{k+1})\le A_kf(x_k)+\alpha_{k+1}f(u)+\frac12\norm{u-u_k}^{2}-\frac12\norm{u-u_{k+1}}^{2}$. Summing over
$k=0,\dots,N-1$ with $A_0=0$, $\sum_{k}\alpha_{k+1}=A_N$ and $u_0=x_0$ gives
\[
 A_N\bigl(f(x_N)-f(u)\bigr)\le\frac12\norm{u-x_0}^{2}-\frac12\norm{u-u_N}^{2}.
\]
Taking for $u$ the point of $\Xstar$ nearest to $x_0$ yields the first inequality in \eqref{eq:agn-rate}. Since
$L\alpha_{k+1}^{2}=A_{k+1}$,
\[
 \sqrt{A_{k+1}}-\sqrt{A_k}=\frac{\alpha_{k+1}}{\sqrt{A_{k+1}}+\sqrt{A_k}}\ge\frac{\alpha_{k+1}}{2\sqrt{A_{k+1}}}=\frac{1}{2\sqrt L},
\]
and $A_1=\alpha_1=\frac1L$, so $\sqrt{A_N}\ge\frac{N+1}{2\sqrt L}$, which is the second inequality.

For the method $x_{k+1}=P_{L}(x_k,x_k)$, the upper bound in \eqref{eq:model}, inequality \eqref{eq:three-point} with
$\alpha=\frac1L$, $m=m_{x_k}$, $v=x_k$, and Assumption~\ref{ass:C} give, for every $u$,
\begin{equation}\label{eq:pl-step-convex}
 f(x_{k+1})\le m_{x_k}(x_{k+1})+\frac{L}{2}\norm{x_{k+1}-x_k}^{2}\le f(u)+\frac{L}{2}\norm{u-x_k}^{2}-\frac{L}{2}\norm{u-x_{k+1}}^{2}.
\end{equation}
With $u=x_k$ this shows that $f(x_k)$ is nonincreasing; with $u=x_{*}\in\Xstar$ nearest to $x_0$ and summation over
$k<N$ it gives $N\bigl(f(x_N)-\fstar\bigr)\le\sum_{k<N}\bigl(f(x_{k+1})-\fstar\bigr)\le\frac{L}{2}R^{2}$.
\end{proofof}

\begin{proofof}{the statements of Remark~\ref{rem:agn-adaptive}}
The proof above used the constant $L$ of iteration $k$ only in its first inequality and in the identity
$L\alpha_{k+1}^{2}=A_{k+1}$. If the iteration is performed with a constant $L_{k+1}$ for which
$f(x_{k+1})\le m_{y_{k+1}}(x_{k+1})+\frac{L_{k+1}}{2}\norm{x_{k+1}-y_{k+1}}^{2}$ and $L_{k+1}\alpha_{k+1}^{2}=A_{k+1}$, the same chain of
inequalities holds. By \eqref{eq:two-sided} the test is passed whenever $L_{k+1}\ge L$, so the argument of
Lemma~\ref{lem:backtracking} bounds the accepted constants by $\bar L=\max\{L_0,2L\}$ and the number of trials. Finally
$\sqrt{A_{k+1}}-\sqrt{A_k}\ge\frac{1}{2\sqrt{L_{k+1}}}\ge\frac{1}{2\sqrt{\bar L}}$ and $A_1=\frac{1}{L_1}\ge\frac{1}{\bar L}$.
\end{proofof}

\begin{proofof}{Proposition~\ref{prop:inexact-model}}
With the inexact model, the first inequality of the proof of Theorem~\ref{thm:agn} holds with the additional
term $A_{k+1}\delta$ on the right, and the two uses of Assumption~\ref{ass:C} become $m(x_k)\le f(x_k)+\delta$ and
$m(u)\le f(u)+\delta$. Thus
\[
 A_{k+1}f(x_{k+1})\le A_kf(x_k)+\alpha_{k+1}f(u)+\frac12\norm{u-u_k}^{2}-\frac12\norm{u-u_{k+1}}^{2}+2A_{k+1}\delta ,
\]
and summation gives $A_N(f(x_N)-\fstar)\le\frac{R^{2}}{2}+2\delta\sum_{k=1}^{N}A_k\le\frac{R^{2}}{2}+2N\delta A_N$.
\end{proofof}

\subsection{Sharp problems}

\begin{lemma}[Slater point implies sharpness]\label{lem:slater}
Let $F_1,\dots,F_m$ be convex, let $F_i(\bar x)\le-\eta<0$ for all $i$, and let $f(x)=h(F(x))$ with $h(u)=\max_i(u_i)_{+}$ or
$h(u)=\norm{u_{+}}$. Then $\fstar=0$ and $f(x)\ge\frac{\eta}{\norm{x-\bar x}}\dist(x,\Xstar)$ for every $x\notin\Xstar$.
\end{lemma}

\begin{proof}
Here $\Xstar=\{x:F_i(x)\le0\ \forall i\}\ni\bar x$. Let $x\notin\Xstar$, $v=\max_iF_i(x)>0$ and $t=\frac{\eta}{\eta+v}$. By convexity,
$F_i(\bar x+t(x-\bar x))\le-(1-t)\eta+tv=0$ for all $i$, so this point is in $\Xstar$ and
$\dist(x,\Xstar)\le(1-t)\norm{x-\bar x}=\frac{v}{\eta+v}\norm{x-\bar x}\le\frac{v}{\eta}\norm{x-\bar x}$. Both merit functions satisfy $f(x)\ge v$.
\end{proof}

\begin{proofof}{Theorem~\ref{thm:restart}}
(i) Let $x=x_k\in\cL_0$, $\delta=\delta_k>0$, and let $\pi$ be the point of $\Xstar$ nearest to $x$; by
Assumption~\ref{ass:sharp}, $\norm{\pi-x}\le\frac{\delta}{\gamma}$. For $t\in[0,1]$ take $u=x+t(\pi-x)$ in \eqref{eq:pl-step-convex} and
use the convexity of $f$:
\[
 \delta_{k+1}\le(1-t)\delta+\frac{L}{2}t^{2}\norm{\pi-x}^{2}\le(1-t)\delta+\frac{L\delta^{2}}{2\gamma^{2}}t^{2}.
\]
If $\delta\ge\frac{\gamma^{2}}{L}$, the choice $t=\frac{\gamma^{2}}{L\delta}$ gives $\delta_{k+1}\le\delta-\frac{\gamma^{2}}{2L}$; otherwise $t=1$ gives
$\delta_{k+1}\le\frac{L}{2\gamma^{2}}\delta^{2}$. The iterates stay in $\cL_0$ because $f(x_k)$ is nonincreasing. The count of
iterations repeats the first case of the proof of Corollary~\ref{cor:pl-complexity} with $\gamma^{2}$ in place of $\mu$.

(ii) Let $q_s=\frac{L\delta_s}{\gamma^{2}}$. By the stopping rule of a stage, $\delta_{s+1}\le\frac12\delta_s$, so $z_s\in\cL_0$ and
$q_s\le2^{-s}q_0$. By Assumption~\ref{ass:sharp}, $R_s=\dist(z_s,\Xstar)\le\frac{\delta_s}{\gamma}$, and by Theorem~\ref{thm:agn} the
$k$-th point of stage $s$ satisfies
\[
 f(x_k)-\fstar\le\frac{2LR_s^{2}}{(k+1)^{2}}\le\frac{2q_s}{(k+1)^{2}}\,\delta_s .
\]
The right-hand side is at most $\frac12\delta_s$ when $k+1\ge2\sqrt{q_s}$. Hence stage $s$ ends after at most
$N_s=\max\{1,\lceil2\sqrt{q_s}-1\rceil\}$ iterations, each of which makes one oracle call. If $q_s>\frac14$, then
$N_s<2\sqrt{q_s}$; the total length of these stages is less than
\[
 \sum_{s\ge0}2\sqrt{2^{-s}q_0}=\frac{2}{1-2^{-1/2}}\sqrt{q_0}=\bigl(4+2\sqrt2\bigr)\sqrt{q_0}.
\]
If $q_s\le\frac14$, the stage is a single iteration and the displayed estimate with $k=1$ gives
$\delta_{s+1}\le\frac{q_s}{2}\delta_s$, that is $q_{s+1}\le\frac12q_s^{2}$. The numbers $v=\frac{q_s}{2}\le\frac18$ then satisfy $v_{+}\le v^{2}$,
so after $j$ such stages $q\le2\cdot8^{-2^{j}}$. With $\ell=\log_{2}\frac{\gamma^{2}}{L\eps}\ge1$, this is at most
$\frac{L\eps}{\gamma^{2}}=2^{-\ell}$ as soon as $3\cdot2^{j}\ge1+\ell$, in particular for $j=\lceil\log_{2}\ell\rceil\le\log_{2}\ell+1$. Adding the
two counts gives the bound.
\end{proofof}

\subsection{The Chebyshev instance}

Let $T_k$ denote the Chebyshev polynomial of the first kind of degree $k$; it satisfies
$T_k(\cos\vartheta)=\cos(k\vartheta)$ and $T_k(\cosh\vartheta)=\cosh(k\vartheta)$ for all real $\vartheta$.

\begin{lemma}[Chebyshev instance]\label{lem:chebyshev}
Let $0<a<b$, $\kappa=\frac ba$, $k\ge1$, and
\[
 \lambda_i=\frac{a+b}{2}-\frac{b-a}{2}\cos\frac{i\pi}{k},\qquad w_i=\frac{1}{\lambda_i\prod_{j\ne i}|\lambda_i-\lambda_j|},\qquad i=0,\dots,k .
\]
Let $D=\mathrm{diag}(\lambda_0,\dots,\lambda_k)$, let $\sigma>0$, let $\bar x\in\R^{k+1}$ have the coordinates
$\bar x_i=\sqrt{2\sigma w_i/\lambda_i}$, and let $q(x)=\frac12\ip{D(x-\bar x)}{x-\bar x}$. Then for every polynomial $p$ of degree at
most $k$ with $p(0)=1$,
\begin{equation}\label{eq:cheb}
 q\bigl(\bar x-p(D)\bar x\bigr)=\sigma\sum_{i=0}^{k}w_ip(\lambda_i)^{2}\ \ge\ \frac{q(0)}{T_k\bigl(\frac{\kappa+1}{\kappa-1}\bigr)^{2}},
\end{equation}
with equality for $p(\lambda)=T_k\bigl(\frac{b+a-2\lambda}{b-a}\bigr)/T_k\bigl(\frac{b+a}{b-a}\bigr)$. Consequently
$q(x)\ge q(0)\,T_k\bigl(\frac{\kappa+1}{\kappa-1}\bigr)^{-2}$ for every $x\in\spn\{D\bar x,D^{2}\bar x,\dots,D^{k}\bar x\}$. If $\kappa\ge4$ and
$k\le\frac12\sqrt\kappa$, then $T_k\bigl(\frac{\kappa+1}{\kappa-1}\bigr)\le\frac53$.
\end{lemma}

\begin{proof}
The equality in \eqref{eq:cheb} is the definition of $\bar x$: $q(\bar x-p(D)\bar x)=\frac12\sum_i\lambda_ip(\lambda_i)^{2}\bar x_i^{2}$; for
$p\equiv1$ it gives $q(0)=\sigma\sum_iw_i$. Let $\tau=T_k\bigl(\frac{b+a}{b-a}\bigr)=T_k\bigl(\frac{\kappa+1}{\kappa-1}\bigr)$ and
$C(\lambda)=\frac1\tau T_k\bigl(\frac{b+a-2\lambda}{b-a}\bigr)$. Then $C$ has degree $k$, $C(0)=1$, and since
$\frac{b+a-2\lambda_i}{b-a}=\cos\frac{i\pi}{k}$, $C(\lambda_i)=\frac{(-1)^{i}}{\tau}$. Let $p$ be as in the statement. The polynomial $p-C$
has degree at most $k$ and vanishes at zero, so $p(\lambda)-C(\lambda)=\lambda\,g(\lambda)$ with a polynomial $g$ of degree at
most $k-1$. Therefore
\[
 \sum_iw_ip(\lambda_i)^{2}\ge\sum_iw_iC(\lambda_i)^{2}+2\sum_iw_iC(\lambda_i)\lambda_ig(\lambda_i)
 =\frac{1}{\tau^{2}}\sum_iw_i+\frac{2}{\tau}\sum_{i=0}^{k}\frac{(-1)^{i}g(\lambda_i)}{\prod_{j\ne i}|\lambda_i-\lambda_j|}.
\]
The nodes are increasing in $i$, so $\prod_{j\ne i}(\lambda_i-\lambda_j)$ has the sign $(-1)^{k-i}$ and the last sum equals
$(-1)^{k}\sum_i\frac{g(\lambda_i)}{\prod_{j\ne i}(\lambda_i-\lambda_j)}$. This is $(-1)^{k}$ times the coefficient of $\lambda^{k}$ in the Lagrange
interpolation polynomial of $g$ at the $k+1$ nodes, which is $g$ itself and has degree at most $k-1$; the
sum is zero. This proves \eqref{eq:cheb}, with equality for $p=C$.

The same nodes and weights also give the optimal residual polynomial of each degree $1\le j<k$.
Write $z(\lambda)=(b+a-2\lambda)/(b-a)$, $C_j(\lambda)=T_j(z(\lambda))/T_j(z(0))$ and let
$p(0)=1$ with $\deg p\le j$. At the nodes,
$T_j(z(\lambda_i))=(-1)^iT_{k-j}(z(\lambda_i))$, by the cosine subtraction formula.
Since $(p-C_j)/\lambda$ has degree at most $j-1$, its product with $T_{k-j}\circ z$ has degree
at most $k-1$. The same interpolation identity therefore gives
$\sum_i w_i C_j(\lambda_i)(p(\lambda_i)-C_j(\lambda_i))=0$.
Expanding the square proves optimality in degree $j$.

If $x=\sum_{i=1}^{k}\xi_iD^{i}\bar x$, then $\bar x-x=p(D)\bar x$ with $p(\lambda)=1-\sum_i\xi_i\lambda^{i}$, which gives the statement about the
span. Finally, $\frac{\kappa+1}{\kappa-1}=\cosh\vartheta$ with $\vartheta=\ln\frac{\sqrt\kappa+1}{\sqrt\kappa-1}=2\,\mathrm{artanh}\frac{1}{\sqrt\kappa}$. The function
$t\mapsto\frac1t\mathrm{artanh}\,t$ is increasing on $(0,1)$, so for $\kappa\ge4$ and $k\le\frac12\sqrt\kappa$ we get
$k\vartheta\le\sqrt\kappa\,\mathrm{artanh}\frac{1}{\sqrt\kappa}\le2\,\mathrm{artanh}\frac12=\ln3$ and $T_k(\cosh\vartheta)=\cosh(k\vartheta)\le\cosh\ln3=\frac53$.
\end{proof}

\begin{proofof}{Theorem~\ref{thm:convex-lower}}
Let $\kappa=\frac{2L\delta_0}{3\gamma^{2}}\ge4$, $a=\frac L\kappa$, $b=L$ and $\delta=\frac{\delta_0}{3}$; then $k=\lfloor\frac12\sqrt\kappa\rfloor$. Let $q$ be the
quadratic function of Lemma~\ref{lem:chebyshev} with $\sigma$ chosen so that $q(0)=4\delta$.
If $n>k+1$, extend $\bar x$ by zeros and continue the cosine formula for the diagonal entries of $D$,
repeating the same eigenvalues in $[a,b]$. Set $F(x)=q(x)-\delta$ and $f(x)=F(x)_{+}$ in $\R^n$.
All vectors $D^j\bar x$ vanish in the added coordinates.

The gradient $\nabla F(x)=D(x-\bar x)$ is Lipschitz with constant $\lambda_k=b=L$. The function $F$ is convex and
$u\mapsto u_{+}$ is convex, nondecreasing and $1$-Lipschitz, so Assumption~\ref{ass:C} holds
(Example~\ref{ex:convex}(a)). Further $\fstar=0$, $\Xstar=\{x:q(x)\le\delta\}$ and $f(0)=q(0)-\delta=3\delta=\delta_0$.

\emph{Sharpness.} Let $q(x)>\delta$, write $s=\sqrt{q(x)}$, $r=\sqrt\delta$, and take the
feasible point $z=\bar x+(r/s)(x-\bar x)$, for which $q(z)=\delta$.
Since $a\norm{x-\bar x}^2\le2q(x)$ and $\gamma^2=2a\delta$, we have
$\gamma\norm{x-\bar x}\le2rs$. Consequently
\[
 \gamma\,\dist(x,\Xstar)\le\gamma\norm{x-z}
 \le (1-r/s)2rs=2r(s-r)\le s^2-r^2=q(x)-\delta.
\]
At a feasible point both sides of the sharpness inequality vanish.

\emph{Lower bound.} Let $\cK_j=\spn\{D\bar x,\dots,D^{j}\bar x\}$ and $\cK_0=\{0\}$. If $x\in\cK_i$, then
$\nabla F(x)=Dx-D\bar x\in\cK_{i+1}$. By induction, as in Lemma~\ref{lem:one-coordinate}, $\mathcal{S}_j\subset\cK_j$ for every method
of Gauss--Newton type started at $x_0=0$. By Lemma~\ref{lem:chebyshev}, every $x\in\mathcal{S}_k\subset\cK_k$ satisfies
$q(x)\ge\frac{9}{25}q(0)=\frac{36}{25}\delta$, hence $f(x)\ge\frac{11}{25}\delta=\frac{11}{75}\delta_0>\frac17\delta_0$. A point with $f(x)\le\frac17\delta_0$ can
be produced only after at least $k+1>\frac12\sqrt\kappa=\sqrt{\frac{L\delta_0}{6\gamma^{2}}}$ oracle calls.
\end{proofof}

\subsection{Level steps}

\begin{proofof}{Proposition~\ref{prop:level}}
Let $S=\{y:m_x(y)\le t\}$ with $t=m_x(y_{+})$; it is closed, convex and contains $y_{+}$. If some $y\in S$ had
$\norm{y-x}<\norm{y_{+}-x}$, then $m_x(y)+\frac\beta2\norm{y-x}^{2}<t+\frac\beta2\norm{y_{+}-x}^{2}$, which contradicts the definition of
$y_{+}$. Hence $y_{+}$ is the point of $S$ nearest to $x$.

(a) By Assumption~\ref{ass:C}, $m_x(x_{*})\le f(x_{*})=\fstar$ for $x_{*}\in\Xstar$, so the closed convex set
$S_{*}=\{y:m_x(y)\le\fstar\}$ contains $\Xstar$, and the projection $x_{+}$ of $x$ onto $S_{*}$ satisfies
$\ip{x-x_{+}}{x_{*}-x_{+}}\le0$, which is equivalent to the stated inequality.

(b) By \eqref{eq:model}, $f(x_{+})\le m_x(x_{+})+\frac L2\norm{x_{+}-x}^{2}\le\fstar+\frac L2\norm{x_{+}-x}^{2}$, and
$\norm{x_{+}-x}\le\norm{x_{*}-x}$ for every $x_{*}\in\Xstar\subset S_{*}$.

(c) If $f(x_{+})-\fstar\ge\gamma\,\dist(x_{+},\Xstar)$, then (b) gives $\dist(x_{+},\Xstar)\le\frac{L}{2\gamma}d^{2}$. Since $h$ is
$1$-Lipschitz, $m_x(x)-m_x(x_{+})\le\norm{F'(x)(x_{+}-x)}\le M_J\norm{x_{+}-x}$, and $m_x(x)-m_x(x_{+})\ge f(x)-\fstar$. If
$f(x)-\fstar\ge\gamma d$, we obtain $\norm{x_{+}-x}\ge\frac{\gamma d}{M_J}$, and (a) with $x_{*}$ the point of $\Xstar$ nearest to $x$ gives
$\dist(x_{+},\Xstar)^{2}\le\norm{x_{+}-x_{*}}^{2}\le d^{2}-\frac{\gamma^{2}}{M_J^{2}}d^{2}$.
\end{proofof}

\section{Proofs for Section~\ref{sec:implementation}}
\label{app:linalg}

\begin{proofof}{Proposition~\ref{prop:secular}}
Let $\varphi(h)=\norm{r+Jh}+\frac\beta2\norm{h}^{2}$. It is strongly convex, so it has a unique minimizer $h_{*}$, and
$h_{*}\in\range(J^{\T})$ by Lemma~\ref{lem:range}. In the singular basis, for $\lambda>0$,
\[
 h(\lambda)=-V\,\mathrm{diag}\Bigl(\frac{s_i}{s_i^{2}+\lambda}\Bigr)c,\qquad
 r+Jh(\lambda)=(r-Uc)+U\,\mathrm{diag}\Bigl(\frac{\lambda}{s_i^{2}+\lambda}\Bigr)c ,
\]
and the two terms of the second expression are orthogonal, which gives the formula for $\rho$. The function
$\rho$ is nondecreasing with $c_\perp\le\rho(\lambda)\le\norm{r}=f$, and $\omega(\lambda)=\frac{\rho(\lambda)^{2}}{\lambda^{2}}$ is strictly decreasing on $(0,\infty)$ with
$\omega(\lambda)\to0$ as $\lambda\to\infty$, because $r\ne0$. As $\lambda\downarrow0$, $\omega(\lambda)\to\infty$ if $c_\perp>0$, and
$\omega(\lambda)\to\sum_ic_i^{2}s_i^{-4}=\norm{(JJ^{\T})^{+}r}^{2}$ if $c_\perp=0$, since $(JJ^{\T})^{+}r=U\Sigma^{-2}c$.

\emph{Case A: $r+Jh_{*}\ne0$.} Then $\varphi$ is differentiable at $h_{*}$ and
$\frac{1}{\rho_{*}}J^{\T}(r+Jh_{*})+\beta h_{*}=0$ with $\rho_{*}=\norm{r+Jh_{*}}>0$. Thus $(J^{\T}J+\beta\rho_{*}I)h_{*}=-J^{\T}r$, that is
$h_{*}=h(\lambda_{*})$ with $\lambda_{*}=\beta\rho_{*}>0$, and $\rho(\lambda_{*})=\rho_{*}$. So $\lambda_{*}$ solves $\lambda=\beta\rho(\lambda)$, equivalently
$\omega(\lambda)=\beta^{-2}$, and the bounds on $\rho$ give $\beta c_\perp\le\lambda_{*}\le\beta f$. The solution is unique because $\omega$ is
strictly decreasing.

\emph{Case B: $r+Jh_{*}=0$.} Then $r\in\range(J)$, that is $c_\perp=0$, and $h_{*}$ is the solution of $Jh=-r$ in
$\range(J^{\T})$, which is $-J^{+}r=-J^{\T}(JJ^{\T})^{+}r$. The subdifferential of $\varphi$ at $h_{*}$ is
$\{J^{\T}g+\beta h_{*}:\norm{g}\le1\}$, so optimality means $J^{\T}g=\beta J^{\T}(JJ^{\T})^{+}r$ for some $g$ with $\norm{g}\le1$. The
solutions $g$ of this equation form the set $\beta(JJ^{\T})^{+}r+\ker J^{\T}$, whose element of minimal norm is
$\beta(JJ^{\T})^{+}r\in\range(J)$. Hence Case~B occurs if and only if $c_\perp=0$ and $\beta\norm{(JJ^{\T})^{+}r}\le1$, which is (i).

In all other situations Case~A occurs, which is (ii); existence of a positive solution of $\omega(\lambda)=\beta^{-2}$
follows from the existence of $h_{*}$.

\emph{Concavity.} Write $\omega=S_2$ with $S_j(\lambda)=\sum_{i}a_i^{2}(d_i+\lambda)^{-j}$, where the pairs $(a_i,d_i)$ are $(c_i,s_i^{2})$
and $(c_\perp,0)$. Then $S_2'=-2S_3$ and $S_2''=6S_4$, and for $\theta=S_2^{-1/2}$
\[
 \theta'=S_3S_2^{-\frac32}>0,\qquad \theta''=3S_2^{-\frac52}\bigl(S_3^{2}-S_2S_4\bigr)\le0
\]
by the Cauchy--Schwarz inequality. Thus $\theta$ is increasing and concave.

\emph{Newton's method.} Let $0<\lambda_0\le\lambda_{*}$, so that $\theta(\lambda_0)\le\beta$; the point $\lambda_0=\beta c_\perp$ qualifies when
$c_\perp>0$. The Newton step $\lambda_1=\lambda_0+\frac{\beta-\theta(\lambda_0)}{\theta'(\lambda_0)}\ge\lambda_0$ satisfies, by concavity,
$\theta(\lambda_1)\le\theta(\lambda_0)+\theta'(\lambda_0)(\lambda_1-\lambda_0)=\beta$, hence $\lambda_1\le\lambda_{*}$. By induction the iterates increase and are
bounded by $\lambda_{*}$; their limit is a fixed point of the Newton map, that is $\lambda_{*}$. When $c_\perp=0$ and the positive-root branch applies, all denominators $s_i^2$ are
positive and $\theta(0)<\beta$, so the same argument starts at zero by continuity. The convergence is
quadratic because $\theta$ is twice continuously differentiable with $\theta'(\lambda_{*})>0$. The update of
Algorithm~\ref{alg:secular} is this Newton step: $\frac{\beta-\theta}{\theta'}=\frac{(\beta\sqrt{\omega}-1)\,\omega}{S_3}$ and $-\omega'=2S_3$.
\end{proofof}

\begin{proofof}{Proposition~\ref{prop:krylov}}
Since $JV_k=U_{k+1}B_k$ and $r=fU_{k+1}e_1$, we have $r+JV_ky=U_{k+1}(fe_1+B_ky)$, and the columns of
$U_{k+1}$ and $V_k$ are orthonormal. This gives the two identities and the statement about the models.

(i) For every $\lambda\ge0$ the Krylov subspace of the matrix $J^{\T}J+\lambda I$ and the vector $J^{\T}r$ coincides with $\cK_k$,
because $(J^{\T}J+\lambda I)^{j}J^{\T}r$ is a combination of $(J^{\T}J)^{i}J^{\T}r$, $i\le j$, and conversely. The $k$-th iterate of the
conjugate gradient method minimizes the quadratic $\frac12\ip{(J^{\T}J+\lambda I)h}{h}+\ip{J^{\T}r}{h}$ over this subspace,
and this quadratic equals $\frac12\bigl(\norm{r+Jh}^{2}+\lambda\norm{h}^{2}-\norm{r}^{2}\bigr)$.

(ii) $(J^{\T}J)^{i}J^{\T}r=J^{\T}(JJ^{\T})^{i}r\in\range(J^{\T})$.

(iii) If the process stops, $\cK_k$ is invariant under $J^{\T}J$ and contains $J^{\T}r$. Then for $\lambda>0$ the vector
$h(\lambda)=-(J^{\T}J+\lambda I)^{-1}J^{\T}r$ belongs to $\cK_k$, and so does its limit $h(0)$ as $\lambda\downarrow0$. By
Proposition~\ref{prop:secular} the minimizers of both models over $\R^{n}$ are of the form $h(\lambda)$, hence they lie
in $\cK_k$. For $k=\min\{m,n\}$ the process has necessarily stopped or $\cK_k=\range(J^{\T})$, and the claim follows from
Lemma~\ref{lem:range}.
\end{proofof}

\begin{proofof}{Proposition~\ref{prop:inexact}}
The function $Q$ is a quadratic with the Hessian $\frac1fJ^{\T}J+MI\succeq MI$, hence $M$-strongly convex, and
$Q(h)-\min Q\le\frac{1}{2M}\norm{\nabla Q(h)}^{2}$. Under \eqref{eq:inexact-test} this gives
$Q(h)-\min Q\le\frac12\bigl(Q(0)-Q(h)\bigr)$, so $Q(0)-\min Q\le\frac32\bigl(Q(0)-Q(h)\bigr)$.

Let now $h_k\in\range(J_k^{\T})$ satisfy $Q(0)-Q(h_k)\ge\theta(Q(0)-\min Q)$ and the acceptance test, so that
\[
 f(x_k)-f(x_{k+1})\ge Q(0)-Q(h_k)\ge\theta\Bigl(f(x_k)-\min_y\psit_{x_k,M}(y)\Bigr).
\]
The method is of Gauss--Newton type because its steps are in the ranges of the transposed Jacobians. For
$M\equiv L$ the acceptance test holds for every step by Lemma~\ref{lem:major}, and \eqref{eq:dec-ts} gives
$f(x_k)-f(x_{k+1})\ge\frac{\theta}{2L}\hG_{L}(x_k)^{2}$; summation gives (i). In the proof of Theorem~\ref{thm:pl-upper} the
decrease of the residual was bounded from below through the decrease of the model: by
$\frac{\mu f}{2(2Lf+\mu)}$ under Assumption~\ref{ass:PL} with $\fstar=0$ and by $\frac{\mu f}{2(Lf+\mu)}$ under
Assumption~\ref{ass:ND}. For $M\le L$, $\min Q_M\le\min Q_L$ since the quadratic penalty is nondecreasing in $M$.
Multiplying the resulting estimates by $\theta$ gives the first part of (ii), and the count (A) in the proof of
Corollary~\ref{cor:pl-complexity} is applied with $b$ replaced by $\theta b$. If $Lf\le\mu$, both lower bounds on the
decrease are at least $\frac{\theta}{6}f$.
\end{proofof}

\begin{proofof}{Proposition~\ref{prop:inner}}
Let $H=\nabla^{2}Q=\frac1fJ^{\T}J+MI$, $h_{*}=\argmin Q$. When $\kappa=1$, $J=0$ and $h=0$ already minimizes $Q$. For $\kappa>1$ set $\varrho=(\sqrt\kappa+1)/(\sqrt\kappa-1)$. The eigenvalues of $H$ lie
in $[M,\kappa M]$, so $\kappa$ is an upper bound on its condition number. Since $Q(h)-\min Q$ is half the squared
$H$-norm of $h-h_{*}$, the classical estimate for the conjugate gradient method \citep{hestenes1952methods},
which is monotone in the bound on the condition number, reads
\[
 Q(h_j)-\min Q\le4\varrho^{-2j}\bigl(Q(0)-\min Q\bigr),\qquad \ln\varrho=2\,\mathrm{artanh}\frac{1}{\sqrt\kappa}\ge\frac{2}{\sqrt\kappa}.
\]
(i) the fraction $\frac23$ is reached when $4\varrho^{-2j}\le\frac13$, which holds for $j\ge\frac{\ln12}{4}\sqrt\kappa$, and
$\frac{\ln12}{4}<0.63$. For the test, $\norm{\nabla Q(h)}^{2}\le2\lambda_{\max}(H)(Q(h)-\min Q)\le2\kappa M(Q(h)-\min Q)$, so
\eqref{eq:inexact-test} holds as soon as $(2\kappa+1)(Q(h)-\min Q)\le Q(0)-\min Q$, in particular when
$4\varrho^{-2j}\le\frac{1}{2\kappa+1}$, that is for $j\ge\frac{\sqrt\kappa}{4}\ln(8\kappa+4)$.

(ii) Let $a=2M$, $b=\kappa M$, $\kappa'=\frac ba=\frac\kappa2\ge4$ and $k=\lfloor\frac12\sqrt{\kappa'}\rfloor=\lfloor\sqrt{\kappa/8}\rfloor\ge1$. Take the nodes
$\lambda_i$ and weights $w_i$ of Lemma~\ref{lem:chebyshev}, and let $J=\mathrm{diag}(\varsigma_0,\dots,\varsigma_k)$ with
$\varsigma_i=\sqrt{f(\lambda_i-M)}>0$, so that $H=\mathrm{diag}(\lambda_i)$ and $\norm{J}^{2}=f(\kappa-1)M$. Let $\bar x$ be the vector of
Lemma~\ref{lem:chebyshev} for some $\sigma>0$ and let $r$ have the coordinates $r_i=f\lambda_i\bar x_i/\varsigma_i$; the scale $\sigma$ is chosen so
that $\norm{r}=f$. Then $\nabla Q(0)=\frac1fJ^{\T}r=H\bar x$, so $h_{*}=-\bar x$ and $Q(h)-\min Q=q(-h)$ with the function $q$ of the
lemma. By Proposition~\ref{prop:krylov}, $\cK_j=\spn\{H\bar x,\dots,H^{j}\bar x\}$. Lemma~\ref{lem:chebyshev} gives, for $h\in\cK_j$ with
$j\le k$, $Q(h)-\min Q\ge\frac{9}{25}\bigl(Q(0)-\min Q\bigr)$, which is the claim; an integer $j\le\sqrt{\kappa/8}$ satisfies $j\le k$.
\end{proofof}

\begin{proofof}{Proposition~\ref{prop:sketch}}
Let $G=J^{\T}J+\lambda I$ and $\widehat G=(SJ)^{\T}(SJ)+\lambda I=\widehat V(\widehat\Sigma^{\T}\widehat\Sigma+\lambda I)\widehat V^{\T}$. For every $v$,
\[
 (1-\eta)\ip{Gv}{v}\le(1-\eta)\norm{Jv}^{2}+\lambda\norm{v}^{2}\le\ip{\widehat Gv}{v}\le(1+\eta)\norm{Jv}^{2}+\lambda\norm{v}^{2}\le(1+\eta)\ip{Gv}{v}.
\]
For $v=P_\lambda w$ we have $\ip{\widehat Gv}{v}=\norm{w}^{2}$, because $\widehat V$ is orthogonal. Hence
$\frac{1}{1+\eta}\norm{w}^{2}\le\ip{P_\lambda^{\T}GP_\lambda w}{w}\le\frac{1}{1-\eta}\norm{w}^{2}$ for all $w$.
\end{proofof}

\raggedbottom
\section{Details of the Experiments}
\label{app:experiments}

\subsection{Software, hardware and methods}

All experiments are implemented in Python 3.13 with NumPy 2.5, SciPy 1.18 and scikit-learn 1.9, and were run
on a machine with two cores of an Intel Xeon processor at 2.3\,GHz. The package \texttt{gnopt} of the
supplementary material contains the methods, the linear algebra
kernels of Section~\ref{sec:implementation}, the hard instances of
Sections~\ref{sec:lower} and \ref{sec:convex} and the test problems.

\emph{Algorithms~\ref{alg:ts} and \ref{alg:norm}} are implemented as stated, with a thin singular value
decomposition of the Jacobian for the shifted solves and Algorithm~\ref{alg:secular} with the relative
tolerance $10^{-13}$ for the secular equation. The numerical range uses singular values
above $10^{-13}s_1$ and treats orthogonal residuals of size at most $10^{-13}\norm r$ as zero;
 the estimate $L_k$ is kept above $10^{-12}$. \emph{Levenberg--Marquardt}: steps $h(\lambda)$ with the damping
parameter updated by the gain-ratio rule, initial value $10^{-3}\max_i(J^{\T}J)_{ii}$. \emph{Damped
Gauss--Newton}: direction $-J^{+}F$, Armijo backtracking on $\frac12\norm{F}^{2}$ with the constant $10^{-4}$ and
halving of the step. \emph{Gradient method}: direction $-J^{\T}F$, the same Armijo rule, with doubling of the
accepted step at the next iteration. \emph{MINPACK}: \texttt{scipy.optimize.least\_squares} with
\texttt{method='lm'}, analytic Jacobian and all tolerances set to $10^{-15}$. \emph{Adam}: full gradients of
$\frac{1}{2m}\norm{F}^{2}$, the standard parameters $0.9$ and $0.999$, the best final value over the step sizes
$10^{-3},10^{-2},10^{-1}$. For $h(u)=\norm{u_+}$, Algorithms~\ref{alg:agn} and \ref{alg:restart}
compute the displacement $d$ from the prox-center by solving
\[
 \min_d\left\{\alpha\norm{(b+Jd)_+}+\tfrac12\norm d^2\right\}
 =\max_{u\ge0,\ \norm u\le\alpha}\left\{\ip{b}{u}-\tfrac12\norm{J^{\T}u}^2\right\},
 \qquad d=-J^{\T}u .
\]
Here $b$ is the linearized residual at the prox-center. For one row $g^{\T}$ with $g\ne0$,
$u=\min\{\alpha,\max\{0,b/\norm g^2\}\}$; if $g=0$, then $d=0$.
For several rows, a multiplier $\nu\ge0$ for the ball constraint satisfies
$\nu(\alpha-\norm u)=0$. For $\nu>0$ the penalized dual is equivalent to minimizing
$\norm{J^{\T}u}^2+\norm{\sqrt\nu\,u-b/\sqrt\nu}^2$ over $u\ge0$.
When $b\le0$, the implementation returns $d=0$. Otherwise it solves this nonnegative least-squares problem first at
$\nu_{\min}=10^{-13}\max\{\norm J^2,10^{-300}\}$. It accepts that solution if its norm is at
most $\alpha$. In exact arithmetic the primal--dual gap at such an NNLS solution is
$\nu_{\min}\norm u(\alpha-\norm u)\le\nu_{\min}\alpha^2/4$.
Otherwise it finds $\norm{u(\nu)}=\alpha$ by a scalar root search.

\emph{Counting.} A linearization is one evaluation of the pair $(F(x),F'(x))$. Algorithms~\ref{alg:ts} and
\ref{alg:norm} reuse the Jacobian across trial values of $M$; their extra-residual column counts rejected
trials. In the accelerated methods a changed extrapolation point requires a fresh linearization. On the Chebyshev oscillator with $L_0=1$, the
largest ratio of extra evaluations to linearizations over a whole run rounds to \MaxResidualRatio{}. The gradient method and Adam are charged one oracle call per gradient.

\paragraph{Second run.} We repeated all five experiments on an Apple M2 Max with the numerical
rank convention above. The tables below report the original run. In the repeat, the three-squares counts on the Chebyshev oscillator at $n=8,10$ were again
$2599$ and $19321$. MINPACK took $2016$ and $12683$ linearizations, respectively, compared with
$1655$ and $14273$ in the original run. Sketch-preconditioned LSQR again took $23,22,18,12$
iterations. For the larger network the median final RMS residual for Adam changed from
$1.6\cdot10^{-4}$ to $1.1\cdot10^{-3}$.

\subsection{Experiment 1}

Table~\ref{tab:exp1} lists the numbers behind Figure~\ref{fig:hard}. The instances are \eqref{eq:nd-instance} with
$L=\mu=1$ and $f_0=17(3T-\frac52)$, and the instance of Theorem~\ref{thm:stat-lower} with $L=\eps=1$, $\fstar=0$ and
$\Delta=272(3T-\frac32)$. Substitution into the displayed definitions of $T$ in Theorems~\ref{thm:nd-lower} and
\ref{thm:stat-lower} gives the integer in the first column. In the stationarity experiment the norm-model
test and the next step use the same linearization. Its final call certifies the test at the accepted point.

\begin{table}[ht]
\centering\small
\setlength{\tabcolsep}{4.5pt}\begin{tabular}{@{}rrrrrrrrr@{}}
\toprule
$T$ & $\frac{Lf(x_0)}{\mu}$ & lower bd. & three squares & norm model & LM & damped GN & gradient & $\frac{2Lf(x_0)}{\mu}$\\
\midrule
4 & 161.5 & 4 & 33 & 28 & 5 & 4 & 4 & 323\\
8 & 365.5 & 8 & 52 & 48 & 9 & 8 & 8 & 731\\
16 & 773.5 & 16 & 91 & 85 & 17 & 16 & 16 & 1547\\
32 & 1589.5 & 32 & 166 & 160 & 33 & 32 & 32 & 3179\\
64 & 3221.5 & 64 & 317 & 310 & 65 & 64 & 64 & 6443\\
128 & 6485.5 & 128 & 618 & 611 & 129 & 128 & 128 & 12971\\
256 & 13013.5 & 256 & 1219 & 1212 & 257 & 256 & 256 & 26027\\
\bottomrule
\end{tabular}

\medskip
\begin{tabular}{@{}rrrrrr@{}}
\toprule
$T$ & $\frac{L\Delta}{\eps^{2}}$ & lower bound & three squares & norm model & $\frac{2L\Delta}{\eps^{2}}$\\
\midrule
4 & 2856 & 4 & 64 & 58 & 5712\\
8 & 6120 & 8 & 83 & 77 & 12240\\
16 & 12648 & 16 & 122 & 115 & 25296\\
32 & 25704 & 32 & 197 & 190 & 51408\\
64 & 51816 & 64 & 348 & 340 & 103632\\
128 & 104040 & 128 & 649 & 641 & 208080\\
256 & 208488 & 256 & 1250 & 1241 & 416976\\
\bottomrule
\end{tabular}

\caption{Experiment 1. Top: linearizations needed to reach $\norm{F}\le\frac{\mu}{L}$ on the instance of
Theorem~\ref{thm:nd-lower}; the last column is the leading term of the guarantee of Algorithm~\ref{alg:norm}.
Bottom: linearizations through the first verification of $\cG_{L}\le\eps$ on the instance of
Theorem~\ref{thm:stat-lower}.}
\label{tab:exp1}
\end{table}

\subsection{Experiment 2}

For the Chebyshev oscillator at the root, $J=I-4S$ with $S$ the unit lower shift.
Thus $G=J^{-1}=\sum_{j=0}^{n-1}4^jS^j$. For $i=1,\ldots,n$ set $p_i=4^{i-1}$ and $q_i=4^{1-i}$.
The entries of $G$ are $p_iq_j$ for $j\le i$ and zero otherwise. Consequently
$|(Gy)_i|\le p_i\norm q\norm y$ by Cauchy--Schwarz. Also $Gq=(16/15)(p-q/16)$ by geometric summation.
Since $\norm p=4^{n-1}\norm q$ and $\norm q^2\le16/15$, we obtain
\[
 \frac{16}{15}\bigl(4^{n-1}-1/16\bigr)\le\norm G\le\frac{16}{15}4^{n-1}.
\]
Taking reciprocals gives $4^{n-1}\sigma_{\min}(J)\to15/16$.

The starting point is $(-1,1,\dots,1)+0.05\,\xi$ with a standard Gaussian vector $\xi$ (seed $100+n$).
MINPACK stops according to its internal termination criteria or its residual-evaluation limit.
Table~\ref{tab:exp2} gives the linearizations for both oscillators and Table~\ref{tab:exp2-sens} the dependence
on $L_0$.

\begin{table}[ht]
\centering\small
\begin{tabular}{@{}rrrrrrr@{}}
\toprule
$n$ & three squares & norm model & LM & MINPACK & damped GN & gradient\\
\midrule
4 & 51 & 51 & 41 & 31 & 45 & fail (0.0065)\\
5 & 122 & 140 & 94 & 98 & 217 & fail (0.015)\\
6 & 348 & 352 & 230 & 224 & 1187 & fail (0.053)\\
7 & 910 & 927 & 580 & 597 & 13668 & fail (0.45)\\
8 & 2599 & 2626 & 1471 & 1655 & fail (2) & fail (1.9)\\
9 & 7218 & 7237 & 3908 & 5352 & fail (2) & fail (1.9)\\
10 & 19321 & 19338 & 10388 & 14273 & fail (2.1) & fail (1.9)\\
\bottomrule
\end{tabular}

\medskip
\begin{tabular}{@{}rrrrrrr@{}}
\toprule
$n$ & three squares & norm model & LM & MINPACK & damped GN & gradient\\
\midrule
5 & 95 & 95 & 6 & 6 & 5 & 11\\
10 & 12468 & 12466 & 10 & 10 & 9 & 9\\
20 & fail (1.7) & fail (1.7) & 9 & 13 & fail (0.98) & 6\\
40 & fail (1.7) & fail (1.7) & 10 & fail (1.7) & fail (2) & 13\\
\bottomrule
\end{tabular}

\caption{Experiment 2: linearizations needed to reach $\norm{F}\le10^{-10}$ on the Chebyshev oscillator (top)
and on the trigonometric oscillator (bottom). ``fail'' means that the solver terminated above the target; the number in brackets is its final
residual.}
\label{tab:exp2}
\end{table}

\begin{table}[ht]
\centering\small
\begin{tabular}{@{}llrrrr@{}}
\toprule
system & method & $L_0=10^{-6}$ & $L_0=10^{-3}$ & $L_0=1$ & $L_0=10^{3}$\\
\midrule
Chebyshev, $n=6$ & three squares & 343 & 336 & 348 & 356\\
 & norm model & 345 & 344 & 352 & 360\\
Chebyshev, $n=8$ & three squares & 2528 & 2572 & 2599 & 2630\\
 & norm model & 2574 & 2607 & 2626 & 2652\\
trigonometric, $n=10$ & three squares & 8 & 8 & 12468 & 12473\\
 & norm model & 7 & 7 & 12466 & 12466\\
trigonometric, $n=20$ & three squares & 8 & 8 & fail (1.65) & fail (1.65)\\
 & norm model & fail (1.65) & fail (1.65) & fail (1.65) & fail (1.65)\\
trigonometric, $n=40$ & three squares & fail (1.65) & fail (1.65) & fail (1.65) & fail (1.65)\\
 & norm model & fail (1.65) & fail (1.65) & fail (1.65) & fail (1.65)\\
\bottomrule
\end{tabular}

\caption{Experiment 2: linearizations of Algorithms~\ref{alg:ts} and \ref{alg:norm} for different initial
estimates $L_0$.}
\label{tab:exp2-sens}
\end{table}

\subsection{Experiment 3}

The worst-case instances are those of Theorem~\ref{thm:convex-lower} with $L=1$, $\delta_0=3$ and
$\gamma^{2}=\frac{2}{\kappa}$, in dimension $k+1$ with $k=\lfloor\frac12\sqrt\kappa\rfloor$. Table~\ref{tab:exp3} lists the linearizations
needed for $f\le\frac17f(x_0)$; by the theorem no method of Gauss--Newton type can need fewer than $k+1$.
The ellipsoid problem has the constraints $\frac12\ip{Q_i(x-c_i)}{x-c_i}\le\rho_i$, $i=1,2,3$, in $\R^{100}$, where
$Q_i$ has random eigenvectors and eigenvalues drawn log-uniformly from $[10^{-5},1]$, $\norm{c_i}=2$, and $\rho_i$ is
chosen so that the origin satisfies each constraint with the relative margin $0.01$; the starting point
is random with norm $20$, and the merit function is $\norm{F(x)_{+}}$.

\begin{table}[ht]
\centering\small
\begin{tabular}{@{}rrrrrrrrr@{}}
\toprule
 & & & \multicolumn{3}{c}{constant $L$} & \multicolumn{2}{c}{backtracking} & \\
\cmidrule(lr){4-6}\cmidrule(lr){7-8}
$\kappa$ & $\sqrt{\frac{L\delta_0}{\gamma^{2}}}$ & lower bound & GN & Alg.~\ref{alg:agn} & Alg.~\ref{alg:restart} & GN & Alg.~\ref{alg:restart} & Alg.~\ref{alg:restart} to $10^{-9}$\\
\midrule
25 & 6.1 & 3 & 11 & 8 & 9 & 4 & 4 & 15\\
100 & 12.2 & 6 & 38 & 17 & 23 & 12 & 25 & 37\\
400 & 24.5 & 11 & 152 & 36 & 51 & 48 & 67 & 87\\
1600 & 49.0 & 21 & 606 & 75 & 110 & 193 & 161 & 195\\
6400 & 98.0 & 41 & 2424 & 153 & 227 & 763 & 345 & 421\\
25600 & 196.0 & 81 & 9695 & 309 & 462 & 3032 & 721 & 874\\
\bottomrule
\end{tabular}

\caption{Experiment 3: linearizations needed to reach $f\le\frac17f(x_0)$ on the instances of
Theorem~\ref{thm:convex-lower}; ``GN'' is the method $x_{k+1}=P_{L}(x_k,x_k)$. The last column is the number of
linearizations of Algorithm~\ref{alg:restart} with the constant $L$ to reach $f\le10^{-9}$.}
\label{tab:exp3}
\end{table}

\subsection{Experiment 4}

The matrices are generated as follows. (a)~A Gaussian $1600\times800$ matrix; the shifts are logarithmically
spaced between $10^{-6}$ and $1$, and the times are the best of three runs. ``Cholesky'' forms $J^{\T}J$ once and factors $J^{\T}J+\lambda I$ for each shift; ``one tridiagonalization''
reduces $J^{\T}J$ to tridiagonal form once and solves a tridiagonal system per shift; ``one SVD'' computes the
thin SVD of $J$. (b)~A $2000\times1000$ matrix with logarithmically spaced singular values between $10^{-4}$ and
$1$ and random singular vectors; the Golub--Kahan process reorthogonalizes each new right vector against all previous right vectors, and the error of
an approximation $h_k$ of $h(\lambda)$ is $\bigl(\norm{J(h_k-h)}^{2}+\lambda\norm{h_k-h}^{2}\bigr)^{1/2}$ relative to the same
quantity for $h$. The product counts exclude evaluation of this diagnostic against the SVD reference.
The theoretical count is $2\lceil\sqrt{\kappa}\log(2\cdot10^6)/2\rceil$.
(c)~A
$20000\times200$ matrix with logarithmically spaced column scales between $1$ and $10^{-5}$; the sketch is a
sparse sign matrix with one nonzero per column and $1600$ rows; the errors are relative errors of
$Jh$ with respect to the solution computed from the SVD. Computing only the singular values of the dense matrix takes
\DenseSvdSeconds{} seconds and the sketch with its SVD \SketchSetupSeconds{} seconds.

\begin{table}[ht]
\centering\small
\begin{tabular}{@{}rrrr@{}}
\toprule
shifts & Cholesky at every shift & one tridiagonalization & one SVD\\
\midrule
1 & 0.025 & 0.124 & 0.358\\
2 & 0.033 & 0.123 & 0.365\\
4 & 0.049 & 0.122 & 0.359\\
8 & 0.084 & 0.124 & 0.355\\
16 & 0.153 & 0.125 & 0.362\\
32 & 0.287 & 0.130 & 0.366\\
64 & 0.557 & 0.138 & 0.373\\
\bottomrule
\end{tabular}

\medskip
\begin{tabular}{@{}rrrr@{}}
\toprule
shift $\lambda$ & $\sqrt\kappa$ & products to relative error $10^{-6}$ & conjugate gradient bound\\
\midrule
$1\cdot10^{-2}$ & 10 & 132 & 146\\
$1\cdot10^{-3}$ & 32 & 312 & 460\\
$1\cdot10^{-4}$ & 100 & 552 & 1452\\
$1\cdot10^{-5}$ & 316 & not reached in 600 & 4586\\
$1\cdot10^{-6}$ & 995 & not reached in 600 & 14438\\
\bottomrule
\end{tabular}

\medskip
\begin{tabular}{@{}rrrrrrr@{}}
\toprule
 & \multicolumn{3}{c}{LSQR} & \multicolumn{3}{c}{sketch-preconditioned LSQR}\\
\cmidrule(lr){2-4}\cmidrule(lr){5-7}
$\lambda/\norm{J}^{2}$ & iterations & seconds & error & iterations & seconds & error\\
\midrule
$0$ & 5000 (limit) & 14.37 & $1.9\cdot10^{-1}$ & 23 & 0.07 & $2.2\cdot10^{-11}$\\
$1\cdot10^{-10}$ & 5000 (limit) & 14.13 & $1.3\cdot10^{-1}$ & 22 & 0.06 & $3.3\cdot10^{-11}$\\
$1\cdot10^{-6}$ & 1514 & 4.28 & $3.8\cdot10^{-8}$ & 18 & 0.05 & $2.0\cdot10^{-11}$\\
$1\cdot10^{-2}$ & 61 & 0.17 & $2.0\cdot10^{-10}$ & 12 & 0.03 & $2.6\cdot10^{-11}$\\
\bottomrule
\end{tabular}

\caption{Experiment 4. Top: seconds for the given number of shifts. Middle: products with $J$ and $J^{\T}$
needed by the Krylov approximation, and the number of products for which the classical estimate of the
conjugate gradient method guarantees this accuracy. Bottom: unpreconditioned and sketch-preconditioned
LSQR for four shifts.}
\label{tab:exp4}
\end{table}

\subsection{Experiment 5}

The features and the response of the diabetes data set are standardized. The model is
$a\mapsto w_2^{\T}\tanh(W_1a+b_1)+b_2$ with $4$ or $48$ hidden units. For observation $(a_j,b_j)$
and activation $z_j=\tanh(W_1a_j+b_1)$, the residual is $F_j=w_2^{\T}z_j+b_2-b_j$.
Writing $D_{ju}=w_{2u}(1-z_{ju}^2)$, row $j$ of the Jacobian has entries
$D_{ju}a_{j\ell}$, $D_{ju}$, $z_{ju}$ and $1$ in the four parameter blocks
$W_{1,u\ell}$, $b_{1u}$, $w_{2u}$ and $b_2$. The Gauss--Newton stopping test uses $\norm F$,
and the reported RMS residual is $\norm F/\sqrt{442}$. The initial parameters are independent
Gaussian with the standard deviation $\frac{0.5}{\sqrt{10}}$, for five seeds. Algorithms~\ref{alg:ts} and \ref{alg:norm} use backtracking from
$L_0=1$. The budgets are $300$ linearizations and $30000$ gradient evaluations per Adam step size.
For Adam the call count is for the selected step size, and the elapsed time includes all three runs. Table~\ref{tab:exp5} reports
the final values.

\begin{table}[ht]
\centering\small
\begin{tabular}{@{}llrrrr@{}}
\toprule
model & method & median & worst & oracle calls & seconds\\
\midrule
49 parameters & three squares (Alg.~\ref{alg:ts}) & 0.597 & 0.609 & 300 & 0.3\\
 & norm model (Alg.~\ref{alg:norm}) & 0.597 & 0.601 & 300 & 0.3\\
 & Levenberg--Marquardt & 0.603 & 0.618 & 300 & 0.3\\
 & Adam & 0.577 & 0.585 & 30000 & 3.3\\
\midrule
577 parameters & three squares (Alg.~\ref{alg:ts}) & $1.6\cdot10^{-15}$ & $1.7\cdot10^{-15}$ & 29--32 & 1.3\\
 & norm model (Alg.~\ref{alg:norm}) & $1.9\cdot10^{-15}$ & $3.9\cdot10^{-13}$ & 29--32 & 1.4\\
 & Levenberg--Marquardt & $2.1\cdot10^{-13}$ & $1.1\cdot10^{-12}$ & 23--27 & 1.1\\
 & Adam & $1.6\cdot10^{-4}$ & $7.8\cdot10^{-4}$ & 30000 & 13.3\\
\bottomrule
\end{tabular}

\caption{Experiment 5: final root-mean-square residual $\frac{1}{\sqrt m}\norm{F}$ over five initializations.}
\label{tab:exp5}
\end{table}

\clearpage
\section{Automated Tools Used in the Preparation of the Paper}
\label{app:tools}

This appendix states which automated tools were used, for what, and with what outcome, including the
parts that were not completed.

\paragraph{Sources.} The paper builds on two documents: the unpublished preprint of
\citet{nesterov2020flexible}, from which the method of three squares, Lemma~\ref{lem:major}, the identity in
\eqref{eq:dec-ts}, the first inequality of \eqref{eq:nd-ts} and the test systems of Experiment~2 are taken, and the
previous (conference) version of the present work. Results of other authors are cited where they are used.

\paragraph{Adversarial review.} Before writing, an audit of the two source documents was started with
ToughAIPaperReviewer \citep{toughreviewer2026}, a prompt system that runs a coordinating agent and eight
reviewer roles as independent AI agents. The
interim notes of the roles on theory, reproducibility and literature are included in the supplementary
material as they were left. They contain the following observations, which shaped this paper:
\begin{itemize}[leftmargin=1.5em]
\item the lower bounds of the conference version hold for restricted families of updates on fixed
instances and are not bounds for an oracle class; they are replaced here by Theorems~\ref{thm:stat-lower},
\ref{thm:nd-lower} and \ref{thm:convex-lower} and Proposition~\ref{prop:floor-lower};
\item the preprint derives a local linear rate with the coefficient $\frac12$ from the value of the quadratic
model, which is not sharp; the quadratic rate is proved in Theorem~\ref{thm:pl-upper}(ii);
\item the nondegeneracy condition of the preprint requires $m\le n$, while its section on the implementation
assumes $m\ge n$; we therefore state the results also under Assumption~\ref{ass:PL}, which does not restrict
the dimensions, and treat the linear algebra for general $m$ and $n$.
\end{itemize}
\AuditParagraph

\paragraph{Formal verification.} We formalized the mathematical structure of this paper in Lean~4 (version 4.35.0-rc2),
using mathlib and the supporting LongTails framework~\citep{tyurin2026longtails}. The development covers the model definitions and their minimizers,
the oracle and its span restriction, the upper bounds for actual iterations, the explicit hard
instances for the lower bounds, the convex and restarted algorithms, and the exact-arithmetic
linear algebra in Appendices~\ref{app:basic}--\ref{app:linalg}. For the logarithmic lower bound
in Proposition~\ref{prop:floor-lower}(b), Appendix~\ref{app:lower} gives the independent
construction checked in Lean. The analytic properties of the oscillator and regression examples
also have accompanying proofs.

The Lean kernel checks the proof terms against their precise hypotheses and conclusions. The transitive axioms of the
project declarations are confined to propositional extensionality, classical choice and quotient
soundness. This gives a certificate for the formal statements, including their constants and
ranges of validity. Historical attributions refer to the cited sources. Floating-point
output, timing and plots are verified separately as described in Appendix~\ref{app:experiments}.

\paragraph{Numerical checks of the theory.} During verification we found and corrected a zero-singular-value case in the secular solver. The revised tests include the consistent and inconsistent rank-one branches and check the product count for a truncated Golub--Kahan run. The six numerical check scripts passed.

\paragraph{Writing and code.} The text of this version, the proofs in the appendices and the code of the
experiments were drafted with an AI assistant working from the referenced documents
and the instructions of the authors. Bibliographic data were checked against the records of the
publishers or of the preprint servers.

\vskip 0.2in
\bibliography{refs}

\end{document}